\documentclass[11pt,letterpaper]{amsart}
\usepackage[T1]{fontenc}
\usepackage{courier}
\usepackage[utf8]{inputenc}
\usepackage[british]{babel}
\usepackage{microtype}
\usepackage{needspace}
\usepackage{amsmath,amssymb,amsthm,mathtools,mathrsfs}
\IfFileExists{newtxtext.sty}{\usepackage{newtxtext,newtxmath}}{\usepackage{mathptmx}}
\usepackage[shortlabels]{enumitem}
\usepackage[hidelinks]{hyperref}

\numberwithin{equation}{section}
\theoremstyle{plain}
\newtheorem{theorem}{Theorem}[section]
\newtheorem{proposition}[theorem]{Proposition}
\newtheorem{lemma}[theorem]{Lemma}
\newtheorem{corollary}[theorem]{Corollary}
\theoremstyle{definition}
\newtheorem{definition}[theorem]{Definition}
\newtheorem{example}[theorem]{Example}
\newcommand{\C}{\mathbb C}
\newcommand{\Z}{\mathbb Z}
\newcommand{\Q}{\mathbb Q}

\newcommand{\cO}{\mathcal O}
\newcommand{\cG}{\mathscr G}

\author{Maur\'icio Corr\^ea}
\address{Maur\'icio Corr\^ea\\
Universit\`a degli Studi di Bari,
Via E. Orabona 4, I-70125, Bari, Italy}
\email{mauricio.barros@uniba.it, mauriciomatufmg@gmail.com}

\author{Jos\'e Seade}
\address{Jos\'e Seade\\
Instituto de Matem\'aticas-Cuernavaca,\newline Universidad Nacional Aut\'onoma de M\'exico}
\email{jseade@im.unam.mx}

\date{29 December 2026}

\title[Baum--Bott rationality]{The Baum--Bott rationality conjecture}
\hypersetup{
  pdftitle={The Baum--Bott rationality conjecture},
  pdfauthor={Maur\'icio Corr\^ea and Jos\'e Seade},
  pdfsubject={The Baum--Bott rationality conjecture for holomorphic foliations},
  pdfkeywords={Baum--Bott residues, rationality, holomorphic foliations, singular set, reduction of singularities, differential characters, algebraic de Rham cohomology}
}

\theoremstyle{remark}
\newtheorem{remark}[theorem]{Remark}
\theoremstyle{plain}
\newtheorem{problem}[theorem]{Problem}
\newtheorem{theoremA}{Theorem}

\newcommand{\F}{\mathscr F}
\newcommand{\cN}{\mathcal N}
\newcommand{\cX}{\mathcal X}
\newcommand{\PP}{\mathbb P}
\newcommand{\Sing}{\operatorname{Sing}}
\newcommand{\Res}{\operatorname{Res}}

\newcommand{\wt}{\operatorname{wt}}
\newcommand{\CS}{\operatorname{CS}}
\newcommand{\ds}{\delta_{\mathrm s}}

\begin{document}

\begin{abstract}
Baum and Bott conjectured that the residues of rational characteristic polynomials of weight greater than $q+1$ for codimension-$q$ holomorphic foliations are rational. We prove the conjecture in codimension one on arbitrary complex manifolds, along every compact connected singular component, and disprove it in all higher codimensions, even on smooth projective varieties. The proof of rationality reduces to a symmetric system of intersection equations for normal connections along formal separatrices. The counterexample is a foliation by surfaces on a projective fourfold with three abelian surfaces as singular components. We give geometric criteria for rationality in higher codimension and show that only weights at most $2q$ need to be tested. Irrational residues can occur even in the expected codimension, as a second example on a non-compact fourfold shows. On smooth projective varieties, higher numerical residues are algebraic, with a bound on their fields of definition.
\end{abstract}

\maketitle

\section{Introduction}

By Bott's vanishing theorem \cite{Bott70}, the characteristic classes of the normal bundle of a regular holomorphic foliation of codimension $q$ vanish in weights greater than $q$. In 1972 Baum and Bott \cite{BB} localised these classes along the singular set. At weight $q+1$ a local transverse index can be transcendental; in weights greater than $q+1$ they conjectured that the localised classes of rational characteristic polynomials are rational \cite[(0.50), p.~287]{BB}. We prove the conjecture for $q=1$ and disprove it for every $q\ge2$.

Let $\F$ be a holomorphic foliation of codimension $q$ on a complex $n$-fold $X$, given by an involutive coherent subsheaf $T_{\F}\subset T_X$ of rank $n-q$ with torsion-free quotient $\cN_{\F}=T_X/T_{\F}$ (the fullness condition of \cite[(0.18), p.~282]{BB}). Its singular set $\Sing\F$, of codimension at least two, is the non-locally-free locus of $\cN_{\F}$. Assign weight $j$ to $c_j$ and call a polynomial in $c_1,c_2,\ldots$ \emph{stable} if it is considered before truncation at rank $q$. For a rational homogeneous stable polynomial $P$ of weight $d>q$ and a compact connected component $Z$ of $\Sing\F$, the Baum--Bott class and its Alexander dual are
\[
 \alpha^{\mathrm{BB}}_{P,Z}\in H^{2d}(V,V\setminus Z;\C),\qquad
 \Res_P(\F,Z)\in H_{2(n-d)}(Z;\C),
\]
where $V$ is an isolating neighbourhood of $Z$. The residue is rational if it lies in the image of $H_{2(n-d)}(Z;\Q)$. On a compact $X$ the sum of the residues pushed forward to $X$ is Poincar\'e dual to $P(\cN_{\F})$; the conjecture concerns the individual classes.

\begin{theoremA}\label{thm:codim-one-all}
Let $\F$ be a codimension-one holomorphic foliation on a complex manifold $X$ and let $Z$ be a compact connected component of $\Sing\F$. For every rational homogeneous stable characteristic polynomial $P$ of weight $3\le d\le\dim X$, the residue $\Res_P(\F,Z)$ is rational.
\end{theoremA}

\begin{theoremA}\label{thm:counterexample}
There is a holomorphic foliation $\F$ by surfaces, of codimension two, on a smooth projective fourfold, whose singular set is the disjoint union of three abelian surfaces, and such that for one of them, $S_0$,
\[
 \Res_{c_1^4}(\F,S_0)=38-6\sqrt2 .
\]
More generally, for every $q\ge2$ and $k\ge2$ there is a foliation of codimension $q$ and dimension $k$ on a smooth projective manifold with an irrational residue of weight $q+2$.
\end{theoremA}

The two theorems settle the conjecture in all codimensions and leaf dimensions: for foliations by curves the range $q+1<d\le n$ is empty. In part of the literature the conjecture is stated only for $d<n$ (see \cite[\S1]{CSuwa}). This makes no difference: for $k=2$ the range $q+1<d<n$ is empty, and for $k\ge3$ the irrational residues of Theorem~\ref{thm:counterexample} have weight $q+2<n$.

By the Nash comparison of Brasselet and Suwa \cite[Theorem~4.1 and Corollary~4.7]{BS}, monomials containing $c_j$ with $j>q$ have integral residues (cf. \cite[Corollary~3.8]{Su84} and, in the projective case, \cite[Corollary~3.5]{Barbassa}). Thus it suffices to consider $\overline P=P(c_1,\ldots,c_q,0,\ldots)$. For related localisation, product and modification formulae see \cite{BCL17,CSuwaBC,CSuwa,Se89}, and for pull-backs, perturbations and transverse models \cite{CSuwa,BrSu,CSeade26}.

In codimension one the problem reduces to $c_1^3$. Put $L=(\cN_{\F})^{\vee\vee}$ and let $j_i:S_i\hookrightarrow Z$ be the inclusions of the codimension-two components. If $\Res_{c_1^2}(\F,Z)=\sum_i\kappa_i[S_i]$, the product formula gives
\[
 \Res_{c_1^3}(\F,Z)=\sum_i\kappa_i(j_i)_*\bigl(c_1(L|_{S_i})\cap[S_i]\bigr).
\]
The coefficients $\kappa_i$ may be transcendental, yet the sum is rational. The algebraic principle is simple: if $Mv=d$, with $M$ symmetric rational and $d$ rational, a complex solution $v$ implies the existence of a rational solution $w$. Then
\[
 v^{\mathsf t}d=v^{\mathsf t}Mw=d^{\mathsf t}w\in\Q,
\]
even if $M$ is singular. The proof expresses the residue in this form modulo rational classes.

On threefolds the system comes from intersection numbers on separatrices after reduction of singularities; the Laurent expansions of formal normal connections supply the terms for divergent weak separatrices. In higher dimensions the matrix entries are homology classes on $Z$. Generic equireduction and comparison of critical cycles on transverse threefolds yield the symmetric system, using the Camacho--Sad and Baum--Bott formulae on dicritical surfaces.

The projective example is on $\PP(\cO\oplus L_1\oplus L_2)$ over an abelian surface $S$. A vertical field of weights $0,\lambda,1$ and local lifts of a constant field $H$ on $S$ generate the foliation. The lifts modulo the vertical field exist when $H$ is in the kernel of the invariant Hermitian form representing $c_1(L_1)-\lambda c_1(L_2)$. The intersection numbers of the line bundles determine a quadratic equation for $\lambda$, and an irrational root gives an irrational residue. We compute all its residues of weight four (Theorem~\ref{thm:ce-characterisation}).

The singular surfaces of this example have codimension two, less than the expected codimension $q+1$. This suggests geometric criteria for rationality. We say that a singularity is \emph{non-degenerate of expected dimension} if locally the foliation is the product of a disc of dimension $n-q-1$ and a foliation by curves on $(\C^{q+1},0)$ generated by a vector field with invertible linear part.

\begin{theoremA}\label{thm:positive}
Let $\F$ be a holomorphic foliation of codimension $q\ge2$ on a complex $n$-fold, $Z$ a compact connected component of $\Sing\F$ and $P$ a rational homogeneous stable polynomial of weight $q+1<d\le n$. The residue $\Res_P(\F,Z)$ is rational in each of the following cases.
\begin{enumerate}[label=\textup{(\roman*)}]
\item $\operatorname{codim}_XZ>2q$.
\item There is a closed analytic subset $D\subset Z$, with $D=\varnothing$ or $\dim D<n-2q$, such that $\F$ has non-degenerate singularities of expected dimension at all points of $Z\setminus D$.
\item $d=n$, and a circle acts holomorphically on a neighbourhood of $Z$, preserving each leaf and without fixed points off $Z$.
\end{enumerate}
\end{theoremA}

For $D=\varnothing$ in (ii) the residue has an explicit formula and vanishes if some transverse eigenvalue ratio is irrational (Proposition~\ref{prop:expected}). The dimension bound on $D$ is sharp for $q=2$: on a non-compact fourfold we construct a foliation by surfaces with singular set a compact connected union of rational curves, non-degenerate of expected dimension except at $30$ points, and
\[
 \Res_{c_1^4}(\F,Z)=3918+6\sqrt2
\]
(Theorem~\ref{thm:expected-irrational}). Whether irrationality occurs in expected codimension on a smooth projective variety remains open (Problem~\ref{prob:expected}).

Secondary characteristic classes give a different restriction: it suffices to test weights at most $2q$.

\Needspace{10\baselineskip}
\begin{theoremA}\label{thm:A-highweights}
Let $\F$ be a holomorphic foliation of codimension $q\ge1$ on a complex $n$-fold and let $Z$ be a compact connected component of $\Sing\F$. Let $P$ be a rational homogeneous stable polynomial of weight $d$ and $J_q\subset\Q[c_1,\ldots,c_q]$ the ideal generated by the monomials of weight greater than $q$. If $\overline P\in J_q^2$ and $q<d\le n$, then $\Res_P(\F,Z)$ is rational. The following assertions also hold.
\begin{enumerate}[label=\textup{(\roman*)}]
\item For $q\ge2$, rationality along $Z$ in all weights $q+2\le d\le n$ is equivalent to rationality for the monomials in $c_1,\ldots,c_q$ of weights $q+2\le d\le\min\{2q,n\}$. Among them it suffices to consider those minimal under divisibility.
\item If $\operatorname{codim}_X Z>2q$, then $\Res_{\overline P}(\F,Z)=0$ for every $q<d\le n$. The residue of $P$ is rational, and is integral for $P\in\Z[c_1,c_2,\ldots]$.
\item For arbitrary $Z$, every rational $P$ of weight $3q<d\le n$ has rational residue. At $d=3q\le n$ the same conclusion holds if the coefficient of $c_q^3$ in $\overline P$ is zero. Otherwise rationality is equivalent to rationality of $c_q(\cN_{\F})|_Z\cap\Res_{c_q^2}(\F,Z)$.
\item If $q\ge3$ and $d=3q-1\le n$, the residue is rational if the coefficient of $c_q^2c_{q-1}$ in $\overline P$ is zero. Otherwise rationality is equivalent to rationality of $c_{q-1}(\cN_{\F})|_Z\cap\Res_{c_q^2}(\F,Z)$.
\end{enumerate}
\end{theoremA}

For $d>q$ the differential character of a basic Bott connection is flat. Its reduction modulo $\Q$ maps under the connecting homomorphism for $(V,V\setminus Z)$ to the negative of the reduced Baum--Bott class. The product of two Bott-vanishing polynomials gives a zero reduced character. If $q\ge2$ and $\operatorname{codim}_X Z=2q$, only $c_q^2$ needs to be tested.

Theorem~\ref{thm:codim-one-all} and the product formula also give a constraint on the normal line of an irreducible singular component.

\begin{corollary}\label{cor:dichotomy}
Let $\F$ be a codimension-one foliation on a complex $n$-fold, $n\ge3$, and let $S$ be an irreducible compact connected component of $\Sing\F$ of dimension $n-2$. Write $\Res_{c_1^2}(\F,S)=\kappa_S[S]$ and $u=c_1(L|_S)$. If $\kappa_S\notin\Q$, then $u\cap[S]=0$ in $H_{2n-6}(S;\Q)$ and $\Res_{c_1^d}(\F,S)=0$ for $3\le d\le n$. If, in addition, $S$ is smooth or projective, then $u=0$ in $H^2(S;\Q)$. In the projective case $L|_S$ is numerically trivial.
\end{corollary}

In particular, on $\PP^n$, $n\ge3$, an irreducible codimension-two component with irrational critical coefficient cannot be a connected component of $\Sing\F$ (Example~\ref{ex:dichotomy}).

The arithmetic substitute for rationality is algebraicity of higher numerical residues. Let $X$ be a smooth connected complex projective $n$-fold, $\F$ a foliation of codimension $q$, and $P$ a rational homogeneous characteristic polynomial of weight $q+1<d\le n$. For a connected component $Z$ of $\Sing\F$ and the class $\gamma\in H^{2(n-d)}(X;\Q)$ of a rational algebraic cycle, put
\[
 r_{P,Z,\gamma}=\langle\gamma|_Z,\Res_P(\F,Z)\rangle.
\]
For an irreducible component $Y$ of codimension $d$, let $\lambda_Y$ be the coefficient of the localised class on the smooth locus of $Y$ away from the other components.

A model over a finitely generated field $K\subset\C$ means a common algebraic model of $X$, $T_{\F}$, $Z$ and a rational algebraic cycle representing $\gamma$, with $Z$ geometrically connected and open and closed in the singular support; for $\lambda_Y$, it means a model of $X$, $T_{\F}$ and $Y$, with $Y$ geometrically integral.

\begin{theoremA}\label{thm:D-arithmetic}
With the above notation we have the following assertions.
\begin{enumerate}[label=\textup{(\roman*)}]
\item The numbers $r_{P,Z,\gamma}$ and $\lambda_Y$ are algebraic over $\Q$.
\item If the respective data admit a common model over a finitely generated subfield $K\subset\C$, as specified above, these numbers belong to $K\cap\overline\Q$.
\item There is a smooth projective variety with a foliation and a marked connected singular component, all defined over a number field, whose rational Betti cohomology with support in the marked component is isomorphic to $H^*_Z(X;\Q)$. After extension of scalars to $\C$, one such isomorphism identifies the distinguished classes simultaneously for all rational homogeneous characteristic polynomials of weight greater than $q+1$.
\end{enumerate}
\end{theoremA}

If $\operatorname{codim}_X Z=d$, then (i) gives
\[
 \Res_P(\F,Z)=\sum_{\dim Y=n-d}\lambda_Y[Y]\in H_{2(n-d)}(Z;\overline\Q),
\]
where $Y$ runs over the maximal-dimensional irreducible components of $Z$. We do not assert algebraicity of the coordinates of an arbitrary residue in a rational homology basis. The theorem also holds on smooth connected quasi-projective varieties for algebraic foliations with compact marked connected singular component.

The bound in (ii) is sharp for the projective example of Theorem~\ref{thm:counterexample}, which can be defined over $\Q(\sqrt2)$ (Remark~\ref{rem:ce-field}). For data over $\Q$ the sum of the numerical residues over a Galois orbit is rational. Together with Theorem~\ref{thm:A-highweights}, the arithmetic theorem reduces rationality ($q\ge2$) for algebraic foliations to finitely many monomials of weight at most $2q$ on smooth projective varieties over number fields (Corollaries~\ref{cor:combined-reduction} and~\ref{cor:arithmetic-borderline}).

Sections~\ref{sec:residues}--\ref{sec:powers} establish the localisation and product formulae and prove Theorem~\ref{thm:A-highweights}. Sections~\ref{s:threefolds} and~\ref{s:arbitrary} prove Theorem~\ref{thm:codim-one-all}; Section~\ref{sec:counterexample}, which can be read after Section~\ref{sec:secondary-localisation}, proves Theorem~\ref{thm:counterexample}. Section~\ref{sec:positive} proves Theorem~\ref{thm:positive} and constructs the example in expected codimension, using the first part of Lemma~\ref{lem:arithmetic-family}. Section~\ref{sec:arithmetic} proves Theorem~\ref{thm:D-arithmetic}.

\section{Baum--Bott residues}\label{sec:residues}

Let $Z$ be a compact connected component of $\Sing\F$, and choose
a neighbourhood $V$ such that $\Sing\F\cap V=Z$. Write
$U=V\setminus Z$ and $N=\cN_{\F}|_U$.
By Atiyah and Hirzebruch \cite[Propositions~(2.6) and~(2.9)]{AH62}, after shrinking $V$, the extension of $\cN_{\F}|_V$ to the sheaf $\mathcal A_V$ of complex-valued real-analytic functions admits a finite locally free resolution $E^\bullet$. Its determinant agrees on $U$ with $L=(\bigwedge^q\cN_{\F})^{\vee\vee}|_V$ \cite[\S2.2]{Grivaux13}. Since $\operatorname{codim}_X Z\ge2$, Alexander duality gives $H^j(V,U;\Z)=0$ for $j<4$. Thus $H^2(V;\Z)\simeq H^2(U;\Z)$. Moreover, the quotient of the two determinant lines, with its given trivialisation on $U$, has zero relative first Chern class. We may therefore choose a smooth identification agreeing with the given one outside a smaller neighbourhood of $Z$.

Our convention is $c(\nabla)=\det(I-K(\nabla)/(2\pi i))$, with $K(\nabla)=\nabla^2$. We use the distinguished localisation of Baum and Bott \cite[\S\S7--9]{BB} in the relative \v{C}ech--de Rham formulation \cite[\S3.5]{CSuwa}. The same construction applies to a non-compact closed singular component whenever a finite real-analytic resolution exists on its isolating neighbourhood; Alexander duality then takes values in Borel--Moore homology. For the critical transverse Grothendieck-residue formula, see \cite[Theorem~1.2]{CL19}.

On the cover $\{U,V\}$ the relative class is represented by
\[
 (0,P(\nabla^1),\CS_P(\nabla^0,\nabla^1)),
\]
where the connections on the resolution over $U$ are compatible with a basic Bott connection, $P(\nabla^0)=0$, and $\nabla^1$ is arbitrary. Independence of the connections follows from Lemma~\ref{lem:bott} below, since two compatible systems are joined by an affine path of compatible systems. For independence of the resolution see \cite{BB}, and also \cite{Su98,BSS09}.

\section{Secondary characteristic classes and distinguished localisation}\label{sec:secondary-localisation}

On $U$ the normal bundle $N$ carries the partial Bott connection along the leaves. The characteristic forms of a basic extension vanish in weights $d>q$, so the corresponding differential characters are flat (cf. \cite[\S7]{CS}).

\begin{theorem}\label{thm:secondary-main}
Every rational homogeneous
characteristic polynomial $P$ of weighted degree $d>q$ determines a
secondary class
\[
 \chi_P(\F|_U)\in H^{2d-1}(U;\C/\Q)
\]
independent of the basic connection. Let
$\rho:\C\to\C/\Q$ be coefficient reduction and let $\delta$ be the
connecting homomorphism for $(V,U)$, with the cone convention $\delta[b]=[(0,b)]$. Then
\begin{equation}\label{eq:mainintro}
 \rho_*\alpha^{\mathrm{BB}}_{P,Z}
   =-\delta\chi_P(\F|_U)
 \quad\text{in }H^{2d}(V,U;\C/\Q).
\end{equation}
Consequently, $\Res_P(\F,Z)$ is rational if and only if
$\chi_P(\F|_U)$ is the restriction of a class in
$H^{2d-1}(V;\C/\Q)$.
\end{theorem}

\subsection{Relative differential characters}

Let $M$ be a smooth manifold and $W\subset M$ open. For a finite family
$E^\bullet=(E^0,\ldots,E^r)$ of smooth complex bundles with connections
$\nabla^i$, we use the virtual class $\sum_i(-1)^i[E^i]$. If
$P\in\Q[c_1,c_2,\ldots]$ is homogeneous of weight $d$, its closed
virtual Chern--Weil form $\omega_P(E^\bullet,\nabla^\bullet)$ represents
$P(E^\bullet)$.

We use the degree convention in which a differential character of
degree $j$ is a homomorphism on smooth $(j-1)$-cycles. Its flat part
is $H^{j-1}(M;\C/\Z)$; curvature and characteristic class are the two
standard maps of differential cohomology
\cite[\S\S1--2]{CS}, \cite[Part~I, \S5]{BBec}. For a complex bundle with connection,
write
$\widehat c_t(E,\nabla)=1+\sum_{j\ge1}\widehat c_j(E,\nabla)t^j$.
For a finite complex of bundles we set
\[
 \widehat c_t(E^\bullet,\nabla^\bullet)
   =\prod_{i=0}^r\widehat c_t(E^i,\nabla^i)^{(-1)^i}.
\]
The inverses are formal, so each coefficient is a finite expression
in differential Chern classes; its curvature is the corresponding
Chern--Weil form. We use the Cheeger--Simons product and the Whitney formula for direct-sum
connections \cite[(1.14), Theorem~4.6]{CS}. For complex connections these constructions use
complex-valued forms and cochains with period lattice $\Z\subset\C$; the Chern--Weil
normalisation gives integral periods. The cochain and transgression formulae are unchanged.
Rational polynomials are evaluated after clearing denominators.

\begin{lemma}\label{lem:relative}
Suppose that $\omega=\omega_P(E^\bullet,\nabla^\bullet)$ vanishes on $W$. Choose $m>0$ with $mP$ integral and represent its differential character by cochains
\begin{equation}\label{eq:charcochain}
 C\in Z^{2d}(M;\Z),\qquad
 H\in C^{2d-1}(M;\C),\qquad
 \ds H=I(m\omega)-C.
\end{equation}
Here $I$ denotes integration of differential forms over smooth singular simplices and $\ds$ is the singular cochain coboundary. Then $H|_W$ modulo $\Z$ is a cocycle representing the flat restriction of this differential character. Put
\[
 \eta=\frac{1}{m}[H|_W\bmod\Q]
 \in H^{2d-1}(W;\C/\Q).
\]
If $\alpha_\omega\in H^{2d}(M,W;\C)$ is represented by $\omega$, then, writing $\rho_{\Z}:\C\to\C/\Z$ and $\rho_{\Q}:\C\to\C/\Q$ for coefficient reduction,
\begin{align}
 \rho_{\Z*}(m\alpha_\omega)&=-\delta[H|_W\bmod\Z]
   &&\text{in }H^{2d}(M,W;\C/\Z),\label{eq:integralcomparison}\\
 \rho_{\Q*}\alpha_\omega&=-\delta\eta
   &&\text{in }H^{2d}(M,W;\C/\Q).\label{eq:relativecomparison}
\end{align}
In particular, $\alpha_\omega$ is rational whenever $\eta$ vanishes. The same conclusion holds if the flat differential character on $W$ is torsion.
\end{lemma}
\begin{proof}
In the relative mapping cone with differential $D(a,b)=(\ds a,a|_W-\ds b)$, the class of $m\omega$ modulo $\Z$ is represented by $(I(m\omega)\bmod\Z,0)$. By \eqref{eq:charcochain}, subtracting $D(H\bmod\Z,0)$ leaves $(0,-H|_W\bmod\Z)$, giving \eqref{eq:integralcomparison}. Reduction to $\C/\Q$ and division by $m$ give \eqref{eq:relativecomparison}. Torsion maps to zero in cohomology with $\C/\Q$ coefficients, and the coefficient exact sequence identifies the kernel of $\rho_{\Q*}$ with the image of rational relative cohomology.
\end{proof}

\subsection{Basic Bott connections}

Let $T_{\F}|_U\subset T_U$ be the regular tangent subbundle. Its involutivity makes
\[
 \nabla^{\mathrm B}_v s=[v,\widetilde s]\bmod T_{\F}
\]
well-defined for a holomorphic leafwise vector field $v$ and a holomorphic normal section $s$, with local lift $\widetilde s$.
A basic connection $\nabla$ extends this partial connection and satisfies
$\nabla^{0,1}=\bar\partial_N$. Such connections exist globally, since the defining conditions are affine and are preserved by partitions of unity.

\begin{lemma}\label{lem:bott}
If $\nabla_0$ and $\nabla_1$ are basic connections on $N$ and $P$ is homogeneous of weight $d>q$, then
\[
 P(K(\nabla_i))=0\quad(i=0,1),\qquad
 \CS_P(\nabla_0,\nabla_1)=0.
\]
Thus for integral $P$ of weight $d>q$ the flat Cheeger--Simons character $\widehat P(N,\nabla)$ is independent of the basic connection.
\end{lemma}
\begin{proof}
In holomorphic Frobenius coordinates $(z_1,\ldots,z_{n-q},w_1,\ldots,w_q)$, the connection matrix in the normal frame $[\partial/\partial w_j]$ has entries in the differential ideal $I=(dw_1,\ldots,dw_q)$, since it is of type $(1,0)$ and annihilates leafwise vectors. As $dI\subset I$ and $I^{q+1}=0$, both $A=\nabla_1-\nabla_0$ and $K(\nabla_t)$, for $\nabla_t=(1-t)\nabla_0+t\nabla_1$, have entries in $I$.

If $P^{(d)}$ is the polarisation of the invariant polynomial defining $P$, the usual Chern--Simons transgression is
\[
 \CS_P(\nabla_0,\nabla_1)
 =d\,\int_0^1P^{(d)}(A,K(\nabla_t),\ldots,K(\nabla_t))\,dt.
\]
Every summand contains $d$ factors with entries in $I$. As $d>q$, it vanishes. The same observation applied to $P^{(d)}(K,\ldots,K)$ gives the asserted Chern--Weil vanishing. The change-of-connection formula for differential characters
\cite[Proposition~2.9]{CS} identifies the difference with the
Chern--Simons transgression modulo integral periods, and hence
proves independence.
\end{proof}

\begin{definition}\label{def:chi}
For a rational polynomial $P$ as in Lemma~\ref{lem:bott}, choose $m>0$ such that $mP$ is integral. The differential character $\widehat{mP}(N,\nabla)$ has zero curvature and hence determines a class
\[
 \xi_{mP}(\F|_U)\in H^{2d-1}(U;\C/\Z).
\]
We define the \emph{reduced Bott character} by
\begin{equation}\label{eq:chi}
 \chi_P(\F|_U)=\frac1m\,\rho'_*(\xi_{mP}(\F|_U))
 \in H^{2d-1}(U;\C/\Q),
\end{equation}
where $\rho':\C/\Z\to\C/\Q$ is the natural homomorphism. The class is independent of $m$: if $m$
is replaced by a multiple $km$, then $\xi_{kmP}=k\xi_{mP}$, and the two expressions agree in
$H^{2d-1}(U;\C/\Q)$. Independence of the basic connection follows from Lemma~\ref{lem:bott}.
\end{definition}

\subsection{Comparison with Baum--Bott localisation}

Shrink $V$ to the interior of a regular neighbourhood of $Z$ in a compatible triangulation and
take a smaller closed regular neighbourhood $K$ of $Z$. Its exterior $W=V\setminus K$ and
$U=V\setminus Z$ have the same homotopy type under inclusion, by the collar of the link. The
restriction $H^*(V,U)\to H^*(V,W)$ is therefore an isomorphism. We use the real-analytic
resolution chosen in Section~\ref{sec:residues} and the relative representative of
\cite[\S3.5]{CSuwa}.

Write $E^\bullet=(E^0,\ldots,E^r)$ for the smooth bundles underlying
the real-analytic resolution. On $U$ it induces an exact sequence
\begin{equation}\label{eq:zsequence}
 0\longrightarrow E^r|_U\longrightarrow\cdots\longrightarrow
 E^0|_U\longrightarrow N\longrightarrow0.
\end{equation}
Let $B^i$ be the successive image bundles in this sequence.
Smooth splittings give
\[
 E^0|_U\simeq N\oplus B^1,\qquad
 E^i|_U\simeq B^i\oplus B^{i+1}\ (1\le i<r),\qquad
 E^r|_U\simeq B^r.
\]
Fix a basic connection $\nabla^{\mathrm B}$ on $N$ and arbitrary
smooth connections on the $B^i$. Direct sums yield a family
$\nabla_0^\bullet$ on $E^\bullet|_U$ compatible with
\eqref{eq:zsequence}. The virtual
Chern--Weil form of $P$ is therefore
$P(\nabla_0^\bullet)=P(\nabla^{\mathrm B})=0$ for $d>q$.

Choose an open neighbourhood $V_1$ of $K$ in $V$ and arbitrary
connections $\nabla_1^\bullet$ on $E^\bullet|_{V_1}$. Restricting the relative \v{C}ech--de Rham cocycle of
\cite[\S3.5]{CSuwa} from $(V,U)$ to $(V,W)$ gives, on the cover
$\{W,V_1\}$, the representative
\[
 (\omega_1,T_{01}),\qquad
 \omega_1=P(\nabla_1^\bullet),\qquad
 T_{01}=\CS_P(\nabla_0^\bullet,\nabla_1^\bullet),
\]
with $dT_{01}=\omega_1$ on $W\cap V_1$. The differential on such
relative pairs is
$D(a,b)=(da,a|_{W\cap V_1}-db)$.

\begin{lemma}\label{lem:cutoff}
With this resolution, there are smooth connections
$\nabla^\bullet$ on $E^\bullet$ over $V$ whose virtual
Chern--Weil form $\omega=P(\nabla^\bullet)$ satisfies
\[
 \omega|_W=0,\qquad
 [\omega]_{(V,W)}=\alpha^{\mathrm{BB}}_{P,Z}
    \quad\text{in }H^{2d}(V,W;\C).
\]
\end{lemma}
\begin{proof}
Choose a regular neighbourhood $K_-$ of $Z$ with
$K_-\subset\operatorname{int}K$ and a smooth function
$\varphi$ supported in $V_1$, equal to $1$ near $K_-$ and to
$0$ on $W$. The set $0<\varphi<1$ is contained in
$K\setminus K_-\subset U\cap V_1$, where both families of
connections are defined. Interpolating there and using
$\nabla_1^\bullet$ near $Z$ and $\nabla_0^\bullet$ away from $Z$
gives smooth global connections $\nabla^\bullet$ on $E^\bullet$.
They agree with $\nabla_0^\bullet$ on $W$, so $\omega|_W=0$.

On $V_1$ let $S_1=\CS_P(\nabla^\bullet,\nabla_1^\bullet)$.
The transgression formula gives
\[
 dS_1=\omega_1-\omega|_{V_1},\qquad
 S_1|_{W\cap V_1}=T_{01}.
\]
Consequently
\[
 (\omega_1,T_{01})-(\omega|_{V_1},0)=D(S_1,0).
\]
The relative \v{C}ech--de Rham representative of the distinguished
Baum--Bott class thus agrees with the supported form $\omega$.
Changing the cut-off with the connections fixed on $W$ gives a transgression zero on $W$, hence a relative primitive. Independence of the fitted systems and resolutions was noted in Section~\ref{sec:residues}.
\end{proof}

For the fitted connections on $W$, the differential Whitney formula \cite[Theorem~4.6]{CS} cancels the factors associated with each image bundle $B^i$ in consecutive degrees of \eqref{eq:zsequence}. Hence
\[
 \prod_{i=0}^{r}\widehat c_t(E^i,\nabla_0^i)^{(-1)^i}
 =\widehat c_t(N,\nabla^{\mathrm B}).
\]
This identity is independent of the auxiliary splittings and connections; in weights greater than $q$, Lemma~\ref{lem:bott} also gives independence of the basic connection.

\begin{proof}[Proof of Theorem~\ref{thm:secondary-main}]
Choose $m>0$ with $mP$ integral, and use the connections of Lemma~\ref{lem:cutoff}. Their form $\omega=P(\nabla^\bullet)$ vanishes on $W$ and represents the distinguished localisation. By the Whitney identity above, the differential character of curvature $m\omega$ restricts to $\widehat{mP}(N,\nabla^{\mathrm B})|_W$. Its reduction modulo $\Q$, divided by $m$, is $\chi_P(\F|_U)|_W$. Lemma~\ref{lem:relative} gives
\[
 \rho_*[\omega]_{(V,W)}
  =-\delta_{(V,W)}\bigl(\chi_P(\F|_U)|_W\bigr).
\]
The homotopy equivalence $W\hookrightarrow U$ identifies the relative groups and connecting maps, proving \eqref{eq:mainintro}. The coefficient and pair exact sequences, together with Alexander duality, give the rationality criterion: $\chi_P$ extends to $V$ if and only if $\rho_*\alpha^{\mathrm{BB}}_{P,Z}=0$. Equivalently, $\chi_P$ vanishes on the kernel of $H_{2d-1}(U;\Q)\to H_{2d-1}(V;\Q)$, since a $\C/\Q$-valued rational linear functional on a subspace extends to the whole space.
\end{proof}

\begin{corollary}\label{cor:stable-rank}
For a rational homogeneous polynomial $P$ of weight $d>q$, put
$\overline P=P(c_1,\ldots,c_q,0,\ldots)$. Then
\[
 \Res_P(\F,Z)-\Res_{\overline P}(\F,Z)
 \in\operatorname{im}\bigl(H_{2(n-d)}(Z;\Q)
       \longrightarrow H_{2(n-d)}(Z;\C)\bigr).
\]
In particular, rationality for $P$ is equivalent to rationality for
$\overline P$. In codimension one $\overline P=a c_1^d$ for some
$a\in\Q$.
\end{corollary}
\begin{proof}
The difference $P-\overline P$ is a rational linear combination of monomials containing a Chern class of index greater than $q$. Their residues are integral by the Nash comparison \cite[Corollary~4.7]{BS}. Thus the difference is rational, and the last assertion follows from homogeneity. The omitted monomials may have nonzero residues.
\end{proof}

\section{Products of Bott-vanishing classes}\label{sec:bott-products}

Set
\[
 A_q=\Q[c_1,\ldots,c_q],\qquad
 J_q=\bigoplus_{d>q}(A_q)_d.
\]
Write $e=\sum_i(-1)^i[E^i]\in K^0(V)$ for the class of the normal resolution. On $U$ it restricts
to $[N]$. When $Q$ has weight greater than $q$, the distinguished localisation is compatible with
multiplication by any homogeneous Chern polynomial $R$:
\begin{equation}\label{eq:module}
 \alpha^{\mathrm{BB}}_{QR,Z}=\alpha^{\mathrm{BB}}_{Q,Z}\smile R(e),
 \qquad \Res_{QR}(\F,Z)=R(e)|_Z\cap\Res_Q(\F,Z).
\end{equation}
Indeed, use the connections of Lemma~\ref{lem:cutoff} for $Q$, $R$ and $QR$. The form $Q(\nabla^\bullet)$ represents the relative class and $R(\nabla^\bullet)$ the absolute class $R(e)$. Their product represents the distinguished class of $QR$ by the same lemma. Relative cup product and the module identity for Alexander duality give \eqref{eq:module}, also for singular $Z$ (cf. \cite[\S\S3.4--3.5]{CSuwa}).

The same module structure is visible on the complement. For a flat differential character $j(v)$
and a character $b$ of even degree, the product is $j(v\smile c(b))$, where $c(b)$ is the
integral characteristic class \cite[(1.14)]{CS}. Clearing denominators and applying the
coefficient map gives
\begin{equation}\label{eq:flat-module}
             \chi_{QR}=\chi_Q\smile R(N)
             \quad\text{in }H^{2\wt(QR)-1}(U;\C/\Q).
\end{equation}
Here the cup product uses the $\Q$-module structure of $\C/\Q$. In particular $R(N)=0$ rationally
implies $\chi_{QR}=0$. This applies to $Q,R\in J_q$ by Bott vanishing: the map from rational to
complex cohomology is injective. Thus all polynomials in $J_q^2$ have rational residues on every
compact singular component, by \eqref{eq:mainintro}. This proves the square-ideal assertion of Theorem~\ref{thm:A-highweights}, including stable polynomials by Corollary~\ref{cor:stable-rank}.

\begin{lemma}\label{lem:bott-weight-bound}
For the weighted polynomial ring $A_q=\Q[c_1,\ldots,c_q]$, with
$\wt(c_j)=j$, one has
\[
 (A_q)_d=(J_q^2)_d\quad(d\ge3q+1),\qquad
 (J_q/J_q^2)_{3q}=\Q\,[c_q^3].
\]
\end{lemma}
\begin{proof}
Let $M$ be a monomial of weight $d\ge3q+1$. Multiply its factors until
their total weight first exceeds $q$. The resulting submonomial $M_1$
has weight between $q+1$ and $2q$, because each factor has weight at
most $q$. The complementary factor $M_2=M/M_1$ has weight at least
$q+1$. Thus $M=M_1M_2\in J_q^2$.

Now let $M$ have weight $3q$. If $M$ contains a factor $c_q$ and some
factor $c_a$ with $a<q$, take $M_1=c_qc_a$. Its weight lies between
$q+1$ and $2q-1$, so the complementary weight is at least $q+1$.
If $M$ contains no $c_q$, the preceding stopping argument gives a
submonomial of weight between $q+1$ and $2q-1$, with the same
conclusion. The only remaining monomial is $c_q^3$. Its nontrivial
factorisations have weights $q$ and $2q$, so it is not in $J_q^2$.
Since $J_q^2$ is a monomial ideal, this also proves the quotient statement.
\end{proof}

\begin{proof}[Proof of Theorem~\ref{thm:A-highweights}]
By Corollary~\ref{cor:stable-rank} it suffices to consider monomials in $A_q$. For part~\textup{(i)}, suppose $q\ge2$ and let $M$ be a monomial of weight at least $q+2$. Choose a divisor $Q$ of $M$ of weight at least $q+2$, minimal under divisibility with this property. Let $j$ be the smallest index of a Chern class occurring in $Q$. By minimality, deleting $c_j$ leaves weight at most $q+1$. Consequently
\[
 q+2\le\wt(Q)\le q+1+j\le2q+1.
\]
If $\wt(Q)=2q+1$, then $j=q$; every factor of $Q$ would therefore be $c_q$. But $2q+1$ is not a multiple of $q$ for $q\ge2$. Hence $\wt(Q)\le2q$. Writing $M=QR$, formula~\eqref{eq:module} gives
\[
 \Res_M(\F,Z)=R(e)|_Z\cap\Res_Q(\F,Z).
\]
If the residues in the interval $q+2\le d\le\min\{2q,n\}$ are rational, so is the right-hand side, since $R(e)$ is rational. Necessity follows by taking the indicated monomials themselves.

For part~\textup{(ii)}, choose a divisor $Q$ minimal with $\wt(Q)>q$. Deleting any one factor
leaves weight at most $q$, hence $\wt(Q)\le2q$. If $c=\operatorname{codim}_X Z>2q$, the target of
$\Res_Q$ has degree $2(n-\wt(Q))>2\dim_{\C}Z$ and is zero. By \eqref{eq:module}, the residue of every multiple of $Q$ also vanishes. The integral assertion follows from the rank correction in
Corollary~\ref{cor:stable-rank}. At $c=2q$ the same argument gives vanishing for all minimal divisors except those of weight $2q$. Such a divisor must have smallest index $q$, hence is $c_q^2$. This proves
the assertion following the theorem.

For part~\textup{(iii)}, Lemma~\ref{lem:bott-weight-bound} and \eqref{eq:flat-module} give
$\chi_{\overline P}=0$ in weights above $3q$. At weight $3q$ write $\overline P=a c_q^3+R$, with
$R\in J_q^2$. The residue of $R$ is rational, and \eqref{eq:module} identifies the residue of
$c_q^3$ with the cap product in the statement.

For part~\textup{(iv)}, assume $q\ge3$ and consider weight $3q-1$. If a monomial contains both $c_q$ and $c_j$ with $j\le q-2$, their product has weight in $[q+1,2q-2]$, and its complement has weight at least $q+1$. If $c_q$ occurs and every index is at least $q-1$, four factors would have weight at least $q+3(q-1)>3q-1$; the only possibility is $c_q^2c_{q-1}$. If $c_q$ does not occur, take a divisor minimal of weight greater than $q$. Its weight is at most $2q-1$, with equality only if every index in it is $q-1$. As $q-1$ does not divide $2q-1$, its weight is at most $2q-2$, giving the required factorisation. Formula~\eqref{eq:module} identifies the exceptional residue with $c_{q-1}(e)|_Z\cap\Res_{c_q^2}(\F,Z)$.
\end{proof}

\section{Powers of the first Chern class}\label{sec:powers}

For a compact connected singular component $S$, put $L=(\bigwedge^q\cN_{\F})^{\vee\vee}$. The first Chern form of a resolution is that of its determinant, also along a path of connections. By Section~\ref{sec:residues} we may therefore compute the localisation of $c_1^d$ on $L$, using the determinant Bott connection on the regular locus. Taking $Q=c_1^{q+1}$ in \eqref{eq:module} gives, for $m=d-q-1\ge0$,
\begin{equation}\label{eq:det-product}
 \Res_{c_1^d}(\F,S)=c_1(L|_S)^m\cap\Res_{c_1^{q+1}}(\F,S).
\end{equation}
For $q=1$ on smooth projective varieties see also \cite[Proposition~3.7]{Barbassa}.

\begin{corollary}\label{cor:kappa}
If $S$ is irreducible of dimension $n-q-1$, its critical residue is of the form $\Res_{c_1^{q+1}}(\F,S)=\kappa_S[S]$, with $\kappa_S\in\C$. For $q+1<d\le n$ we have
\[
\Res_{c_1^d}(\F,S)=\kappa_S\; c_1(L|_S)^{\,d-q-1}\cap[S].
\]
In particular $\Res_{c_1^d}(\F,S)$ is rational if $\kappa_S\in\Q$, and it
vanishes if $c_1(L|_S)=0$ in $H^2(S;\Q)$. If $\dim S<n-q-1$, then
$\Res_{c_1^d}(\F,S)=0$ for every $d>q$.
\end{corollary}

\begin{proof}
In degree $2(n-q-1)$ the homology of $S$ is generated by $[S]$ in the first case and vanishes in the second. Apply \eqref{eq:det-product} and use the integrality of $c_1(L|_S)$.
\end{proof}

\medskip
Suppose $q=1$, $n\ge3$, and $S$ is an irreducible compact connected component of $\Sing\F$ of dimension $n-2$. With the notation of Corollary~\ref{cor:dichotomy}, the product formula reads
\begin{equation}\label{eq:weight-three}
 \Res_{c_1^3}(\F,S)=\kappa_S u\cap[S].
\end{equation}
Since $u\cap[S]$ is rational, the weight-three residue is rational precisely when $\kappa_S\in\Q$ or $u\cap[S]=0$.

\begin{proof}[Proof of Corollary~\ref{cor:dichotomy}]
Theorem~\ref{thm:codim-one-all} and \eqref{eq:weight-three} imply $u\cap[S]=0$ when $\kappa_S\notin\Q$. For $3\le d\le n$ the product formula gives $\Res_{c_1^d}(\F,S)=\kappa_S u^{d-3}\cap(u\cap[S])=0$. If $S$ is smooth, Poincar\'e duality gives $u=0$. If $S$ is projective, put $m=\dim S$ and choose an ample class $h$. For $m=1$, $u\cap[S]=0$ means that $L|_S$ has degree zero. For $m\ge2$, pairing with $h^{m-1}$ and $uh^{m-2}$ gives
\[
 \langle uh^{m-1},[S]\rangle=\langle u^2h^{m-2},[S]\rangle=0.
\]
The Hodge index theorem for integral projective varieties gives numerical triviality of $L|_S$. In either dimension some positive tensor power of $L|_S$ is then algebraically trivial \cite[p.~1169, Theorem~5.20 and the preceding paragraph]{YZ17}. Hence $u=0$ in $H^2(S;\Q)$, even if $S$ is singular.
\end{proof}

\begin{example}\label{ex:dichotomy}
Let $S$ be a compact connected complex manifold of dimension $n-2$ and take $X=S\times\C^2$. For $\lambda\in\C^*$ the form $\lambda y\,dx-x\,dy$ defines a foliation with singular set $S\times\{0\}$ and $\kappa_S=2+\lambda+\lambda^{-1}$. Here $L$ is trivial and $\kappa_S$ can be transcendental.

On $\PP^n$, $n\ge3$, the normal line bundle of a codimension-one foliation of degree $e$ is $\cO(e+2)$. By ampleness and Corollary~\ref{cor:dichotomy}, any irreducible connected component of the singular set of dimension $n-2$ has rational critical coefficient. Consider the logarithmic form
\[
 \sum_{k=1}^m\lambda_k\frac{df_k}{f_k},\qquad \sum_{k=1}^m\lambda_k\deg f_k=0,
\]
where the hypersurfaces $f_i=0$ are general of degrees $d_i$ and the nonzero residues are general subject to the displayed relation. Put $D=\sum_i d_i$, so that $L=\cO(D)$. Away from the polar divisor, varying the first jet of $f_1$ varies the form surjectively at a fixed point, so its zeros there are isolated for general data. Along the divisor the cleared form vanishes precisely on the complete intersections $S_{ij}=\{f_i=f_j=0\}$. Their transverse type $\lambda_i\,dx/x+\lambda_j\,dy/y$ gives
\[
 \kappa_{ij}=2-\frac{\lambda_i}{\lambda_j}-\frac{\lambda_j}{\lambda_i}.
\]
For $m=2$, $S_{12}$ is a connected component and the ratio $\lambda_1/\lambda_2=-d_2/d_1$ is rational. For $m\ge3$, the coefficients $\kappa_{ij}$ need not be rational, but the $S_{ij}$ lie in the same connected component $Z$. Indeed, if $h$ is the hyperplane class, then for distinct $i,j,k$ the nonempty triple intersection gives
\[
 d_k h\cap[S_{ij}]=[S_{ij}\cap S_{ik}]=d_j h\cap[S_{ik}]
 \quad\text{in }H_{2n-6}(Z;\Q).
\]
Thus $\beta=(h\cap[S_{ij}])/(d_i d_j)$ is independent of the pair. The cancellation takes place in the homology of $Z$ itself, since
\[
 \sum_{i<j}d_i d_j\kappa_{ij}
 =D^2-\Bigl(\sum_i d_i\lambda_i\Bigr)\Bigl(\sum_i d_i/\lambda_i\Bigr)=D^2,
 \qquad \Res_{c_1^3}(\F,Z)=D^3\beta.
\]
\end{example}

\section{Codimension one on threefolds}\label{s:threefolds}

\begin{theorem}\label{thm:dim3}
Let $\F$ be a codimension-one holomorphic foliation on a complex threefold $X$, and let $Z$ be a compact connected component of $\Sing\F$. Then $\Res_{c_1^3}(\F,Z)$ is rational, and so is every higher residue along $Z$.
\end{theorem}

By \eqref{eq:det-product},
\[
 \deg\Res_{c_1^3}(\F,Z)=\sum_i\kappa_i\deg(L|_{B_i}),
\]
where $B_i$ is the normalisation of the $i$-th irreducible curve in $Z$ and $\kappa_i$ is its critical coefficient. Corollary~\ref{cor:stable-rank} accounts for the other monomials of weight three. Rationality of the sum will follow from the next elementary lemma, applied here with $\mathsf H=\Q$ and in Section~\ref{s:arbitrary} to homology groups.

\begin{lemma}\label{lem:quadratic-classes}
Let $\mathsf H$ be a $\Q$-vector space, $Q$ a finite symmetric matrix with entries in $\mathsf H$ and $v$ a complex vector. If the entries of $Qv$ belong to $\mathsf H\subset\mathsf H\otimes_\Q\C$, then $v^{\mathsf t}Qv\in\mathsf H$.
\end{lemma}
\begin{proof}
The rational linear system $Qw=Qv$ in $w$ has the complex solution $v$, hence a rational solution $w$. By symmetry, $v^{\mathsf t}Qv=v^{\mathsf t}Qw=w^{\mathsf t}Qv\in\mathsf H$.
\end{proof}

\subsection{Blowing up the singular set}
Let $Z$ be a compact connected component of $\Sing\F$, $Y\subset Z$ a compact connected complex submanifold of codimension at least two in $X$, and $\pi:X'\to X$ the blow-up along $Y$, with exceptional divisor $E$. Let $\F'$ be the strict transform. If $\omega$ is a local defining section of $\Omega^1_X\otimes L$ and $m\ge0$ is the order of $\pi^*\omega$ along $E$, then $\F'$ is defined by $\pi^*\omega$ divided by the $m$-th power of an equation of $E$. Thus
\begin{equation}\label{eq:blowup-L}
 L'=\pi^*L\otimes\cO_{X'}(-mE),
\end{equation}
where $L'$ is the normal determinant of $\F'$, since the divided form has zeros of codimension at least two. Away from $E$ the map $\pi$ is biholomorphic, so $\Sing\F'\cap\pi^{-1}(Z)$ is compact and is a union of connected components $Z'_1,\ldots,Z'_r$ of $\Sing\F'$.

\begin{lemma}\label{lem:blowup-mod-Q}
In this situation, for a codimension-one foliation on an $n$-fold, $n\ge3$,
\[
 \pi_*\Bigl(\sum_{k=1}^r(\iota_k)_*\Res_{c_1^3}(\F',Z'_k)\Bigr)-\Res_{c_1^3}(\F,Z)\in\operatorname{im}\bigl(H_{2n-6}(Z;\Z)\to H_{2n-6}(Z;\C)\bigr),
\]
where $\iota_k$ denotes the inclusion of $Z'_k$ in $\pi^{-1}(Z)$. In dimension three the difference of degrees is $m^3\deg N_{Y/X}-3m^2\deg(L|_Y)$ for a curve centre and $-m^3$ for a point centre. If the higher residues are rational along each $Z'_k$, they are rational along $Z$.
\end{lemma}

\begin{proof}
Let $V$ be an isolating neighbourhood of $Z$, $V'=\pi^{-1}(V)$ and $K\Subset V$ a closed regular neighbourhood of $Z$ in a compatible triangulation. Choose a connection $\nabla$ on $L|_V$ which is basic outside $K$. By Lemma~\ref{lem:cutoff}, $c_1(\nabla)^3$ represents the image $\alpha$ of the localised class in $H^6(V,V\setminus K;\C)$. Off $E$ the canonical trivialisation of $\cO(-mE)$ in \eqref{eq:blowup-L} identifies the two partial Bott connections. Choose a connection on $\cO(E)$ trivial in its canonical frame outside a tubular neighbourhood of $E$ contained in $\pi^{-1}(\operatorname{int}K)$. Its first Chern form $\eta$ represents the Thom class of $E$. The induced connection $\nabla'$ on $L'$ is basic outside $\pi^{-1}(K)$. By the same cut-off argument and Lemma~\ref{lem:bott}, the form $c_1(\nabla^\prime)^3$ represents the sum $\alpha'$ of the localised classes of the $Z'_k$ with support enlarged to $\pi^{-1}(K)$. Thus
\[
 \alpha'-\pi^*\alpha=\bigl[-3m\,\pi^*c_1(\nabla)^2\wedge\eta+3m^2\,\pi^*c_1(\nabla)\wedge\eta^2-m^3\eta^3\bigr].
\]
The right-hand side is an integral polynomial in $\pi^*c_1(L)$ and the relative Thom class of $E$. By Alexander duality and the projection formula for the degree-one map $\pi$, the difference in the statement maps to an integral class on $K$. Since $K$ retracts onto $Z$, it is integral on $Z$.

The same proof works with a compact analytic support $A$ containing the singular set in the chosen neighbourhood and with any smooth centre contained in $A$. One uses $A$ and $\pi^{-1}(A)$ throughout, enlarging the supports of the distinguished classes by functoriality. The calculation uses the identification of the two basic connections only off $\pi^{-1}(A)$. In particular it applies successively to centres over $Z$, including centres meeting the regular locus.

In dimension three the first term integrates to zero as $\dim Y\le1$. For a curve centre we have $\pi^*c_1(L)\cdot E^2=-\deg(L|_Y)$ and $E^3=-\deg N_{Y/X}$. For a point centre the corresponding numbers are $0$ and $1$. This gives the asserted degrees. The last claim follows from the preservation of rational classes under proper push-forward, Theorem~\ref{thm:A-highweights}\textup{(iii)} and Corollary~\ref{cor:stable-rank}.
\end{proof}

\subsection{Simple components}

\begin{definition}\label{def:simple-convergent}
Let $\dim X=3$. A compact connected component $Z$ of $\Sing\F$ is \emph{simple with convergent separatrices} if there is a finite set $Z_3\subset Z$ with the following properties.
\begin{enumerate}[label=\textup{(\alph*)}]
\item Near each point of $Z\setminus Z_3$, $\F$ is the product of $\C$ with a reduced planar singularity, non-degenerate or a saddle-node, whose two separatrices are convergent.
\item At each point of $Z_3$ there are coordinates $(x,y,z)$ in which the three coordinate planes are invariant and $\Sing\F$ is the union of the three coordinate axes.
\end{enumerate}
\end{definition}

By \cite[Part~II, Proposition~5.1, Remark~5.2 and Propositions~5.3--5.5]{CanoCerveau}, a non-dicritical simple singular point in a threefold satisfies (a) or (b) as soon as its formal separatrices converge, and this is automatic in the absence of saddle-nodes.

\begin{theorem}\label{thm:simple-convergent}
Let $\F$ be a codimension-one foliation on a threefold, and let $Z$ be a compact connected component of $\Sing\F$ along which the singularities are simple with convergent separatrices. Then $Z$ is a finite union of compact curves $C_1,\ldots,C_r$. Write $d_i=\deg(L|_{C_i})$ and let $\kappa_i$ be the critical coefficient of $C_i$. For a transverse saddle-node let $k_i+1$ be its Milnor number and $\lambda_i$ its weak Camacho--Sad index. Otherwise put $k_i=0$. Then
\[
 \deg\Res_{c_1^3}(\F,Z)=\sum_i\kappa_i d_i=\sum_a\nu_a^{\mathsf t}M_a\nu_a+\sum_i k_i d_i\ \in\ \Q,
\]
where $a$ runs over the separatrix sheets defined in the proof, $M_a$ is the integral intersection matrix of the curves in the sheet $\Sigma_a$, and $\nu_a$ is the vector of their coefficients in $c_1(L|_{\Sigma_a})$. In particular every higher residue along $Z$ is rational.
\end{theorem}

\begin{proof}
The compact irreducible curves $C_i$ are the closures of the components of $Z\setminus Z_3$. The first equality is \eqref{eq:det-product}.

At a point of $Z\setminus Z_3$ take the union of the two smooth invariant surface germs, and at a point of $Z_3$ the union of the three invariant planes. These unions agree along the singular branches: each plane contains two axes, and at a general point of an axis the two planes containing it are precisely the two transverse separatrix germs. At a regular point of the foliation, invariant hypersurface germs meeting at that point agree by Frobenius coordinates. Consequently, after shrinking the finitely many neighbourhoods of the compact set, these local unions define a reduced analytic hypersurface germ along $Z$. Its normalisation $\widehat\Sigma$ separates the smooth local branches, is smooth, and maps by an immersion $\iota:\widehat\Sigma\to X$. Its connected components are the \emph{sheets} $\Sigma_a$. The map on the inverse image of $Z$ is finite, so the preimage in each sheet is a compact union of curves $\widetilde C$, each mapping onto some $C_i$ with degree $e_{\widetilde C}\in\{1,2\}$. The same construction applies if only the convergent planes and convergent transverse separatrices are retained, provided their germs match along the axes. When both separatrices converge along $C_i$, the preimage consists of two curves of degree one, or one curve of degree two if the monodromy exchanges the separatrices. The degree-two case can occur only for non-degenerate types with coinciding Camacho--Sad indices: the indices are reciprocal and, for reduced singularities, their common value must be $-1$. At a saddle-node the strong and weak separatrices are distinguished by the nonzero and zero eigenvalues, respectively, even when their indices coincide. If the weak separatrix diverges, the strong one gives a single curve of degree one.

Let $h=0$ define a local branch of the immersion at a chosen point of $\Sigma_a$. Write $\omega=g\,dh+h\eta$. The restriction of $g$ is a section of $N^*_{\Sigma_a}\otimes\iota^*L$, where $N_{\Sigma_a}$ is the normal bundle of the immersion. Its zero divisor is supported on the curves $\widetilde C$. The transverse linear part gives order $m_{\widetilde C}=1$ in the non-degenerate case. For a saddle-node the formal orbital normal form $y(1+\lambda x^k)dx-x^{k+1}dy$ gives orders $1$ and $k+1$ on the strong and weak sheets, respectively. Off $\iota^{-1}(Z)$ the sheet is locally a leaf. In the normal frame dual to $dh$ its Bott connection has form $\alpha=\eta/g$ restricted to the sheet. It is flat there, and on a positively oriented small circle transverse to $\widetilde C$ its period divided by $2\pi i$ equals $-\operatorname{CS}_{\widetilde C}$, by the residue formula for the Camacho--Sad index \cite[\S2, p.~531]{Brunella97}. With our Chern convention, the coefficient of the localised first Chern class is the negative of this period: one may extend the connection smoothly across the transverse disc and apply Stokes' formula. Since the relative group in degree two is generated by the Thom classes of the divisor branches (by Alexander duality), this determines the class even at their crossings. Adding the divisor of $g$ gives, in $H^2(\Sigma_a;\C)$,
\[
 c_1(\iota^*L|_{\Sigma_a})=\sum_{\widetilde C\subset\Sigma_a}\nu_{\widetilde C}\,[\widetilde C],\qquad \nu_{\widetilde C}=\operatorname{CS}_{\widetilde C}+m_{\widetilde C}.
\]
Pairing with the curves gives $M_a\nu_a=\widetilde d_a$, where $M_a$ is the intersection matrix of the curves of $\Sigma_a$ and $\widetilde d_a$ has entries $\deg(\iota^*L|_{\widetilde C})=e_{\widetilde C}\,d_i\in\Z$.

In the non-degenerate case the two Camacho--Sad indices are reciprocal. Thus $\kappa=2+\operatorname{CS}'+\operatorname{CS}''=\nu'+\nu''$. For a saddle-node use the formal orbital normal form $x^{k+1}\partial_x+y(1+\lambda x^k)\partial_y$. The Grothendieck residue of the squared trace is the coefficient of $x^k$ in $(1+(k+1+\lambda)x^k)^2/(1+\lambda x^k)$, namely $2k+2+\lambda$. This computation in the completed local ring is valid since the residue is determined by finite jets. The strong and weak indices are respectively $0$ and $\lambda$ (the weak connection form is $-dx/x^{k+1}-\lambda\,dx/x$). Thus $\nu_{\mathrm s}=1$, $\nu_{\mathrm w}=\lambda+k+1$ and $\kappa=\nu_{\mathrm s}+\nu_{\mathrm w}+k$. In either case we obtain
\[
 \kappa_id_i=\sum_{\widetilde C\mapsto C_i}\nu_{\widetilde C}\,e_{\widetilde C}\,d_i+k_id_i .
\]
Summing over $i$ and regrouping by sheets gives the asserted identity, since $\nu_a^{\mathsf t}\widetilde d_a=\nu_a^{\mathsf t}M_a\nu_a$.

Since the entries of $M_a$, $\widetilde d_a$, $k_i$ and $d_i$ are integers, Lemma~\ref{lem:quadratic-classes} shows that the sum is rational. The Nash comparison gives rationality for the remaining weight-three monomials.
\end{proof}

\subsection{Divergent saddle-node corners}

For divergent weak separatrices we work directly with the formal normal forms in \cite[Proposition~46 and Definition~13]{Cano04}. At a simple point of dimensional type three, the only possible case with two weak branches in the same plane is type B with two resonant variables. After permutation, division by a formal unit and rescaling the non-unit series, its equation takes the form
\[
 \Omega=xyz\left[p\frac{dy}{y}+q\frac{dz}{z}+\psi(T)\left(\frac{dx}{x}+b\frac{dy}{y}\right)\right],\qquad T=y^pz^q,
\]
where $p,q$ are coprime positive integers and $s=\operatorname{ord}_0\psi\ge1$. Indeed, the coefficient of $dx/x$ in the residual spectrum is nonzero; any logarithmic term in $dz/z$ in the perturbation is a combination of $dT/T$ and $dy/y$, and its $dT/T$ term is absorbed into a unit. Write $1/\psi(T)=\sum_{j\ge-s}c_jT^j$, $c_{-s}\ne0$, and put $R(T)=\sum_{j\ne0}c_jT^j/j$. Division by $xyz\psi(T)$ gives the closed formal meromorphic form
\begin{equation}\label{eq:vi-closed}
 \Theta=\frac{dx}{x}+(b+pc_0)\frac{dy}{y}+qc_0\frac{dz}{z}+dR(T).
\end{equation}
This is the case corresponding to (vi) in \cite[Part~II, Proposition~4.4]{CanoCerveau}.

\begin{lemma}\label{lem:vi-indices}
In the formal coordinates, the axes $A_z=\{x=y=0\}$ and $A_y=\{x=z=0\}$ have saddle-node data
\[
 (k_z,\lambda_z)=(ps,-b-pc_0),\qquad (k_y,\lambda_y)=(qs,-qc_0).
\]
Their common weak plane is $x=0$. Writing $\Omega=g\,dx+x\eta$ one has, on this plane,
\[
 g=yz\psi(T),\qquad
 \left.\frac{\eta}{g}\right|_{x=0}=-\lambda_z\frac{dy}{y}-\lambda_y\frac{dz}{z}+dR(T).
\]
\end{lemma}

\begin{proof}
The two displayed identities follow by multiplication of \eqref{eq:vi-closed} by $xyz\psi(T)$. In the field of formal Laurent series in the parameter of either axis, the order of $g$ in the normal variable is respectively $ps+1$ or $qs+1$, and the residue of the connection in that variable is respectively $b+pc_0$ or $qc_0$. The signs follow from the convention that the weak Camacho--Sad index is minus that residue. The formal graph and its finite Laurent coefficients identify these with the analytic transverse invariants below.
\end{proof}

Convergence of separatrices propagates through simple points of dimensional type three. The following lemma adapts the argument of \cite[Part~II, Propositions~5.4 and~5.5]{CanoCerveau}.

\begin{lemma}\label{lem:corner-propagation}
Let $\F$ be a codimension-one foliation germ at $P\in\C^3$ whose singular set is the union of three smooth analytic curves $Y_1,Y_2,Y_3$ through $P$ with linearly independent tangents. Suppose that along each $Y_j\setminus\{P\}$ the foliation is the product of $\C$ with a reduced planar singularity. Let $S$ be a smooth formal invariant surface at $P$ containing $Y_1$ and $Y_2$. Then the following assertions hold.
\begin{enumerate}[label=\textup{(\alph*)}]
\item The formal graph of $S$ transverse to $Y_1$ has coefficients holomorphic on a common disc in the branch parameter, and defines a family of formal separatrices on the punctured disc.  
\item If the selected separatrix converges at one point of this punctured disc, then $S$ converges.
\end{enumerate}
\end{lemma}

\begin{proof}
Choose analytic coordinates $(u,v,w)$ with $Y_1=\{u=w=0\}$, $Y_2=\{v=w=0\}$ and $Y_3=\{u=v=0\}$. Then $S=\{w=\varphi(u,v)\}$ with $\varphi\in uv\,\C[[u,v]]$. Write $\varphi=\sum_{i\ge1}a_i(v)u^i$ with $a_i\in v\,\C[[v]]$. Along $Y_1\setminus\{P\}$ the transverse linear part in $(u,w)$ is reduced, so its two eigenvalues are distinct. The eigenline tangent to $S$ is meromorphic at $v=0$: the eigenvalue ratio is constant on the punctured disc by the product structure, and the two distinct eigenvalues are holomorphic multiples of the trace, except in the trace-zero case, when a local square root of the discriminant gives them. In the latter case the formal eigenvalue along the chosen formal plane is a power series, so the square root is holomorphic at $0$. Solving the eigenvector equation over the field of meromorphic germs expresses its slope as a quotient of holomorphic functions. The formal graph of $S$ implies that this slope has no pole at $0$ and has value $0$ there. Thus $a_1(v)$ is holomorphic on a disc, and the analytic change $w\mapsto w-a_1(v)u$, which preserves the three axes, gives $a_1=0$.

Write $\omega=A\,du+B\,dv+C\,dw$. Invariance of $S$ gives $A(u,v,\varphi)+C(u,v,\varphi)\,\partial_u\varphi=0$. Since $\omega$ vanishes on $Y_1$ and $S$ is tangent to $\{w=0\}$ along $Y_1$, we have $A(0,v,0)=C(0,v,0)=\partial_uA(0,v,0)=0$. On a transverse slice $v=\mathrm{const.}$ the associated vector field is $C\partial_u-A\partial_w$. Let $\mu_u(v)=\partial_uC(0,v,0)$ and $\mu_w(v)=-\partial_wA(0,v,0)$ be the eigenvalues of the transverse linear part along $Y_1$, the first one tangent to $S$. Comparing the coefficients of $u^i$, $i\ge2$, gives
\begin{equation}\label{eq:corner-recursion}
 c_i(v)\,a_i(v)=\Phi_i(v),\qquad c_i=i\,\mu_u-\mu_w,
\end{equation}
where $\Phi_i$ is a polynomial in $a_2,\ldots,a_{i-1}$ whose coefficients are Taylor coefficients in $(u,w)$ of $A$ and $C$, analytic on a fixed disc $|v|<\varepsilon$. No derivative in $v$ occurs: this equation is the vanishing of the pull-back of $\omega$ on $\partial_u$. The second tangential equation, involving $\partial_v$, holds coefficientwise by formal invariance and hence, once the coefficients are holomorphic, by the identity theorem. Along $Y_1\setminus\{P\}$ the eigenvalue ratio of the reduced transverse type is constant: it is a non-degenerate ratio $\mu_w/\mu_u=r\notin\Q_{>0}$, or one of the two eigenvalues vanishes identically. Hence, after shrinking $\varepsilon$, $c_i(v)=v^me_i(v)$ with a fixed $m\ge0$ and $e_i$ without zeros on $|v|<\varepsilon$: $e_i$ is $(i-r)$ times a fixed unit, or $i$ times, or minus, a fixed unit. By induction, $\Phi_i$ is analytic on $|v|<\varepsilon$, so $a_i=\Phi_i/(v^me_i)$ is meromorphic there with at most a pole at $0$. Since $a_i$ is a formal power series, it is analytic on $|v|<\varepsilon$.

The radius just obtained is independent of $i$. At this stage we have proved only that $\varphi\in\cO(\{|v|<\varepsilon\})[[u]]$. The two invariance equations thus define a formal graph in the completion along the punctured branch, with holomorphic coefficients in $v$. In a local analytic product chart, this graph is the product with the unique formal planar separatrix in the selected eigenline: uniqueness follows from the same non-resonant coefficient recursion, and the product graph solves both equations. In particular, convergence is locally constant on the punctured disc, since it is invariant under the analytic product identifications. If convergence holds at one point, the convergent graphs agree on overlaps by uniqueness and give an analytic surface germ along the punctured branch. Fix $0<\rho<\varepsilon$. Over the compact circle $|v|=\rho$ this surface is a graph $w=\psi(u,v)$ for $|u|<r_0$, with $|\psi|\le K$. At each such $v$, the coefficients of $\psi$ in $u$ satisfy the recursion~\eqref{eq:corner-recursion}, whose solution is unique because $c_i(v)\ne0$. Hence $\psi(u,v)=\sum_ia_i(v)u^i$, and Cauchy's estimates give $|a_i(v)|\le Kr_0^{-i}$ on $|v|=\rho$. By the maximum principle the same bound holds on $|v|\le\rho$, and $\varphi$ converges on $\{|u|<r_0,\ |v|<\rho\}$.
\end{proof}

At a simple point of dimensional type three the singular set consists of three smooth analytic branches with independent tangents \cite[Section~4.2, p.~1001]{Cano04}, which can be straightened simultaneously. Along each branch the first normal jet of the defining form is a linear form with holomorphic coefficients in the branch parameter; it agrees, up to a unit and a linear change of normal coordinates, with the transverse linear part in the product charts, because a change of product coordinates preserving the branch ideal $I$ acts on first jets through $I/I^2$. Hence the transverse linear vector fields are conjugate over $\C((t))$ up to a scalar, and the vanishing of an eigenvalue, the eigenvalue ratio and the eigenlines agree with those of the formal normal forms. In particular the eigenline of a formal invariant plane selects the corresponding planar separatrix along the punctured branch, as used in Lemma~\ref{lem:corner-propagation}.

In type A, and in type B with three resonant variables, all axes have non-degenerate reduced transverse type. In type B with one resonant variable, say $z$, the axis $x=y=0$ is non-degenerate, so the planes $x=0$ and $y=0$ converge by Lemma~\ref{lem:corner-propagation}; $z=0$ is strong along its other two axes. In type B with two resonant variables $y,z$, the axis $y=z=0$ is non-degenerate, and the planes $y=0$ and $z=0$ are strong along their saddle-node axes. The remaining plane $x=0$ is weak along both axes, and by the same lemma it converges if and only if the weak separatrix converges along either of them.

\begin{lemma}\label{lem:formal-weak-degrees}
Let $C_i$ be a compact irreducible singular curve of the simple component under consideration, with divergent weak separatrix of transverse saddle-node type $(k_i,\lambda_i)$. Let $B_i\to C_i$ be its normalisation and put $d_i=\deg(L|_{B_i})$. For each point $P$ of $B_i$ over a type B corner with two resonant variables, denote by $C_{j(P)}$ the component containing the other singular branch in the formal weak plane. There are holomorphic line bundles $H_i,W_i$ on $B_i$ whose fibres are the normal line to the formal weak plane and the normal line to the branch inside that plane, respectively. Put $h_i=\deg H_i$ and $w_i=\deg W_i$. Then
\begin{align}
 d_i&=h_i+(k_i+1)w_i+\sum_P(k_{j(P)}+1),\label{eq:formal-det-degree}\\
 h_i-\lambda_iw_i&=\sum_P\lambda_{j(P)}.\label{eq:formal-bott-degree}
\end{align}
In particular, with $\nu_i=\lambda_i+k_i+1$,
\begin{equation}\label{eq:formal-weak-matrix}
 d_i=\nu_i w_i+\sum_P\nu_{j(P)}.
\end{equation}
\end{lemma}

\begin{proof}
Work on $B_i$, counting the two branches of a self-crossing separately. All expansions are in a parameter normal to the chosen branch.

Off the corners the unique formal weak separatrices agree in product charts. At a corner choose analytic coordinates $(u,t,v)$ with the selected branch $u=v=0$ and its partner $t=v=0$. By Lemma~\ref{lem:corner-propagation}\textup{(a)}, the coefficients in $u$ of the formal weak plane $v=\varphi(u,t)$ are holomorphic on a common disc in $t$. For $t\ne0$ the graph agrees with the selected weak separatrix by uniqueness. These charts are therefore compatible along $B_i$, even when the series in $u$ diverges.

Write $f=0$ for the equation of the formal surface in such a chart (at a corner, $f=v-\varphi(u,t)$), and $u=0$ for the branch in the surface. On overlaps of surface charts write $f_b=a_{ba}f_a$ in the ambient completion and $u_b=v_{ba}u_a$ on the formal surface, with $a_{ba}$ and $v_{ba}$ units. The restrictions $a_{ba,0}$ and $v_{ba,0}$ to the branch are holomorphic units. They give the conormal line transitions, so their inverses define $H_i$ and $W_i$. In particular their degrees are integers. Only the first jets of the formal surface are required for this construction.

In a local frame of $L$ write $\omega=g\,df+f\eta$ and restrict $g$ to the formal surface. If the local scalar representatives satisfy $\omega_b=b_{ba}\omega_a$, then $g_b=(b_{ba}/a_{ba})g_a$ on the surface. On the punctured branch the planar saddle-node formula gives $\operatorname{ord}_u g=k_i+1$. At a corner we use the inclusions $\C\{t\}[[u]]\subset\C[[t]][[u]]\subset\C((t))[[u]]$. The change from Cano's formal coordinates preserves the branch ideal on the surface and changes $g$ by a formal unit. Hence the order in $u$ calculated at the corner is also $k_i+1$: the first nonzero coefficient of $g$ in $u$ over the formal Laurent field is the Taylor series of the corresponding coefficient of the graph with holomorphic dependence on $t$. In particular the formal integers in Lemma~\ref{lem:vi-indices} are the analytic transverse integers. The leading coefficient along the branch is therefore a section of
\[
 H_i^\vee\otimes L|_{B_i}\otimes(W_i^\vee)^{\otimes(k_i+1)}.
\]
It is nonzero off the corners. At a passage $P$, Lemma~\ref{lem:vi-indices} gives $g=u^{k_i+1}t^{k_{j(P)}+1}$ times a formal unit: the formal change from normal-form coordinates preserves the two branch ideals, and changing the equation of the surface or the representative of $\omega$ only multiplies $g$ by a unit on the surface. The leading coefficient in $u$ is holomorphic in $t$, as follows from the formal charts just constructed. Its order at $t=0$ is thus exactly $k_{j(P)}+1$. Taking the degree of the divisor of this section gives \eqref{eq:formal-det-degree}.

On the formal surface set $\alpha=(\eta/g)|_{f=0}$. This expression is independent of the decomposition of $\omega$, since changing the lift of $g$ by a multiple of $f$ alters $\eta|_{f=0}$ only by a multiple of $df$. Frobenius integrability gives $d\alpha=0$: after division by a lift of $g$, the equation is $df+f\widetilde\alpha$, and the coefficient of $f\,df$ in its Frobenius equation gives the assertion on the surface. On changing $f$ and the local frame of $L$ as above, its transformation is
\begin{equation}\label{eq:formal-alpha-transition}
 \alpha_b=\alpha_a-d\log(a_{ba}|_{f=0}).
\end{equation}
Here and below $d\log$ means the logarithmic differential of a unit, not a choice of a logarithm. In particular the scalar change $b_{ba}$ cancels.

The coefficients of $\alpha$ are formal Laurent series in $u$ with finite polar part, holomorphic in $t$ off the corners and meromorphic at the corners, since each Laurent coefficient involves finitely many coefficients of $g$ and $\eta$ and powers of the leading coefficient of $g$. The residue in $u$ is $-\lambda_i$ by the product charts, and it is preserved by formal changes of the normal parameter, also with a simultaneous change of tangential parameter, since in the decomposition below only the logarithmic term has a residue; comparing in $\C((t))[[u]][u^{-1}]$ identifies the analytic $\lambda_i$ with the coefficient of Lemma~\ref{lem:vi-indices}. Closedness permits a decomposition
\begin{equation}\label{eq:formal-finite-part}
 \alpha_a=dR_a-\lambda_i\frac{du_a}{u_a}+\theta_a,
\end{equation}
where $R_a$ is a finite sum of strictly negative powers of $u_a$, with coefficients holomorphic in the branch parameter away from the corners, and $\theta_a$ is regular in $u_a$. Indeed, integrate term by term the powers $u_a^l\,du_a$ with $l\le-2$; the remaining $du_a$ coefficient, apart from the logarithmic term, is regular. The equation $d\alpha_a=0$ implies that the remaining tangential coefficient has no negative powers of $u_a$ either. The residue of $\alpha_a$ is constant along the branch, as is also seen from the product charts. Set $\beta_a=\theta_a|_{B_i}$. This is a holomorphic $1$-form away from the corners and a meromorphic $1$-form in a corner chart, by the finite-coefficient observation above.

On overlaps $R_b-R_a$ is regular in the normal parameter: by \eqref{eq:formal-alpha-transition} and \eqref{eq:formal-finite-part} its differential is regular, and a Laurent series with a nonzero strictly negative leading term cannot have regular differential in characteristic zero. Thus $r_{ba}=(R_b-R_a)|_{B_i}$ is a holomorphic function on the overlap. The $r_{ba}$ form an additive \v{C}ech $1$-cocycle, since they are restrictions of differences of formal meromorphic functions on the compatible surface charts. Restricting \eqref{eq:formal-alpha-transition} and \eqref{eq:formal-finite-part} after removing their common polar part gives
\begin{equation}\label{eq:formal-beta-transition}
 \beta_b-\beta_a=-d\log a_{ba,0}+\lambda_i d\log v_{ba,0}-dr_{ba}.
\end{equation}
Choose the cover with disjoint corner discs so that all overlaps avoid the corners. On the compact Riemann surface $B_i$ the map $H^1(B_i;\C)\to H^1(B_i;\cO_{B_i})$ is surjective by Hodge decomposition. After refinement, there are holomorphic functions $s_a$ on the charts such that $r_{ba}-(s_b-s_a)$ is locally constant. The forms $\beta'_a=\beta_a+ds_a$ consequently satisfy \eqref{eq:formal-beta-transition} without its last term, and their residues are unchanged.

At a corner, Lemma~\ref{lem:vi-indices} gives $\operatorname{Res}_{t=0}\beta_a=-\lambda_{j(P)}$ in formal coordinates. This is also the residue in an analytic branch parameter: repeating the calculation of \eqref{eq:formal-beta-transition} over $\C((t))$, the multipliers of the normal parameter and of the plane equation restrict to units of $\C[[t]]$, since the coordinate change is invertible at the corner and preserves the selected branch. Their logarithmic differentials therefore have zero residue. The restricted difference of polar primitives may have a pole in $t$, but its differential is exact in $\C((t))$ and also has zero residue. Finally a change of branch parameter preserves residues.

Choose a meromorphic connection on $W_i$ (for example the one making a nonzero meromorphic section horizontal), with connection forms $\gamma_a$. Its transition law is $\gamma_b-\gamma_a=-d\log v_{ba,0}$. Hence $\beta'_a+\lambda_i\gamma_a$ define a meromorphic connection on $H_i$. For a meromorphic connection on a line bundle on a compact Riemann surface, the degree is minus the sum of its residues, as follows by writing the connection in a nonzero meromorphic section and applying the residue theorem. Applying this to both connections gives
\[
 h_i=-\sum_P\operatorname{Res}_P\beta'_a+\lambda_i w_i
     =\sum_P\lambda_{j(P)}+\lambda_iw_i.
\]
This proves \eqref{eq:formal-bott-degree}. Substituting \eqref{eq:formal-bott-degree} into \eqref{eq:formal-det-degree} gives \eqref{eq:formal-weak-matrix}.
\end{proof}

\needspace{5\baselineskip}
\begin{theorem}\label{thm:simple-all}
Let $Z$ be a compact connected component of $\Sing\F$ on a threefold such that every point of $Z$ is either the product of $\C$ with a reduced planar singularity, or a simple point of dimensional type three in the sense of \cite[Definition~13]{Cano04}. Then $\Res_{c_1^3}(\F,Z)$ is rational, and so is every higher residue along $Z$.
\end{theorem}

\begin{proof}
Keep the notation of Theorem~\ref{thm:simple-convergent}. The separatrices of non-degenerate types and the strong separatrices of saddle-nodes converge. By Lemma~\ref{lem:corner-propagation} and the discussion following it, all planes converge except possibly the weak plane of type B with two resonant variables, which diverges exactly when the weak separatrix diverges along either of its saddle-node axes. Let $D$ be the set of indices $i$ for which $C_i$ has transverse saddle-node type with divergent weak separatrix. These curves meet $Z_3$ only at type B points with two resonant variables, and at each such point both branches in the formal weak plane have indices in $D$.

Build the sheets from the convergent separatrices as in the proof of Theorem~\ref{thm:simple-convergent}. Each $C_i$ with $i\in D$ lies in its strong sheet with coefficient $\nu_{\mathrm s}=1$, and $\kappa_i=\nu_{\mathrm s}+\nu_{\mathrm w,i}+k_i$ with $\nu_{\mathrm w,i}=\lambda_i+k_i+1$. Hence
\[
 \sum_i\kappa_i d_i=\sum_a\nu_a^{\mathsf t}M_a\nu_a+\sum_{i\in D}\nu_{\mathrm w,i}\,d_i+\sum_i k_i d_i ,
\]
and the first sum is rational by Lemma~\ref{lem:quadratic-classes}. For the second sum, apply Lemma~\ref{lem:formal-weak-degrees} on the normalisation of each $C_i$ with $i\in D$. Writing $\nu_i=\nu_{\mathrm w,i}$, let $n_{ij}$ be the number of passages of $C_i$ whose partner on the formal weak plane belongs to $C_j$. Equation~\eqref{eq:formal-weak-matrix} gives $d_i=w_i\nu_i+\sum_j n_{ij}\nu_j$. Thus $M_D\nu=d$, with $(M_D)_{ii}=w_i+n_{ii}$ and $(M_D)_{ij}=n_{ij}$ for $j\ne i$. The matrix is integral and symmetric. Each corner contributes one passage on each branch, hence two on the diagonal if both belong to the same irreducible curve. By Lemma~\ref{lem:quadratic-classes}, $\sum_{i\in D}\nu_id_i=\nu^{\mathsf t}M_D\nu\in\Q$. The last sum is an integer.
\end{proof}

\subsection{Reduction of singularities}\label{ss:reduction}

Apply the reduction theorem of \cite[Introduction, Theorems~1 and~3]{Cano04} to the germ along $Z$ with empty initial divisor. We keep the full inverse image of $Z$ as support at each step. In the construction of \cite[\S\S4.3--4.5]{Cano04} the additional centres used to arrange normal crossings with the dicritical divisor are allowed by the support version of Lemma~\ref{lem:blowup-mod-Q}. Indeed, outside the inverse image of $Z$ the foliation is regular and the divisor is empty. The centres in the singular locus and those correcting failures of normal crossings therefore all lie over $Z$. Point centres away from this compact inverse image can be omitted by shrinking the representative of the germ.

Cano's Definition~13 and Proposition~46 give the intrinsic simple forms, after clearing the logarithmic denominators,
\[
 \mathrm{A}:\ \Bigl(\prod_{i\le s}x_i\Bigr)\sum_{i\le s}\lambda_i\frac{dx_i}{x_i},\qquad
 \mathrm{B}:\ \Bigl(\prod_{i\le s}x_i\Bigr)\Bigl(\sum_{i\le k}p_i\frac{dx_i}{x_i}+\psi(x_1^{p_1}\cdots x_k^{p_k})\sum_{i=2}^s\alpha_i\frac{dx_i}{x_i}\Bigr),
\]
where $s=\tau(\F,P)$, the residual spectrum is strongly non-resonant, the $p_i$ are coprime positive integers and $\psi(0)=0$. If $s=2$ the flow of a nonsingular tangent field gives the analytic product with a planar germ \cite[proof of Proposition~46 and Section~4.2]{Cano04}. In type A the non-resonance condition excludes $-\lambda_2/\lambda_1\in\Q_{>0}$, so the planar singularity is reduced. In type B, $k=1$ gives a saddle-node and $k=2$ a reduced non-degenerate singularity of negative rational eigenvalue ratio. If $s=3$, the convergence test and the computation of the weak-plane connection above exhaust types A and B. Thus all singular points of the reduced foliation satisfy the assumptions of Theorem~\ref{thm:simple-all}.

\begin{proof}[Proof of Theorem~\ref{thm:dim3}]
The final singular components over $Z$ satisfy Theorem~\ref{thm:simple-all}. Applying Lemma~\ref{lem:blowup-mod-Q} successively to the compact centres of the preceding reduction gives rationality along $Z$.
\end{proof}

\section{Codimension one in arbitrary dimension}\label{s:arbitrary}

Let $n\ge4$ and let $Z$ be a compact connected component of the singular set of a codimension-one foliation $\F$ on an $n$-fold. Put $L=(\cN_\F)^{\vee\vee}$. It suffices to treat $c_1^3$.

Consider first the pull-back $\F$ to $\PP^n$ of a foliation $\mathcal G$ of degree $e$ on $\PP^2$ with reduced non-degenerate singularities, by the projection with centre $B=\PP^{n-3}$. Its singular components are $\Pi_P=\langle B,P\rangle$, $P\in\Sing\mathcal G$. They meet along $B$. For a separatrix $x$ at $P$, put $\nu_x=\CS_x+1$; the two such weights sum to $\kappa_{\Pi_P}$. The normal Bott connection on the corresponding invariant hypersurface gives
\begin{equation}\label{eq:model-row}
 c_1(L)\cap[\Pi_P]=\nu_x\,c_1(W_x)\cap[\Pi_P]+b_x[B],
\end{equation}
where $W_x$ is the normal line of $\Pi_P$ in the hypersurface and $b_x$ is the period around $B$. A transverse threefold carries the cone over $\mathcal G$. Blowing up its vertex gives a dicritical $E\simeq\PP^2$ carrying $\mathcal G$, with multiplicity $e+2$ in the pulled-back defining form. Thus $b_x=e+2-\nu_x$. The system is worked out in Example~\ref{ex:pullback}; in particular,
\[
 \Res_{c_1^3}(\F,Z)=(e+2)\sum_x\nu_x\,[B]=(e+2)^3[B]
\]
by the Baum--Bott theorem on $E$.

In general each formal separatrix gives an equation of the form \eqref{eq:model-row}. Reduction of singularities on transverse threefolds expresses the periods as sums of weights with intersection numbers as coefficients. We construct the equations in Sections~\ref{ss:defects}--\ref{ss:critical-cycles}; the dicritical contributions are controlled by the Baum--Bott and Camacho--Sad formulae. Section~\ref{ss:symmetric-system} assembles the symmetric system in homology.

For a locally compact space $A$ we write $H^{\rm BM}_\ast(A)$ for Borel--Moore homology. If $A$ is a closed analytic subset of a complex manifold $V$, Alexander duality identifies $H^{2k}(V,V\setminus A;\C)$ with $H^{\rm BM}_{2\dim V-2k}(A;\C)$, compatibly with the rational structures; a class is \emph{rational} if it lies in the image of $H^{\rm BM}_\ast(A;\Q)$. For a closed union $A$ of connected components of $\Sing\F$, the powers of $c_1$ can be localised directly on $L$ by the relative cocycle of Section~\ref{sec:residues}, also when $A$ is noncompact. The relative cup product gives \eqref{eq:det-product} in Borel--Moore homology. Since $\Res_{c_1^2}(\F,A)=\sum_i\kappa_i[S_i]$, the sum running over the irreducible components of $A$ of dimension $n-2$,
\begin{equation}\label{eq:structure-BM}
 \Res_{c_1^3}(\F,A)=\sum_i\kappa_i\,(j_i)_*\bigl(u_i\cap[S_i]\bigr),\qquad u_i=c_1(L|_{S_i}),
\end{equation}
with $j_i:S_i\hookrightarrow A$. For compact $A$ this extends \eqref{eq:weight-three} to reducible supports.

\begin{lemma}\label{lem:loc-codim3}
Let $A$ be a compact closed analytic subset of a complex manifold of dimension $n$, with $\dim A\le n-2$, and let $\Sigma\subset A$ be a closed analytic subset with $\dim\Sigma\le n-4$. Then the restriction
\[
 H^{\rm BM}_{2n-6}(A;\C)\longrightarrow H^{\rm BM}_{2n-6}(A\setminus\Sigma;\C)
\]
is an isomorphism which identifies the rational structures.
\end{lemma}

\begin{proof}
The Borel--Moore localisation sequence gives the assertion over both $\Q$ and $\C$, since $H^{\rm BM}_{2n-6}(\Sigma)=H^{\rm BM}_{2n-7}(\Sigma)=0$ by the dimension bound.
\end{proof}

\subsection{Periods along reduced transverse branches}\label{ss:defects}

Let $S$ be a codimension-two singular component and $S^\circ\subset S$ a connected smooth dense open subset, with analytic complement, along which the foliation is locally a product with a reduced planar singularity. The two formal transverse separatrices give an unramified double cover of $S^\circ$, possibly disconnected. This cover extends to a finite normal cover of the normalisation $S^\nu$ of $S$. Indeed, along $S$ the first jet of a defining form $\omega$ gives an intrinsic $L$-valued quadratic form $v\mapsto(D_v\omega)(v)$ on $T_X|_S$, since $\omega$ vanishes there. Over $S^\circ$ its zero locus is the union of the two distinct hyperplanes tangent to the formal separatrices, as one sees from the two eigenlines of the transverse linear part. In the projective bundle of hyperplanes over $S^\nu$ take the closed locus of hyperplanes on which the quadratic form vanishes identically. Normalise the components dominating $S^\nu$ and take the Stein factorisation. The finite map so obtained extends the double cover, and the tautological hyperplane is meromorphic on its source.

On a connected component of the cover over $S^\circ$ let $f=0$ be the selected formal plane, $u$ a parameter normal to $S^\circ$ within it, and $H$, $W$ the normal lines to the plane and to the branch in the plane; they are defined by first jets. Write $\omega=g\,df+f\eta$. The order $m=\operatorname{ord}_u(g|_{f=0})$ and the index $\lambda=\operatorname{CS}$ of the selected planar type are constant on this component. Put $\nu=\lambda+m$. The leading coefficient $c$ of $g$ is a nowhere vanishing section of $H^\vee\otimes L\otimes(W^\vee)^{\otimes m}$.

The calculation of Lemma~\ref{lem:formal-weak-degrees} applies with several tangential coordinates: integrating the polar $du$-coefficient and using closedness, $\alpha=(\eta/g)|_{f=0}$ decomposes as $\alpha=dR-\lambda\,du/u+\theta$, with $R$ a finite sum of negative powers of $u$ and $\theta$ regular in $u$. Put $\beta=\theta|_{u=0}$. Every coefficient used here depends on finitely many normal jets and is holomorphic along the good branch. Under changes of formal charts, in the notation of \eqref{eq:formal-beta-transition},
\[
 \beta_b-\beta_a=-d\log a_{ba,0}+\lambda\,d\log v_{ba,0}-dr_{ba},
 \qquad r_{ba}=(R_b-R_a)|_{u=0}.
\]
Here $R_b-R_a$ is regular in $u$, since its differential is, so the $r_{ba}$ form an additive cocycle. This holds also when the tangential coordinates change by multiples of $u$. By a smooth partition of unity choose functions $s_a$ with $s_b-s_a=r_{ba}$. The closed forms $\beta_a+ds_a-d\log c_a$ then transform as the connection forms of $L$ minus $\nu$ times those of $W$. We call this a \emph{weighted flat connection} for $(L,W)$. It is determined up to the differential of a global smooth function.

\begin{lemma}\label{lem:local-defect}
Let $S_x$ be a connected component of the finite normal cover just constructed. After deleting a closed analytic subset of codimension at least two, assume that $S_x$ is smooth and that the complement of the good locus is a union of disjoint smooth connected divisors $D'$. Let $W$ extend the normal line of the branch in its formal plane, as determined by the meromorphic first jets. In holomorphic frames of $L$ and $W$ extending across $D'$, put
\[
 b_x(D')=-\frac{1}{2\pi i}\int_{\gamma}\bigl(\beta_a+ds_a-d\log c_a\bigr),
\]
where $\gamma$ is a positive meridian of $D'$. The following properties hold.
\begin{enumerate}[label=\textup{(\alph*)}]
\item The number $b_x(D')$ is independent of the meridian, the point of the connected smooth divisor and the extending frames. In Borel--Moore homology on the indicated open normalisation,
\begin{equation}\label{eq:weighted-global-defect}
 c_1(L)\cap[S_x]=\nu\,c_1(W)\cap[S_x]+\sum_{D'}b_x(D')[D'].
\end{equation}
\item On a normalised transverse disc through a general point of $D'$, the period is that of the restricted weighted connection. Any three-dimensional section transverse to the smooth singular branch along the punctured disc has precisely this connection there for the pulled-back defining line. Changing the extension of the normal line at the endpoint changes the period by an integral multiple of $\nu$. Changing the extension of the defining line can add an integer.
\end{enumerate}
\end{lemma}

\begin{proof}
Extending frames on a small transverse disc differ by units of zero winding, and exact forms have zero periods. Closedness also makes the integral constant under deformation of the meridian along the connected smooth divisor. Thus $b_x(D')$ is well defined. On the good locus, choose smooth connection forms $A_L,A_W$ extending across the divisors. If $\mathcal A$ denotes the weighted flat connection, then $-(A_L-\nu A_W-\mathcal A)/(2\pi i)$ is a global primitive of the difference of the corresponding Chern forms. The resulting relative class in degree two is supported on the divisors $D'$; by the Thom isomorphism its coefficients are the disc integrals, which Stokes' theorem identifies with $b_x(D')$. Capping with $[S_x]$ gives \eqref{eq:weighted-global-defect}.

For (b), transversality in analytic product coordinates allows us to eliminate $n-3$ tangential variables. We then make the same formal change of planar variables to $(u,f)$ on both spaces. The defining forms, the formal separatrices and the polar and regular parts in $u$ then restrict coefficientwise, and the restricted $s_a$ split the restricted cocycle. Hence the two weighted connections differ by an exact differential in common frames. A change of extending normal frame adds $\nu$ times the logarithmic derivative of a transition function, whose period is an integral multiple of $2\pi i\nu$. In the signed period a change of defining-line frame contributes an integer.
\end{proof}

In a chosen endpoint chart, let $s_a$ be the local splitting function. Multiply it by a smooth cutoff equal to one on a smaller punctured disc and supported in the chart, and extend the product by zero to the good locus. Subtract this single global function from every splitting function. The differences $s_b-s_a=r_{ba}$ are unchanged, and the weighted connection changes by an exact differential. The splitting function in the smaller endpoint chart is now zero, so its periods are computed from the Laurent finite part. At a simple corner the calculations of Lemma~\ref{lem:formal-weak-degrees} and Theorem~\ref{thm:simple-convergent} identify the meridian coefficient with the weight of the other branch in the selected plane, on the normalised disc of either branch.

\subsection{Preparation and three-dimensional sections}\label{ss:proper-preparation}

We use the generic equireduction of Cano, Lion and Moussu \cite[Theorem IV.2.3 and Appendix]{CLM95}, with the reduced exceptional divisor as part of the data. Although the main theorem of that paper concerns real analytic foliations, the proof in the Appendix is in the complex analytic setting and covers both the dicritical and non-dicritical cases.

\begin{lemma}\label{lem:proper-preparation}
There is a finite composition of blow-ups with smooth centres $\pi:Y\to V$, on an isolating neighbourhood $V$ of $Z$, which is an isomorphism off $Z$ and whose reduced exceptional divisor $D$ has simple normal crossings. There is a closed analytic subset $B\subset Z$ of dimension at most $n-3$ such that over $Z\setminus B$:
\begin{enumerate}[label=\textup{(\alph*)}]
\item the fibre over a point of a codimension-two component is either a point or a union of smooth rational curves; the exceptional components and their intersections form smooth families over that component;
\item the singularities of the transformed foliation $\F_Y$ are products with reduced planar singularities and are simple adapted to $D$ wherever they meet $D$. The singular components there are finite unramified covers of the codimension-two components of $Z\setminus B$;
\item $\F_Y$ and $D$ have normal crossings at regular points, and no dicritical component of $D$ contains a singular point there.
\end{enumerate}
\end{lemma}

\begin{proof}
Choose a compact neighbourhood $K_0$ of $Z$ in $V$. Start the equireduction of \cite[Appendix, \S3]{CLM95} with empty divisor. The embedded desingularisation in Theorem~4 of that Appendix (see \cite{AHV}) applies to proper morphisms over neighbourhoods of compact subsets of the base, so all stages are defined over neighbourhoods of $K_0$.

Write $\pi_j:V_j\to V$ for the successive compositions (with their domains restricted as necessary), $D_j$ for the reduced exceptional divisor and $A_j$ for the closed adapted nonsimple locus of the transformed foliation. In the notation $Y_j,Z_j$ of \cite[Appendix, \S3 and Remark~5]{CLM95}, $Y_j$ consists of the points of $A_j$ outside $\pi_j^{-1}(\pi_{j-1}(Z_{j-1}))$ at which $A_j$ is smooth of codimension two, is contained in every local component of $D_j$, and maps locally isomorphically to $A_0$. For $j=0$ the exclusion is empty and $\pi_0$ is the identity. Put $Z_j=A_j\setminus Y_j$. Remark~5 gives closed analytic sets $\overline{Y}_j$ and $Z_j$, with $\dim\pi_j(Z_j)\le n-3$. We retain the union of the excluded images at each stage; by Remark~5(3), the retained loci map into the preceding retained loci. Theorem~4 resolves $\overline{Y}_j$ relative to $D_j$ by auxiliary blow-ups away from its smooth admissible locus; blowing up its smooth strict transform gives the next stage. All centres lie over $Z$: outside $Z$ the original foliation is regular and the divisor is empty, and the auxiliary centres are supported over $\overline{Y}_j$. Away from the excluded images, the modifications are point blow-ups in transverse surfaces.

We claim that some $Y_j$ is empty, so the image of the final nonsimple locus has dimension at most $n-3$. Use the compactness argument of \cite[Appendix, pp.~635--636]{CLM95}. The loci lie over $Z\subset\operatorname{int}K_0$; shrinking around $K_0$ cannot truncate their components. The components of $\overline Y_j$ form a forest, each component joined to the preceding component containing its image. Each level is finite by properness, compactness and local finiteness. If the forest were infinite, K\"onig's lemma would give an infinite chain $C_0,C_1,\ldots$ dominating the same codimension-two component $C_0$ of $A_0$.

By Baire's theorem choose $s\in C_0$ outside the countably many proper analytic subsets given by the excluded images $\pi_j(Z_j)$ and the images of the loci in $C_j$ where the conditions of \cite[Appendix, Proposition~7]{CLM95} fail. The fibres $\Lambda_j$ of $C_j$ over $s$ are finite and nonempty, with the blow-ups mapping $\Lambda_{j+1}$ to $\Lambda_j$. Their inverse limit gives a sequence of infinitely near points satisfying Proposition~7, contrary to the termination argument of \cite[Appendix, \S\S6--8]{CLM95}. Restrict the resulting modification to an isolating neighbourhood of $Z$ inside $K_0$.

Take $B$ to contain the finitely many excluded images, the image of the final adapted nonsimple locus, and the singular and intersection loci of the codimension-two components of $Z$, together with its lower-dimensional components. All have dimension at most $n-3$. Over the complement, the exceptional fibres arise from point blow-ups in transverse surfaces. Generic smoothness of the proper maps on the exceptional strata and generic finiteness and unramifiedness on the remaining singular strata give (a) and the covering assertion of (b), after enlarging $B$ by the corresponding exceptional images. The adapted simple local forms of \cite[Definition~IV.2.2 and Appendix, \S2]{CLM95} give the planar product assertion and (c).
\end{proof}

Apply the support version of Lemma~\ref{lem:blowup-mod-Q} successively, with the full inverse image of $Z$ as support. If $L_Y$ is the normal line on $Y$, then modulo rational classes
\begin{equation}\label{eq:global-mod-r3}
 \Res_{c_1^3}(\F,Z)\equiv\pi_*\sum_C\kappa_C\,c_1(L_Y)\cap[C],
\end{equation}
where $C$ ranges over the codimension-two singular components over $Z$. Such a component is \emph{outer} if its image has dimension $n-2$, and \emph{vertical} otherwise. By Lemma~\ref{lem:loc-codim3} we may discard subsets of $Z$ of dimension at most $n-4$. Then only the outer components and the vertical components dominating the $(n-3)$-dimensional components $B_j$ of $B$ remain; by the projection formula the latter contribute
\begin{equation}\label{eq:vertical-degree-r3}
 \kappa_C\deg(L_Y|_{C_q})[B_j],
\end{equation}
where $C_q$ is the fibre cycle over a general $q\in B_j$, counted with multiplicities.

The sections are fibres of linear maps. Put $r=n-3$ and work in a coordinate neighbourhood $\Omega\subset V$ of a general point of a component $B_j$. Let $\mathcal P$ be the space of surjective linear maps $p:\C^n\to\C^r$. A pair $(p,c)\in\mathcal P\times\C^r$ defines the section $T=p^{-1}(c)$, of dimension three. We first control the tangencies of $T$ with the foliation away from $B$.

\begin{lemma}\label{lem:tangencies}
For $(p,c)$ outside a subset of measure zero of $\mathcal P\times\C^r$ the following holds over $\Omega\setminus B$. The map $p$ is submersive on each codimension-two component $S$ of $Z$ at every point of $T\cap S$, the inverse image $\pi^{-1}(T)$ is smooth, and the zeros of the restriction to it of the defining form of $\F_Y$ are the product singular curves over the components $S$, together with a set whose image in $T$ is discrete.
\end{lemma}

\begin{proof}
Over $\Omega\setminus B$ the components $S$ are smooth and disjoint, of dimension $r+1$. We estimate the dimension of the sets of pairs $(p,s)$ for which some condition fails at $s\in T$, and then apply the map
\[
 \Psi:(p,s)\longmapsto(p,p(s))\in\mathcal P\times\C^r ,
\]
whose target has dimension $\dim\mathcal P+r$. An analytic set of pairs of smaller dimension has image of measure zero. For one of dimension at most $\dim\mathcal P+r$, stratify it and exclude the critical values of $\Psi$ on the strata: over the remaining $(p,c)$ each stratum has discrete fibres. Thus the full fibre is at most countable. We use only this countability until we invoke properness below.

For fixed $s\in S$, the maps $p$ whose restriction to $T_sS\simeq\C^{r+1}$ has rank less than $r$ form a subset of codimension two. The corresponding pairs have dimension at most $\dim\mathcal P+r-1$. Thus $p|_S$ is submersive along $T\cap S$ for almost all $(p,c)$. Since the exceptional components and their intersections are smooth families over $S$, the map $p\pi$ is then submersive on each of them, and $\pi^{-1}(T)$ is smooth and transverse to $D$ over $S$. Off the exceptional support $\pi$ is an isomorphism, and smoothness is clear.

Let $z\in Y$ lie over $s\in S$, with $p|_S$ submersive at $s$. If $z$ is a singular point of $\F_Y$, the restricted foliation near $z$ is the product of the same planar germ with a curve, by Lemma~\ref{lem:proper-preparation}\textup{(b)}. If $z$ is a regular point on an invariant component of $D$, or on an intersection of components one of which is invariant, transversality of $\pi^{-1}(T)$ to that component shows that the restricted form is nonzero at $z$. There remain the regular points on dicritical components. On such a component $E$ the defining form restricts to an integrable form $\theta$ without zeros over the good locus, by Lemma~\ref{lem:proper-preparation}\textup{(c)}. If $\theta$ is nonzero on the tangent line of the exceptional fibre at $z$, the restricted form is nonzero, since this line is tangent to $\pi^{-1}(T)$. Otherwise $\theta$ induces a nonzero covector $\bar\theta_z$ on $T_sS$, and the restricted form can vanish at $z$ only if the line $\ell=T_sS\cap\ker p$ lies in the hyperplane $\ker\bar\theta_z$.

We claim that, for $s$ off a proper analytic subset of $S$, only finitely many hyperplanes $\ker\bar\theta_z$ occur over $s$. This is clear for an exceptional fibre on which $\theta$ vanishes at finitely many points only. If $\theta$ vanishes on the tangent lines of all the fibres of $E$ over $S$, write it locally as $\sum_ia_i(\zeta,w)\,d\zeta_i$, with $\zeta$ coordinates on $S$ and $w$ on the fibre. The coefficient of $dw\wedge d\zeta_i\wedge d\zeta_k$ in $\theta\wedge d\theta=0$ gives $\partial_w(a_i/a_k)=0$ wherever $a_k\ne0$, so $\ker\bar\theta_z$ is constant along each connected component of the fibre. This proves the claim. When $p$ varies, $\ell$ is an arbitrary line in $T_sS$, so for such $s$ the maps $p$ giving an additional zero over $s$ form a subset of positive codimension. The corresponding pairs $(p,s)$ have dimension at most $\dim\mathcal P+(r+1)-1=\dim\mathcal P+r$. The excluded points $s$ form a set of dimension at most $r$, and the same bound holds for the pairs over them. These sets of pairs are analytic where $p|_S$ is submersive: the zeros of the restriction of the defining form to $\ker d(p\pi)$ form an analytic subset of the exceptional family, the product singular loci are open and closed in it, and the image of the rest is analytic by properness.

Finally, at a point $s\in\Omega\setminus Z$ the form is nonzero, and it vanishes on $\ker p$, of dimension three, only for $p$ in a subset of codimension three. The corresponding pairs have dimension at most $\dim\mathcal P+n-3=\dim\mathcal P+r$. For almost all $(p,c)$ the image of the additional zeros is therefore at most countable. It is analytic in $T\setminus B$. Indeed, the product charts show that near a point of a product singular curve the zero set consists precisely of that curve. The remaining zero set is thus closed analytic over $T\setminus B$, and its projection is proper as a restriction of $\pi$. By the proper mapping theorem its countable image is discrete. An entire exceptional fibre of additional zeros over an isolated point is not excluded.
\end{proof}

\begin{lemma}\label{lem:prepared-section}
For each $B_j$ one can choose a point $q$ in any prescribed dense open subset of its smooth locus and a smooth three-dimensional section $T$ of $V$ transverse to $B_j$ at $q$ with the following properties. In a neighbourhood of the compact set $Y_q=\pi^{-1}(q)$ the inverse image $T_Y=\pi^{-1}(T)$ is smooth and three-dimensional. It cuts the exceptional divisor with normal crossings and the singular components in their transverse fibre cycles. Away from $Y_q$, the restricted defining form has no divisorial zero, and its only singular curves are the sections of the outer components. Along them the foliation is a product with a reduced planar singularity, adapted to the invariant divisor wherever it is present.
\end{lemma}

\begin{proof}
Stratify the proper analytic map $\pi$ compatibly with the exceptional divisor and all its intersections, the singular components and the finitely many normalised branch covers, refining the target stratification for the latter maps. At a general point $q$ of $B_j$ every source stratum over $q$ maps submersively to the open stratum of $B_j$. If $dp|_{T_qB_j}$ is an isomorphism, then $p\pi$ is submersive at every point of $Y_q$, also on all these strata. By compactness of $Y_q$ the same holds near it, so $T_Y$ is smooth there and transverse to $D$ and to the strata of the singular components. A vertical component dominating $B_j$ therefore cuts out its fibre cycle. The preimage of $B_j$ in an outer component is a proper analytic subset of dimension at most $n-3$, and its general fibre over $B_j$ is finite. A singular component whose image has dimension less than $n-3$ is avoided by the general point $q$.

Consider now a divisor $B'$ in a normalised branch cover, dominating $B_j$. Discard its singular and intersection loci and the critical locus of $B'\to B_j$, together with their images. Then $B'$ maps locally isomorphically to $B_j$ at every point over $q$. In local coordinates $(t,z_1,\ldots,z_r)$ on the cover, with $B'=\{t=0\}$, the restriction of the pull-back of $p$ to $B'$ is a local coordinate system. By the implicit function theorem its fibre is a disc parametrised by $t$, meeting $B'$ with multiplicity one, and there is one such disc for each of the $\deg(B'/B_j)$ points over $q$. Away from its centre the disc is the corresponding lift of the punctured outer curve, possibly ramified over the base curve at the centre.

The map $(p,q)\mapsto(p,p(q))$ is a local submersion where $dp|_{T_qB_j}$ is an isomorphism, so the inverse image of a set of measure zero has measure zero. Hence for almost all $(p,q)$ the conditions above and the conclusion of Lemma~\ref{lem:tangencies} hold simultaneously for $T=p^{-1}(p(q))$. The additional zeros in Lemma~\ref{lem:tangencies}, together with their limits, belong to the analytic zero locus of the restricted form on $T_Y$, which has finitely many components near the compact set $Y_q$. Work with irreducible components meeting $Y_q$. If such a component is not contained in $Y_q$ and is not the closure of a product singular curve, its image off $q$ is discrete. The map is then constant on a nonempty relatively open subset, hence on the component by irreducibility. This contradicts the fact that the component meets $Y_q$. After shrinking the neighbourhood of $Y_q$ no other additional zeros remain. This gives the required section.
\end{proof}

Put $L_T=L_Y|_{T_Y}$. Saturation of the restricted form removes a divisor $A$ supported on $Y_q$; let $\mathcal G$ be the resulting foliation. Resolve the support of $A$ together with the restriction of the invariant part of $D$ by centres over $Y_q$, mark its total transform, and apply Cano's reduction \cite[Theorems~1 and~3, \S\S4.3--4.5]{Cano04} along the inverse image of $Y_q$. The centres of the presimple reduction and the curve centres of \cite[\S\S4.3--4.4]{Cano04} lie in the singular locus, and the auxiliary point centres may be taken over $Y_q$ after shrinking. Outside the inverse image of $Y_q$ a curve centre is the singular axis of a planar product, and its blow-up is nondicritical with exactly two simple singularities on each fibre \cite[p.~911]{Cano04}. The marked divisor is invariant off $Y_q$, so all dicritical components, and the final normal-crossings step \cite[\S4.5]{Cano04}, lie over $Y_q$. Write $\mu:U\to T_Y$ for the composition, $\mathcal H$ for the final foliation and
\begin{equation}\label{eq:section-line-r3}
 \Lambda=\mu^*L_T,\qquad L_{\mathcal H}=\Lambda\otimes\cO_U(-M).
\end{equation}
Here $M$ is an integral divisor with normal crossings support, including the total transform of $A$; the saturation corrections for the original dicritical components are incorporated in $L_Y$. The noncompact components of $M$ are invariant exceptional surfaces over punctured outer curves, and its dicritical components are compact and have normal crossings with $\mathcal H$. The comparisons below use as support the inverse image of $Y_q$ together with the outer curves.

\subsection{Critical cycles and intersection numbers}\label{ss:critical-cycles}

\begin{lemma}\label{lem:critical-comparison-r3}
In the notation of \eqref{eq:section-line-r3}, the sum of $\kappa_C\deg(L_T|_C)$ over the compact fibre curves of the ambient singular components in $T_Y$ is congruent modulo $\Q$ to
\begin{equation}\label{eq:compact-pairing-r3}
 \sum_{C'\subset\mu^{-1}(Y_q)}\kappa_{C'}\deg(\Lambda|_{C'}),
\end{equation}
where $C'$ ranges over the compact singular curves of $\mathcal H$. The initial sum uses the transverse fibre cycles and their ambient critical coefficients as in \eqref{eq:vertical-degree-r3}.
\end{lemma}

\begin{proof}
Let $A_0=T_Y\cap\Sing\F_Y$, and let $A_T$ be the union of $Y_q$, $A_0$ and the singular curves of the restricted form. The support $A_0$ has dimension at most one: the outer components meet $Y_q$ in finitely many points, whereas the vertical components dominating $B_j$ have dimension at most $n-2$ and their general fibres have dimension at most one. Away from $Y_q$ the support consists of the outer sections. At general points of its curves the Thom class of an ambient codimension-two component pulls back to that of the section curve, with its intersection multiplicity; since $H^{\rm BM}_2(A_0;\C)$ is generated by the curve classes, this determines the restricted class, including its compact part. We then enlarge the support to $A_T$ and put $A_U=\mu^{-1}(A_T)$.

On $U\setminus A_U$ the pulled-back defining line and $L_{\mathcal H}$ are identified, and the pulled-back basic connection is basic for $\mathcal H$. Let $f_0$ be the first Chern form of this common basic connection, and $f_1,f'_1$ those of smooth connections on $\Lambda,L_{\mathcal H}$. Their normalised differences $t,t'$ from the basic connection satisfy $dt=f_1-f_0$ and $dt'=f'_1-f_0$. In the relative cone with differential $D(a,b)=(da,a|_{U\setminus A_U}-db)$ the localised squares are $(f_1^2,t(f_1+f_0))$ and $(f_1'^2,t'(f'_1+f_0))$, and $(f_1-f'_1,t-t')$ represents the relative divisor class $[M]$. Subtracting from the difference of the squares the product of $[M]$ with $f_1+f'_1$ leaves $D(0,-t\wedge t')$. Hence the localised squares differ by the integral class
\[
 [M]\smile\bigl(2c_1(\Lambda)-c_1(\cO(M))\bigr)\in H^4(U,U\setminus A_U;\C).
\]
Pushing forward, with $\mu_*[U]=[T_Y]$, the two critical cycles differ by a rational class in $H^{\rm BM}_2(A_T;\C)$. On restricting this difference to $A_T\setminus Y_q$, the coefficients of the punctured curves are therefore rational. More precisely, since $\mu$ is proper, each noncompact curve upstairs maps properly onto the closure of a punctured curve, with push-forward equal to its generic degree times that closure. There is no extra one-cycle over $q$ in this push-forward, since the image of an irreducible curve is irreducible. Subtracting the resulting rational multiples of the closures downstairs, we obtain the image of the difference of the compact cycles in $H_2(Y_q;\C)$, which is rational because the map $H_2(Y_q;\Q)\to H^{\rm BM}_2(A_T;\Q)$ is injective, as $H^{\rm BM}_3(A_T\setminus Y_q;\Q)=0$. Pairing with $c_1(L_T)|_{Y_q}$ gives \eqref{eq:compact-pairing-r3}.
\end{proof}

An \emph{occurrence} at a point is a singular branch together with one of its two formal planes $a_x$. For each compact singular curve $C'$ take the normalised cover of its normalisation distinguishing the two formal planes. Each connected component $x$ is a compact index, and $d_x$ is the degree of $\Lambda$ pulled back to $x$. If the cover is connected, the two weights coincide and this degree is twice the degree on $C'$. Two branches in a formal plane at a simple point of dimensional type three are \emph{partners}. Write $W_x$ for the normal line of the branch in its plane and $\nu_x=\operatorname{CS}_x+m_x$ for its weight, as in Section~\ref{ss:defects}.

For every singular branch occurrence, put
\begin{equation}\label{eq:shift-r3}
 \widehat\nu_x=\nu_x+\delta_x,\qquad
 \delta_x=\begin{cases}
 \operatorname{mult}_x(M|_{a_x})& a_x\not\subset\operatorname{supp}M,\\
 m_E\operatorname{CS}_x+\operatorname{mult}_x((M-m_EE)|_E)&a_x=E\subset\operatorname{supp}M,
 \end{cases}
\end{equation}
where $m_E$ denotes the coefficient of $E$ in $M$ and restrictions to formal planes are taken coefficientwise. At a singular point on a marked dicritical component $D_0$, the two formal planes cut out the two formal separatrices of the induced planar foliation. Each such local trace contributes the integer $m_{D_0}$ to the endpoint period (zero if $D_0$ is not in the support of $M$).

\begin{lemma}\label{lem:compact-rows-r3}
On the normalisation of a compact singular branch the weighted identities for $\Lambda$ have the form
\begin{equation}\label{eq:compact-row-r3}
 d_x= w_x\widehat\nu_x+\sum_{y\ne x}n_{xy}\widehat\nu_y+g_x,
 \qquad d_x=\deg(\Lambda|_x).
\end{equation}
Here $w_x$ is an integer (including both passages of any self-incidence), $n_{xy}=n_{yx}$ counts partner occurrences of singular branches, and $g_x\in\Z$ is the sum of the coefficients $m_{D_0}$ over the dicritical passages of $x$. At an outer occurrence the finite-part period in extending frames at its endpoint is the sum of the same partner coefficients and the same dicritical correction, with the same incidences.
\end{lemma}

\begin{proof}
On a selected formal plane $f=0$ write the defining form of $\mathcal H$ as $g\,df+f\eta$ and set $\alpha=(\eta/g)|_{f=0}$. Let $e$ be the coefficient of the plane in $M$ (zero if it is not a component) and $h$ a local equation on the plane of the residual divisor $M-e\,\{f=0\}$. Since $g$ is the local coefficient of a section of $N_{f=0}^\vee\otimes L_{\mathcal H}$ and the removed divisor line restricts to $N_{f=0}^{\otimes e}$,
\begin{equation}\label{eq:twisted-plane-connection}
 \mathcal A=(1+e)\alpha-d\log g-d\log h
\end{equation}
is a closed connection form for $\Lambda$ off the curves in the plane; for a divergent plane this holds in its formal charts.

To check the transition law, let $f_b=A f_a$, $\omega_b=B\omega_a$ for the saturated forms, and let the local equations of $M$ differ by the factor $C$. On the plane, $g_b/g_a=B/A$ and $h_b/h_a=C/A^e$. By \eqref{eq:formal-alpha-transition} the change in \eqref{eq:twisted-plane-connection} is
\[
 -(1+e)d\log A-d\log(B/A)-d\log(C/A^e)=-d\log(BC),
\]
as required for the unsaturated defining line $\Lambda$.

At a simple corner choose formal coordinates $(u,t)$ in the plane, with partner branches $u=0$ and $t=0$. Then $g=u^{m_x}t^{m_y}$ and $h=u^{b_x}t^{b_y}$ up to units. In $\C[[u,t]][(ut)^{-1}]$ a closed $1$-form is exact up to constant multiples of $du/u$ and $dt/t$, so $\alpha=dR-\operatorname{CS}_x\,du/u-\operatorname{CS}_y\,dt/t$, and up to an exact Laurent differential \eqref{eq:twisted-plane-connection} equals
\begin{equation}\label{eq:corner-twisted-connection}
 -\widehat\nu_x\frac{du}{u}-\widehat\nu_y\frac{dt}{t},
 \qquad \widehat\nu_i=(1+e)\operatorname{CS}_i+m_i+b_i.
\end{equation}
The analytic branch charts of Lemma~\ref{lem:corner-propagation} identify the Laurent coefficients with meromorphic germs on the normalised branch, and the change of charts does not alter logarithmic residues, as in Lemma~\ref{lem:formal-weak-degrees}. Removing the normal terms along $x$ thus gives the endpoint period $\widehat\nu_y$, and symmetrically $\widehat\nu_x$.

At a singular point on a dicritical component $D_0$, the final normal-crossings property of Cano gives analytic product coordinates with $D_0=\{t=0\}$, singular curve $\{u=f=0\}$ and planar foliation independent of $t$ \cite[p.~913]{Cano04}. There is no second dicritical component there, and any invariant marked component through the point is one of the two formal planes. On the selected plane, $g=u^{m_x}$ and $h=u^bt^{m_{D_0}}$ up to units; $\alpha$ has only the planar pole. Thus, up to an exact Laurent differential, \eqref{eq:twisted-plane-connection} is
\[
 -\widehat\nu_x\frac{du}{u}-m_{D_0}\frac{dt}{t},
 \qquad \widehat\nu_x=(1+e)\operatorname{CS}_x+m_x+b .
\]
The endpoint period along the singular branch is therefore $m_{D_0}$.

Away from dicritical components the marked components through a product point are among the two separatrix planes, and at a point of dimensional type three the only poles on a plane are its two axes. The compact singular branches have compatible formal plane charts and normal lines by Lemmas~\ref{lem:corner-propagation} and~\ref{lem:formal-weak-degrees}. The finite part of \eqref{eq:twisted-plane-connection} is a weighted flat connection for $(\Lambda,W_x)$ with weight $\widehat\nu_x$, as in Lemma~\ref{lem:local-defect}. Stokes' theorem gives $d_x-\widehat\nu_x\deg W_x$ as the sum of its signed endpoint periods. Each partner passage contributes once to each of its two rows with the same multiplicity, and the dicritical passages contribute $g_x$. The same local calculation gives the endpoint formula for an outer occurrence.
\end{proof}

Two corrections in these equations are rational. First, for a compact invariant component $E$ of $M$ the Camacho--Sad class formula on $E$ gives $\sum_{x:\,a_x=E}\operatorname{CS}_x[x]_E=c_1(N_E)\cap[E]$, where $[x]_E$ is the push-forward of the normalised branch: the normal Bott connection is flat off the singular curves, with the transverse indices as meridian residues. Pairing with $m_Ec_1(\Lambda)|_E$ shows that the nonintegral shifts in \eqref{eq:shift-r3}, weighted by the degrees $d_x$, sum to an integer. A noncompact invariant component of $M$ maps to an outer curve, so its compact curves map to points and $\Lambda$ has degree zero on them. All other shifts are integral. Moreover,
\[
 \kappa_{C'}-\sum_{x\text{ over }C'}\deg(x/C')\,\nu_x
 =\begin{cases}
 0 &\text{in the non-degenerate case},\\
 k &\text{for a saddle-node of weak multiplicity } k+1.
 \end{cases}
\]
Thus \eqref{eq:compact-pairing-r3} is congruent modulo $\Q$ to $\sum_{x\,\mathrm{compact}}\widehat\nu_xd_x$.

Second, the dicritical terms satisfy
\begin{equation}\label{eq:dicritical-r3}
 \sum_x\widehat\nu_xg_x\in\Z,
\end{equation}
where the sum includes the outer endpoint occurrences, with each passage counted once. Indeed, fix a compact dicritical component $D_0$ of $M$, of coefficient $m_{D_0}$. Its induced foliation has isolated reduced singularities, by the final normal-crossings property, and each has two formal separatrices. The transverse indices of these separatrices are exactly those of the two occurrences on the ambient singular curve crossing $D_0$. By \eqref{eq:shift-r3}, the contribution of $D_0$ is, modulo integers,
\[
 m_{D_0}\sum_{p,\sigma}\widehat\nu_{p,\sigma}
 \equiv m_{D_0}\left(
 \sum_{p,\sigma}\operatorname{CS}_{p,\sigma}
 +\sum_E m_E\sum_{p\in D_0\cap E}\operatorname{CS}_p(E\cap D_0)
 \right)\pmod{\Z}.
\]
The first sum is over the two formal separatrices $\sigma$ at each singular point $p$ of the induced foliation on $D_0$. In the second sum $E$ runs over the invariant components of $M$ meeting $D_0$, and the inner sum is over the singular points of the induced foliation lying on $E\cap D_0$, with the index along this curve.

The first sum is integral: the sum of the planar Baum--Bott indices is the Chern number of the square of the normal determinant on the compact surface $D_0$, and by the transverse calculation in Theorem~\ref{thm:simple-convergent} each planar index differs from the sum of its two Camacho--Sad indices by $2$ in the non-degenerate case and by $2k+2$ for a saddle-node of weak multiplicity $k+1$. The inner sum for each $E$ is integral by Camacho--Sad \cite{CamSad82}: $E\cap D_0$ is a smooth compact invariant curve, possibly disconnected, by normal crossings. On each connected component the sum equals its self-intersection in $D_0$. This proves \eqref{eq:dicritical-r3}.

The blow-ups over punctured outer curves do not introduce independent periods.

\begin{lemma}\label{lem:horizontal-r4}
Every original outer plane has one strict-transform occurrence over its normalised punctured branch, with unchanged weight and weighted connection for $\Lambda$. The other outer occurrences are grouped by the invariant exceptional surfaces created over punctured curves. On the normalised base disc of each such surface, the two generic singular points give either two sections, of weights $a,-a$, or a connected double covering, of weight zero. In the first case the finite-part periods $b_+,b_-$ in extending normal frames at the endpoints satisfy
\begin{equation}\label{eq:horizontal-period-r4}
 b_+-b_-\in a\Z.
\end{equation}
The periods use a common pulled-back frame of $L_T$.
\end{lemma}

\begin{proof}
Over the punctured curve the centre is Cartier in each formal plane, so the blow-up restricts to an isomorphism of the strict transform. If an equation $h$ of the old plane pulls back to $rh'$ and $\omega=g\,dh+h\eta$, the unsaturated pull-back is $rg\,dh'+h'(g\,dr+r\eta)$ (with pull-backs understood). If saturation divides by $r^m$, then $g'=r^{1-m}g$ and $\alpha'=\alpha+d\log r$ on the strict-transform plane. If the old plane has coefficient $e$ in the twisting divisor and $h_0$ defines the residual divisor on it, the new residual equation is $r^{e+m}h_0$, with pull-backs understood. Hence
\[
 (1+e)\alpha'-d\log g'-d\log(r^{e+m}h_0)=(1+e)\alpha-d\log g-d\log h_0,
\]
which is equality of the twisted connections for the pulled-back defining line. Their finite parts have the same normal weight and meridian periods in the identified strict-transform charts. On a transverse surface the blow-up of a reduced point sends its two separatrices to the two reduced singular points of the exceptional line, at each of which the other separatrix is that line \cite[p.~911]{Cano04}. Hence each step transports the old occurrences to their strict transforms and adds the two occurrences of the new line, compatibly with continuation along the punctured curve.

A new invariant exceptional surface $E$ is a $\PP^1$-bundle over the normalised punctured disc of its centre, with two singular points on each fibre. Later curve centres on $E$ are among these singular sections, and other centres leave the punctured bundle unchanged, so at the end the singular points form two sections or a connected double cover. Off its singular curves, the normal Bott connection on $N_E$, the leading coefficient of the defining form and the divisor twist give the flat connection $(1+m_E)\alpha-d\log g-d\log h$ on $\Lambda|_E$, with the shifted weights as meridian coefficients along the singular sections. No other component of $M$ meets the generic fibre at a regular point of the foliation, since the noncompact components of $M$ are invariant: distinct invariant surfaces can meet only in the singular locus. In a frame of $L_T$ pulled back from the image curve germ, the two meridian coefficients on a fibre add up to zero; if the sections are interchanged the weights vanish, and otherwise they are $a,-a$.

Restrict the base to an annulus $A$ about the puncture. In the two-section case, the sections reduce the transition maps of the $\PP^1$-bundle to multiplication in a fibre coordinate. The resulting line bundle on $A$ is holomorphically trivial, since $A$ is Stein and $H^2(A;\Z)=0$. Thus we may identify the bundle with $A\times\PP^1$, with sections $z=0$ and $z=\infty$.

In the common pulled-back frame of $L_T$, the twisted connection on the complement $A\times\C^*$ is a single closed form, meromorphic along the two sections since the invariant exceptional surface is analytic. Near the two sections use the normal coordinates $u=z$ and $u=z^{-1}$, respectively. As in \eqref{eq:formal-finite-part}, the form in each collar is the sum of an exact polar differential, a logarithmic normal term $-a_\pm\,du/u$ with $a_+=a$ and $a_-=-a$, and a regular form. These decompositions are defined on the annulus: the polar primitive is obtained by integrating the negative normal powers in the fixed coordinate $u$, and all coefficients are holomorphic in the base parameter. On a loop over the base meridian with $u$ a small nonzero constant, the exact differential and the normal logarithmic term have zero period. Letting $u$ tend to zero therefore gives the signed period of the finite part in the product normal frame. The two displaced loops are homologous in $A\times\C^*$, so these two finite-part periods coincide. Passing from the product normal frames to the extending normal frames at the ends changes the signed periods only by integral multiples of their respective weights, by Lemma~\ref{lem:local-defect}\textup{(b)}. The defining-line frame is unchanged. This proves $b_+-b_-\in a\Z$.
\end{proof}

\subsection{The symmetric system in homology}\label{ss:symmetric-system}

Let $C$ be an outer component and $S_x$ a connected component of the finite cover of $C^\nu$ constructed in Section~\ref{ss:defects}. The meromorphic hyperplane on $S_x$ extends as a saturated subsheaf $\mathscr P_x$ of the pull-back of $T_Y$. On the good locus the normal line $W_x$ of the branch in its plane is the quotient of $\mathscr P_x$ by $T_{S_x}$. Thus $(\det\mathscr P_x\otimes(\det T_{S_x})^\vee)^{\vee\vee}$ extends $W_x$ and is locally free off a subset of codimension at least two, whose image we discard. Write $f_x:S_x\to Z$ and $d_x=f_{x*}(c_1(L_Y|_{S_x})\cap[S_x])$. By Lemma~\ref{lem:local-defect}\textup{(a)},
\begin{equation}\label{eq:outer-row-r3}
 d_x=\nu_x f_{x*}(c_1(W_x)\cap[S_x])+\sum_{B'}b_x(B')f_{x*}[B'],
\end{equation}
the divisors $B'$ lying over $B$; terms with image of dimension less than $n-3$ vanish. A change of extension of $W_x$ changes each $b_x(B')$ by an integral multiple of $\nu_x$, with the opposite change in the Chern term.

Fix $B_j$ and a section as in Lemma~\ref{lem:prepared-section}. For each divisor $B'$ of $S_x$ dominating $B_j$, the section on the cover consists of $e(B'/B_j)=\deg(B'/B_j)$ normalised transverse discs near the points over $q$. Their punctures identify with the strict-transform occurrences of the original outer planes by Lemma~\ref{lem:horizontal-r4}. The periods of the weighted connections on these discs agree in common frames, by Lemma~\ref{lem:local-defect}\textup{(b)} and the strict-transform comparison. Use the same defining-line frame of $L_Y$ and its pull-back to $\Lambda$. Only the extension of the normal line of the branch in its plane can change at the centre. Its transition function on the punctured disc has integral winding, so that the resulting signed period changes by an integral multiple of $\nu_x$. Consequently, for an outer occurrence $o$ with global index $x(o)$,
\begin{equation}\label{eq:period-r3}
 b_{x(o)}(B')=h_o\nu_{x(o)}+\sum_y n_{oy}\widehat\nu_y+g_o,\qquad h_o\in\Z.
\end{equation}
Here the right-hand side uses the endpoint incidences of Lemma~\ref{lem:compact-rows-r3}, with partners among the original outer, compact and new horizontal singular occurrences; $g_o$ is the dicritical correction. In particular, a single global index can occur more than once in the local system. The boundary of each disc is a meridian of $B'$ on the normal cover itself, so no ramification factor occurs in its period. Since $(f_x)_*[B']=e(B'/B_j)[B_j]$, summing these equations over the separate discs gives precisely the divisor term of \eqref{eq:outer-row-r3}.

\begin{proof}[Proof of Theorem~\ref{thm:codim-one-all} in arbitrary dimension]
Let $\mathsf H=H^{\rm BM}_{2n-6}(Z\setminus\Sigma;\Q)$, where $\Sigma$ is the union of the discarded subsets, of dimension at most $n-4$. Work modulo $\mathsf H$. By the reduced planar formula the outer part of \eqref{eq:global-mod-r3} is congruent to $\sum_x\nu_xd_x$, and by \eqref{eq:vertical-degree-r3}, Lemma~\ref{lem:critical-comparison-r3} and the compact shift calculation its vertical part is congruent to $\sum_j\sum_y\widehat\nu_y\deg(\Lambda|_y)[B_j]$, the inner sum over the compact singular indices over $q_j$.

Substitute \eqref{eq:period-r3} into \eqref{eq:outer-row-r3} and multiply the compact equations \eqref{eq:compact-row-r3} by $[B_j]$. For each new pair of weights $a,-a$ subtract its two endpoint equations and multiply by $[B_j]$. By \eqref{eq:horizontal-period-r4} the left-hand side is an integral multiple of $a[B_j]$. Together these equations give a system in $\mathsf H\otimes_\Q\C$,
\begin{equation}\label{eq:symmetric-r3}
 d-g=Qv.
\end{equation}
Here $v$ consists of the weights $\nu_x$, the compact weights $\widehat\nu_y$ and one weight $a$ for each pair. The entries of $d$ are the rational classes $d_x$, the compact degrees times $[B_j]$ and zeros. The entries of $g$ are rational, since each dicritical passage contributes an integer.

For the section over $q_j$ let $A_j$ be indexed by its compact singular indices and its individual outer endpoint occurrences, including the horizontal ones. Its off-diagonal entries count partner incidences; the diagonal entries include the compact normal degrees and both passages of each self-partner. The normal-degree term of each endpoint row is zero. Reciprocity of the singular-branch incidences in \eqref{eq:corner-twisted-connection} gives $A_j^{\mathsf t}=A_j$. Let $J_j$ send $v$ to the local weights: a strict-transform occurrence reads $\nu_x$, a compact occurrence its own weight, and a pair reads $a,-a$. An occurrence on a connected double cover of a horizontal exceptional surface has weight zero and gives a zero row of $J_j$. Summing over the strict-transform occurrences and subtracting the pair rows amounts to multiplication by $J_j^{\mathsf t}$, and each divisor $B'$ appears with multiplicity $\deg(B'/B_j)$, as in the push-forward. Let $\Delta$ be diagonal. Its entry for $x$ is $f_{x*}(c_1(W_x)\cap[S_x])$ plus the sum of $h_o[B_j]$ over its occurrences. For a pair with $b_+-b_-=ka$ the entry is $-k[B_j]$, and all compact entries are zero. Let $r_j$ be the vector of integral dicritical contributions on the rows of $A_j$. We obtain
\[
 Q=\Delta+\sum_j [B_j]J_j^{\mathsf t}A_jJ_j,
 \qquad g=\sum_j [B_j]J_j^{\mathsf t}r_j .
\]
In particular $Q$ is symmetric, and
\[
 v^{\mathsf t}g=\sum_j[B_j](J_jv)^{\mathsf t}r_j\in\mathsf H
\]
by \eqref{eq:dicritical-r3}, applied on each section. Lemma~\ref{lem:quadratic-classes} now gives $v^{\mathsf t}(d-g)=v^{\mathsf t}Qv\in\mathsf H$, hence $v^{\mathsf t}d\in\mathsf H$. This proves rationality on $Z\setminus\Sigma$, hence on $Z$ by Lemma~\ref{lem:loc-codim3}. Theorem~\ref{thm:A-highweights}\textup{(iii)} and Corollary~\ref{cor:stable-rank} give the assertion for all higher weights and stable polynomials.
\end{proof}

\begin{example}\label{ex:pullback}
We write the system \eqref{eq:symmetric-r3} for the pull-back $\F$ to $\PP^4$ of a foliation $\mathcal G$ of degree $e$ on $\PP^2$ with reduced non-degenerate singularities, considered at the beginning of this section. Here $Z=\bigcup_P\Pi_P$ and $H_2(Z;\Q)=\Q[B]$, and Lemma~\ref{lem:proper-preparation} holds for $\pi=\mathrm{id}$ with empty divisor and excluded locus $B$. Each $P$ gives two outer indices $x$, one for each separatrix, with $S_x=\Pi_P$ and $\nu_x=\operatorname{CS}_x+1$. The line $W_x\subset N_{\Pi_P/\PP^4}\simeq\cO(1)\otimes(\C^3/\widehat P)$, where $\widehat P\subset\C^3$ is the line of $P$, is $\cO(1)$, so \eqref{eq:outer-row-r3} gives $b_x=e+2-\nu_x$.

At $q\in B$ the section carries the cone over $\mathcal G$, defined by $a\,dx+b\,dy+c\,dz$ with homogeneous coefficients of degree $e+1$ and $xa+yb+zc=0$; in the chart $(t,tu,tv)$ of the blow-up of $q$ it becomes $t^{e+2}(b\,du+c\,dv)$. One blow-up thus gives a dicritical $E\simeq\PP^2$ with $\mathcal H|_E=\mathcal G$, $M=(e+2)E$ and $\Lambda$ trivial on $E$. There are no compact singular curves, horizontal pairs or partner incidences, and every outer endpoint has dicritical correction $e+2$. Comparing with \eqref{eq:period-r3} we get $h_x=-1$, so the diagonal entries of $Q$ are $[B]-[B]=0$. The system is $d_x=g_x=(e+2)[B]$ with $Q=0$, and the residue comes entirely from the dicritical correction:
\[
 v^{\mathsf t}g=(e+2)\sum_x\nu_x[B]=(e+2)^3[B].
\]
\end{example}

\section{Irrational residues in codimension two}\label{sec:counterexample}

Let $E$ be an elliptic curve and $S=E\times E$, and let $f_1,f_2$ be the classes of the fibres of the two projections and $\delta$ the class of the diagonal. Their self-intersections are zero and their mutual intersections are one. Take line bundles $L_1,L_2$ on $S$ with
\[
 u=c_1(L_1)=f_1+f_2,\quad v=c_1(L_2)=2f_1+\delta,\quad
 \int_Su^2=2,\ \int_Suv=\int_Sv^2=4,
\]
and let $\omega_1,\omega_2$ be the translation-invariant real $(1,1)$-forms representing $u$ and $v$. Put $\lambda=1-\sqrt2/2$, a root of $4\lambda^2-8\lambda+2=0$. Then
\[
 (\omega_1-\lambda\omega_2)^2=0 .
\]
The invariant Hermitian form of $\omega_1-\lambda\omega_2$ is therefore degenerate and non-zero. In invariant coordinates on $E=\C/\Lambda$ its summands have matrices, up to a common positive factor,
\[
 U=\begin{pmatrix}1&0\\0&1\end{pmatrix},\qquad V=\begin{pmatrix}3&-1\\-1&1\end{pmatrix}.
\]
Here the diagonal class comes from the difference map $(z_1,z_2)\mapsto z_1-z_2$. We may take
\begin{equation}\label{eq:ce-H}
 H=\partial_{z_1}+(1-\sqrt2)\partial_{z_2},\qquad (U-\lambda V)\begin{pmatrix}1\\1-\sqrt2\end{pmatrix}=0 .
\end{equation}

Let $e_1,e_2$ be the Euler fields of $L_1$ and $L_2$, and put $w=\lambda e_1+e_2$. The sheaf $\mathcal D$ of projectable vector fields on $L_1\oplus L_2$, linear on the fibres and preserving both summands, is an extension
\[
 0\longrightarrow\cO_Se_1\oplus\cO_Se_2\longrightarrow\mathcal D\longrightarrow T_S\longrightarrow0
\]
given by the Atiyah classes of $L_1$ and $L_2$. Up to a common non-zero constant, the obstruction to lifting $H$ to a global section of $\mathcal D/\cO_Sw$ is the class of $\iota_H(\omega_1-\lambda\omega_2)$ in $H^1(S,\cO_S)$, which is zero. Fix such a lift, and represent it on a cover of $S$ by local sections $H_i$ of $\mathcal D$. Then $H_i-H_j\in\cO_Sw$, and $[w,H_i]=0$ since $H_i$ is linear and preserves the summands.

Let $X=\PP(\cO_S\oplus L_1\oplus L_2)$ be the bundle of lines, a smooth projective fourfold, on which $w$ and the $H_i$ extend. They generate a coherent involutive subsheaf $T_{\F}\subset T_X$, locally free of rank two, and there is an exact sequence
\begin{equation}\label{eq:ce-tangent}
 0\longrightarrow\cO_X\xrightarrow{\,w\,}T_{\F}\longrightarrow\cO_X\longrightarrow0 .
\end{equation}
The field $w$ is vertical and $H$ has no zeros, so the rank drops exactly where $w=0$. The weights $0,\lambda,1$ of $w$ on the three summands are distinct. Hence $w$ vanishes exactly on the three disjoint sections $S_0,S_1,S_2$ of $X\to S$ defined by the summands. Near $S_i$ there are fibre coordinates with $w=\mu_1z_1\partial_{z_1}+\mu_2z_2\partial_{z_2}$, $\mu_1\mu_2\ne0$, and there
\[
 \cN_{\F}\simeq\cO_X\oplus\cO_X^2/\cO_X(\mu_1z_1,\mu_2z_2)\simeq\cO_X\oplus(z_1,z_2),
\]
which is torsion-free. So $\F$ is a foliation by surfaces, of codimension two, with $\Sing\F=S_0\sqcup S_1\sqcup S_2$.

\begin{lemma}\label{lem:ce-localisation}
Let $M_1\oplus M_2$ be the normal bundle of $S_i$, $x_j=c_1(M_j)$, and let $\mu_1,\mu_2$ be the weights of $w$ on $M_1,M_2$. For every homogeneous stable polynomial $P$ of weight four, evaluated on the Chern roots,
\begin{equation}\label{eq:ce-homological-localisation}
 \Res_P(\F,S_i)=\int_{S_i}\frac{P(\mu_1+x_1,\mu_2+x_2)}{(\mu_1+x_1)(\mu_2+x_2)},
\end{equation}
where the quotient is expanded in the nilpotent positive-degree ideal of $H^*(S_i;\C)$.
\end{lemma}
\begin{proof}
The torus $\mathbf T=(S^1)^2$ acts on $X$ through the two summands $L_1,L_2$ and preserves $T_{\F}$, with $w$ and the $H_i$ invariant. Let $\xi$ be the real infinitesimal generator of the one-parameter group acting on these summands by $\exp(2\pi i\lambda s)$ and $\exp(2\pi i s)$, so that $\xi^{1,0}=2\pi i w$. We work in the complex of $\mathbf T$-invariant polynomial forms with differential $d_t=d-t\iota_\xi$, where $t$ has degree two; on invariant forms $d_t^2=0$.

For an invariant connection $\nabla$ on an equivariant bundle, let $\mathcal L_\xi$ be the Lie derivative on sections, defined by pull-back by the flow, and let $m_\nabla=\mathcal L_\xi-\nabla_\xi$, a bundle endomorphism. Invariance gives $[\nabla,m_\nabla]=\iota_\xi K(\nabla)$, so with the Bianchi identity the total equivariant Chern form
\[
 c_t(\nabla)=\det\left(I-\frac{K(\nabla)+t m_\nabla}{2\pi i}\right)
\]
is $d_t$-closed. A line of weight $\mu$ on a fixed submanifold, with action $\exp(2\pi i\mu s)$, has $m_\nabla=-2\pi i\mu$ and equivariant first Chern class $c_1+t\mu$.

Average a basic connection on $N=\cN_{\F}|_{X\setminus\Sing\F}$ over $\mathbf T$. The result is basic, since the action is holomorphic and preserves the partial Bott connection. For a local holomorphic section $s_0$ of $N$ with a holomorphic lift $\widetilde s_0$ to $T_X$,
\[
 \nabla_\xi s_0=2\pi i\nabla_w s_0=2\pi i[w,\widetilde s_0]\bmod T_{\F}=\mathcal L_\xi s_0,
\]
because the bracket of $\xi^{0,1}$ with $\widetilde s_0$ is zero. Hence $m_\nabla=0$ on the regular locus.

Choose disjoint invariant tubular neighbourhoods $B_i$ of the $S_i$. On the regular locus choose invariant connections on $T_{\F}$ and $T_X$ compatible with the quotient sequence and inducing this connection on $\cN_{\F}$, and extend them over $X$ with invariant cut-offs, keeping them unchanged outside smaller neighbourhoods with closures in the $B_i$. Let $\eta_t$ be the equivariant Chern--Weil form of $P$ for the virtual bundle $T_X-T_{\F}$. On the complement it is the characteristic form of the normal connection, whose moment is zero, so it vanishes there for every $t$ by Lemma~\ref{lem:bott}. Thus $\eta_t$ is a sum of $d_t$-closed forms $\eta_{t,i}$ with compact support in $B_i$. By Lemma~\ref{lem:cutoff}, applied to the resolution $0\to T_{\F}\to T_X\to\cN_{\F}\to0$, the form $\eta_{0,i}$ represents $\alpha^{\mathrm{BB}}_{P,S_i}$.

Identify $B_i$ equivariantly with a normal disc bundle, with projection $p_i:B_i\to S_i$. Fibre integration commutes with $d_t$, since $\xi$ is vertical and $(p_i)_!\iota_\xi=0$. Filtering by powers of $t$, a finite filtration in each total degree, and using the ordinary Thom isomorphism, which may be computed with invariant forms since $\mathbf T$ is connected, we see that fibre integration is an isomorphism on cohomology, with inverse given by the product with the equivariant Thom class. The vector field $\xi$ vanishes on $S_i$, so we obtain
\[
 b_i(t)=(p_i)_![\eta_{t,i}]\in H^*(S_i;\C)[t],
\]
of total degree four, with $\Res_P(\F,S_i)=b_i(0)\cap[S_i]$ and
\begin{equation}\label{eq:ce-thom}
 [\eta_{t,i}]|_{S_i}=(t\mu_1+x_1)(t\mu_2+x_2)\,b_i(t).
\end{equation}

The equivariant Chern classes of $T_{\F}|_{S_i}$ are trivial by \eqref{eq:ce-tangent}, since its local generators are invariant, and $T_S$ is trivial with trivial action. So the left-hand side of \eqref{eq:ce-thom} is $P(t\mu_1+x_1,t\mu_2+x_2)$. The Euler class is invertible in $H^*(S_i;\C)[t,t^{-1}]$, as $\mu_1\mu_2\ne0$, and therefore
\[
 b_i(t)=\frac{P(t\mu_1+x_1,t\mu_2+x_2)}{(t\mu_1+x_1)(t\mu_2+x_2)}.
\]
By homogeneity its term of degree $2j$ in $H^*(S_i;\C)$ is a multiple of $t^{2-j}$. Hence $b_i(0)$ is the term of degree four, which does not depend on $t$, and we may compute it at $t=1$.
\end{proof}

\begin{theorem}\label{thm:ce-characterisation}
The residues of weight four of $\F$ are
\[
\begin{array}{c|ccccc}
 &c_1^4&c_1^2c_2&c_2^2&c_1c_3&c_4\\\hline
 S_0&38-6\sqrt2&14&4&0&0\\
 S_1&8&-4&-2&0&0\\
 S_2&8+6\sqrt2&2&0&0&0
\end{array}
\]
In particular, a rational polynomial of weight four has rational residues along all the components if and only if the coefficient of $c_1^4$ is zero.
\end{theorem}
\begin{proof}
Put $r=\mu_1/\mu_2$ and $a_{jl}=\int_Sx_jx_l$, identifying $S_i$ with $S$. With $A=\mu_1+x_1$ and $B=\mu_2+x_2$, the quotients in \eqref{eq:ce-homological-localisation} for $c_1^4$, $c_1^2c_2$ and $c_2^2$ are $A^3/B+4A^2+6AB+4B^2+B^3/A$, $(A+B)^2$ and $AB$. Hence
\begin{align*}
 \Res_{c_1^4}&=a_{11}\bigl(4+3r+r^{-3}\bigr)+a_{12}\bigl(6-3r^2-3r^{-2}\bigr)+a_{22}\bigl(4+r^3+3r^{-1}\bigr),\\
 \Res_{c_1^2c_2}&=a_{11}+2a_{12}+a_{22},\qquad \Res_{c_2^2}=a_{12},
\end{align*}
and the residues of $c_1c_3$ and $c_4$ are zero, since there are only two Chern roots. The normal bundle of the section defined by one summand is the sum of the bundles of homomorphisms from it to the other two. This gives the data
\[
\begin{array}{c|c|c|c}
 &(\mu_1,\mu_2)&(x_1,x_2)&(a_{11},a_{12},a_{22})\\\hline
 S_0&(\lambda,1)&(u,v)&(2,4,4)\\
 S_1&(-\lambda,1-\lambda)&(-u,v-u)&(2,-2,-2)\\
 S_2&(-1,\lambda-1)&(-v,u-v)&(4,0,-2)
\end{array}
\]
and the assertion follows by substitution.
\end{proof}

\begin{proof}[Proof of Theorem~\ref{thm:counterexample}]
Theorem~\ref{thm:ce-characterisation} gives the assertion for $q=k=2$.

For $q\ge2$ and $k\ge2$ put $m=q-2$, $l=k-2$, and on $X\times\PP^m\times\PP^l$ consider the foliation with tangent sheaf $\operatorname{pr}_1^*T_{\F}\oplus\operatorname{pr}_3^*T_{\PP^l}$. Its normal sheaf is $\operatorname{pr}_1^*\cN_{\F}\oplus\operatorname{pr}_2^*T_{\PP^m}$ and $S_0\times\PP^m\times\PP^l$ is a connected component of its singular set. Choose on the first factor connections as in Lemma~\ref{lem:cutoff}, and on $T\PP^m$ a connection pulled back from the second factor. The product connection on the virtual normal bundle is fitted to the Bott connection off the singular set, since the second factor is transverse to the leaves and the third factor is tangent to them. By Lemma~\ref{lem:cutoff} and the relative cup product, the product of forms represents the distinguished class. The only term of the expansion of $c_1^{q+2}$ which is not zero for reasons of dimension is $\binom{m+4}4c_1(\cN_{\F})^4c_1(\PP^m)^m$. Hence the residue of $c_1^{q+2}$ is
\[
 \binom{m+4}4(m+1)^m(38-6\sqrt2)\,[\mathrm{pt}\times\mathrm{pt}\times\PP^l]
\]
which is not rational.
\end{proof}

The columns in Theorem~\ref{thm:ce-characterisation} add up to $54$, $12$ and $2$, in agreement with the Baum--Bott theorem. Indeed, if $h=c_1(\cO_X(1))$, then $h(h+u)(h+v)=0$, the Chern classes of $\cN_{\F}$ are those of $(1+h)(1+h+u)(1+h+v)$, and
\begin{gather*}
 \int_Xc_1^4=27\int_S\bigl((u+v)^2-3uv\bigr)=54,\qquad
 \int_Xc_1^2c_2=6\int_S\bigl((u+v)^2-3uv\bigr)=12,\\
 \int_Xc_2^2=\int_S\bigl((u+v)^2-3uv\bigr)=2 .
\end{gather*}

\begin{remark}\label{rem:ce}
The local construction along the zero section of $L_1\oplus L_2$ applies to any two line bundles on an abelian surface with $a=\int u^2$, $b=\int uv$, $c=\int v^2$ positive and $\Delta=b^2-ac>0$. For the two nonzero roots of $c\lambda^2-2b\lambda+a=0$ the residue of $c_1^4$ along $S_0$ is
\[
 4a+6b+4c+(3abc-2b^3)\Bigl(\frac1{a^2}+\frac1{c^2}\Bigr)\pm2\Delta^{3/2}\Bigl(\frac1{a^2}-\frac1{c^2}\Bigr).
\]
It is irrational exactly when $\Delta$ is not a square and $a\ne c$. In that case $\lambda\ne1$, and the projectivisation has three disjoint singular sections as before.

In the example of Theorem~\ref{thm:counterexample}, the tangent plane of $\F$ near $S_i$ is spanned by $H_i$ and $\mu_1z_1\partial_{z_1}+\mu_2z_2\partial_{z_2}$. The closure of the graph of this family of planes is the blow-up of $z_1=z_2=0$. So the Nash modification of $\F$ is the blow-up of $X$ along the three sections. It is smooth, and hence smoothness of the modification used in \cite{Se89} does not imply rationality.
\end{remark}

\begin{remark}\label{rem:ce-field}
The example also realises the field-of-definition bound of Theorem~\ref{thm:D-arithmetic}\textup{(ii)}. Choose $E$ over $\Q$, and take $L_1=\cO_S(f_1+f_2)$ and $L_2=\cO_S(2f_1+\delta)$, where the fibres are taken over the origin. These divisors, the projective bundle and the three sections are then defined over $\Q$. Over $K=\Q(\sqrt2)$ both $w$ and $H$ are defined, using a non-zero invariant vector field on $E$ defined over $\Q$ on both factors in \eqref{eq:ce-H}. The sheaf $\mathcal D$ and its quotient by $\cO_Sw$ are algebraic over $K$. The connecting class of $H$ in $H^1(S_K,\cO_{S_K})$ vanishes after extension to $\C$ by the Atiyah-class calculation above; coherent cohomology commutes with field extension, and $K\to\C$ is faithfully flat. Thus a lift exists over $K$, and the construction of $T_{\F}$ by local lifts gives a saturated algebraic foliation over $K$. The residue $38-6\sqrt2$ generates $K$ over $\Q$. In particular, for this example the arithmetic bound cannot be strengthened from $K\cap\overline\Q$ to $\Q$.
\end{remark}

\section{Cases of rationality in higher codimension}\label{sec:positive}

We prove Theorem~\ref{thm:positive}. Part~\textup{(i)} is contained in Theorem~\ref{thm:A-highweights}\textup{(ii)}.

Let $S$ be a connected complex manifold of dimension $k-1$, closed in a complex manifold $X$ of dimension $n$, which is a component of $\Sing\F$, and suppose that the values at each $p\in S$ of the local sections of $T_{\F}$ span a space of dimension $k-1$. Put $r=q+1=\operatorname{codim}_XS$. By Baum's local structure theorem \cite{Baum75} there are coordinates $(z,w)\in\C^{k-1}\times\C^r$ near each point of $S$ with $S=\{w=0\}$ and
\begin{equation}\label{eq:product-chart}
 T_{\F}=\langle\partial_{z_1},\ldots,\partial_{z_{k-1}},\,Y\rangle,\qquad Y=\sum_{j=1}^rY_j(w)\,\partial_{w_j},
\end{equation}
where $Y$ has an isolated zero at $w=0$. Its linear part $A$, the \emph{transverse linear part}, is defined up to conjugation and a non-zero scalar.

\begin{proposition}\label{prop:expected}
Suppose that the transverse linear part is invertible along $S$, with eigenvalues $\lambda=(\lambda_1,\ldots,\lambda_r)$. After a finite covering $p:S'\to S$ there is a class $\tau\in H^2(S';\C)$ such that, for every homogeneous polynomial $P$ of weight $q+1<d\le n$,
\begin{equation}\label{eq:expected}
 p_*p^*\,\Res_P(\F,S)=\frac{P(\lambda_1,\ldots,\lambda_r)}{\lambda_1\cdots\lambda_r}\;p_*\bigl(\tau^{d-q-1}\cap[S']\bigr),
\end{equation}
and this class is rational if $P$ is. If some quotient $\lambda_i/\lambda_j$ is irrational, then $\tau=0$ and the residue vanishes. For non-compact $S$ the statement holds in Borel--Moore homology.
\end{proposition}

Here $p^*\Res_P(\F,S)$ is the residue of the foliation induced on the corresponding covering of a tubular neighbourhood, so $p_*p^*$ is multiplication by the degree of $p$. For a semisimple transverse linear part of maximal resonance rank the proposition is \cite[Theorem~8.6]{CSeade26}.

\begin{proof}
We first replace $\F$ by its linear part on the normal bundle $N_S$. Let $\cX\to\mathbb D$ be the deformation of a neighbourhood of $S$ to $N_S$, over a disc containing $0$ and $1$. In the charts \eqref{eq:product-chart} it has coordinates $(z,w,\varepsilon)$ and the projection to $X\times\mathbb D$ is $(z,\varepsilon w,\varepsilon)$. The fields $\partial_{z_i}$ and
\[
 Y_\varepsilon(w)=\varepsilon^{-1}Y(\varepsilon w)=Aw\,\partial_w+O(\varepsilon|w|^2)
\]
generate the pull-back of $\F$ for $\varepsilon\ne0$. After shrinking, $Y_\varepsilon$ vanishes only for $w=0$, for all $\varepsilon\in\mathbb D$. The local modules glue also at $\varepsilon=0$. Indeed, a field of one of them, written in another chart without its components along $\partial_z$, is a holomorphic field $v$ in the directions of $w$ with $v\wedge Y_\varepsilon=0$ for $\varepsilon\ne0$, hence for all $\varepsilon$. So $v$ is a multiple of $Y_\varepsilon$ off $w=0$, with a coefficient which extends by Hartogs' theorem as $r\ge2$. We obtain a foliation $\cG$ on $\cX$, tangent to the fibres of $\cX\to\mathbb D$ and singular along $S\times\mathbb D$, whose presentation $0\to T_{\cG}\to T_{\cX/\mathbb D}$ restricts to that of the induced foliation on each fibre. The first part of the proof of Lemma~\ref{lem:arithmetic-family} is analytic and applies here: for $d>q+1$ the distinguished class of $\cG$ restricts to that of each fibre. By the Thom isomorphism it corresponds to a class in $H^{2(d-r)}(S\times\mathbb D;\C)$, and the inclusions of $S\times\{1\}$ and $S\times\{0\}$ are homotopic. Hence the residues of $\F$ and of the foliation $\F_0$ on $N_S$ defined by $\partial_z$ and $Aw\,\partial_w$ agree.

The transitions of $N_S$ have the form $(z,w)\mapsto(f(z),g(z)w)$. Since they preserve $\F_0$, they conjugate the linear parts of two charts up to a scalar function, which is locally constant since it relates two finite spectra. After constant changes of coordinates and rescalings all the linear parts are equal to one matrix $A$, and the remaining scalars belong to the finite group of those $s\in\C^*$ for which $sA$ is conjugate to $A$. On a finite covering of $S$, corresponding to the kernel of a character of $\pi_1(S)$, we may suppose that $gA=Ag$. We keep the notation $S$. The image of $\partial_{z_i}$ has the component $(\partial_{z_i}g)w$ along the fibre, and it must be a multiple of $Agw$. Comparing terms linear in $w$ gives
\begin{equation}\label{eq:theta}
 dg\,g^{-1}=\vartheta A
\end{equation}
for a holomorphic one-form $\vartheta$ on the overlap.

Write $\pi:N_S\to S$ and let $\mathcal E=\pi^*N_S$, with the local frames $\partial_{w_j}$, so that in $K$-theory $\cN_{\F_0}=\mathcal E-\cO$, the trivial line being generated by the section $\sigma=Aw$ of $\mathcal E$. The prescription
\[
 \nabla_{\partial_{z_i}}=0,\qquad \nabla_{Aw\,\partial_w}=-A
\]
in these frames is compatible with the transitions, by \eqref{eq:theta}. It defines a flat holomorphic partial connection along $\F_0$ on $\mathcal E$, for which $\sigma$ is parallel, and which induces the Bott connection on $\mathcal E/\cO\sigma$ off $S$. As in Lemma~\ref{lem:bott}, for any two extensions of this partial connection with $(0,1)$-part $\bar\partial$ the forms of weight $d>q$ and their transgressions vanish. So we may compute the distinguished class with any of them, together with the trivial connection on $\cO$.

Off $S$ choose local $(1,0)$-forms $\psi$ with $\psi(\partial_{z_i})=0$ and $\psi(Aw\,\partial_w)=1$, and on $S$ local $(1,0)$-forms $\psi^0$, such that the matrices $-\psi A$ and $-\psi^0A$ define connections on $\mathcal E$ and $N_S$. By \eqref{eq:theta} this is an affine condition on the differences of these forms on overlaps, given by the cocycle $\vartheta$, so partitions of unity provide them. Let $\varphi$ be a function equal to $1$ off a tubular neighbourhood of $S$ and to $0$ near $S$. The forms $\widehat\psi=\varphi\psi+(1-\varphi)\pi^*\psi^0$ also define a connection on $\mathcal E$. Its curvature is $-d\widehat\psi\,A$, and
\[
 \eta=\frac1{2\pi i}\,d\widehat\psi
\]
is a global closed two-form on $N_S$. With our conventions the total Chern form is $\det(I+\eta A)$. Hence $P(\cN_{\F_0})$ is represented by $P(\lambda)\,\eta^d$, and $\eta^d=0$ off the tubular neighbourhood for $d>q$. Let $\tau$ be the class of $\eta|_S$. Then $\eta$ represents $\pi^*\tau$, and integration over the fibres gives
\[
 \pi_*[\eta^d]=\pi_*[\eta^r]\,\tau^{d-r}=\frac{\tau^{d-r}}{\lambda_1\cdots\lambda_r},\qquad d\ge r .
\]
For the constant $\pi_*[\eta^r]$ we use that the residue of $c_r$ at the zero of $Aw\,\partial_w$ on $\C^r$ is $\lambda_1\cdots\lambda_r\,\pi_*[\eta^r]$, and it is equal to one by the Baum--Bott formula for an isolated non-degenerate zero. This proves \eqref{eq:expected}.

It remains to prove rationality. The generalised eigenbundle $N_\mu\subset N_S$ of an eigenvalue $\mu$ of multiplicity $m_\mu$ has a connection of the same form, and $c_1(N_\mu)=m_\mu\,\mu\,\tau$. If $\tau=0$ the residue is zero, since $d>r$. If $\tau\ne0$, all the classes $\mu\tau$ are rational and non-zero, so the quotients of the eigenvalues are rational. Write $\lambda=s\,(n_1,\ldots,n_r)$ with $n_j\in\Z$. Then $s\tau$ is rational, and by homogeneity
\[
 \frac{P(\lambda)}{\lambda_1\cdots\lambda_r}\,\tau^{d-r}=\frac{P(n_1,\ldots,n_r)}{n_1\cdots n_r}\,(s\tau)^{d-r}
\]
is rational.
\end{proof}

\begin{proof}[Proof of Theorem~\ref{thm:positive}]
For part~\textup{(ii)}, by Theorem~\ref{thm:A-highweights}\textup{(i)} it suffices to consider weights $q+2\le d\le\min\{2q,n\}$. Proposition~\ref{prop:expected}, applied to the components of $Z\setminus D$ in $X\setminus D$, shows that the image of $\Res_P(\F,Z)$ in $H^{\mathrm{BM}}_{2(n-d)}(Z\setminus D;\C/\Q)$ is zero. If $D=\varnothing$ the conclusion is immediate. Otherwise $2(n-d)\ge2(n-2q)>2\dim D$, so $H_{2(n-d)}(D;\C/\Q)=0$, and the exact sequence of $(Z,D)$ shows that the image of the residue in $H_{2(n-d)}(Z;\C/\Q)$ is zero.

For part~\textup{(iii)}, let $K$ be a compact invariant neighbourhood of $Z$ with smooth boundary, isolating $Z$ in $\Sing\F$. It is obtained by averaging an exhaustion function. The circle acts on $\partial K$ with finite isotropy, and $M=\partial K/S^1$ is a compact orbifold of real dimension $2n-2$. Since the action preserves the leaves, $\cN_{\F}|_{\partial K}$ descends to an orbibundle $N_M$ on $M$. An invariant basic connection, obtained by averaging, differentiates along the generator of the action as the action does, so it descends to $N_M$, and there $P$ of its curvature vanishes by dimension. Let $\widehat K$ be obtained from $K$ by attaching the mapping cylinder of $\partial K\to M$. The class $e$ of a resolution of $\cN_{\F}$ glues with $N_M$ to a class $\widehat e$ on $\widehat K$, where for the finite isotropy we use homotopy quotients, which have the same rational cohomology. As $H^{2n-1}(M;\Q)=H^{2n}(M;\Q)=0$,
\[
 H^{2n}(K,\partial K;\Q)\simeq H^{2n}(\widehat K,M;\Q)\simeq H^{2n}(\widehat K;\Q).
\]
The class $P(\widehat e)$ is rational, and its image on the left is represented by connections which on $\partial K$ are fitted to the basic one. By Lemma~\ref{lem:cutoff} this is the distinguished class.
\end{proof}

In the example of Section~\ref{sec:counterexample} the singular components have codimension $q$. We now show that even the expected codimension does not suffice for rationality on a non-compact manifold.

\subsection{An irrational residue in the expected codimension}\label{ss:expected-codim}

\begin{theorem}\label{thm:expected-irrational}
There is a foliation $\F$ by surfaces, of codimension two, on a non-compact complex manifold $X$ of dimension four, whose singular set $Z$ is compact, connected and of pure codimension $3=q+1$, such that
\[
 \Res_{c_1^4}(\F,Z)=3918+6\sqrt2 .
\]
The set $Z$ is a union of $60$ smooth rational curves, and $\F$ has non-degenerate singularities of expected dimension off $30$ points of $Z$.
\end{theorem}

Here $D$ is the set of these $30$ points, and $\dim D=0=n-2q$. Taking the product with $\PP^l$, with $T_{\PP^l}$ added to the tangent sheaf, we obtain examples with $q=2$ in every dimension $n\ge4$, with $\operatorname{codim}Z=q+1$ and $\dim D=n-2q$. So the strict inequality in Theorem~\ref{thm:positive}\textup{(ii)} cannot be replaced by $\dim D\le n-2q$ when $q=2$.

We use monomial changes of coordinates to glue diagonal foliations along rational curves.

Let $\Lambda=\Z[\sqrt2]^2$, identified with $\Z^4$ by $(a,b,c,d)=(a+b\sqrt2,\,c+d\sqrt2)$. The space $\Lambda\otimes\C$ is the sum of two copies of $\C^2$, corresponding to the two embeddings of $\Z[\sqrt2]$ in $\C$. Let $W$ be the plane of the vectors whose component for $\sqrt2\mapsto-\sqrt2$ is zero. It is invariant under $\mathrm{GL}_2(\Z[\sqrt2])$.

To a basis $u=(u_1,\ldots,u_4)$ of $\Lambda$ over $\Z$ we associate a chart $\C^4$ with coordinates $x_1,\ldots,x_4$, on which $\sum_ia_iu_i\in\Lambda\otimes\C$ acts as the vector field $\sum_ia_ix_i\partial_{x_i}$. We call the pairs $(u,j)$, $1\le j\le4$, the facets of $u$. Two facets $(u,j)$ and $(u',j')$ are \emph{matched} by $g\in\mathrm{GL}_2(\Z[\sqrt2])$ if $g$ maps $\{u_i:i\ne j\}$ onto $\{u'_i:i\ne j'\}$ and
\begin{equation}\label{eq:wall}
 u'_{j'}=-gu_j+\sum_{i\ne j}e_i\,gu_i,\qquad e_i\in\Z .
\end{equation}
Then the change of coordinates $x'_{j'}=x_j^{-1}$, $x'_{\sigma(i)}=x_ix_j^{e_i}$, where $gu_i=u'_{\sigma(i)}$ for $i\ne j$, transforms the field of $v\in\Lambda\otimes\C$ into that of $gv$. In particular it preserves the fields of $W$.

Take a finite set of bases whose facets are matched in pairs. For $0<\varepsilon<\frac12$ consider in each chart the open set
\[
 \bigcup_{j=1}^4\{|x_j|<2,\ |x_i|<\varepsilon\ (i\ne j)\},
\]
and glue these sets by the above changes of coordinates on the open subsets where $\frac12<|x_j|<2$ and where $|x_i|$ and $|x_ix_j^{e_i}|$ are less than $\varepsilon$ for $i\ne j$. The gluing regions belonging to distinct facets of a given chart are disjoint, so no further identifications arise by transitivity. Each gluing map has closed graph in the product of the two chart domains. Indeed, if $(x,x')$ is a limit of points of its graph in that product, the relation $x'_{j'}=1/x_j$ implies $\frac12<|x_j|<2$: equality at either endpoint would give a coordinate of modulus $2$ in one of the chart domains. Since $\varepsilon<\frac12$, both limit points must belong to the arms of their respective matched facets, and their transverse coordinates still have modulus less than $\varepsilon$. Thus $(x,x')$ belongs to the graph. The equivalence relation, consisting of the diagonal and finitely many such graphs, is closed; the quotient map is open since the gluing maps are biholomorphisms between open subsets. The quotient is therefore Hausdorff and has a countable basis, and the local charts endow it with the structure of a complex manifold $X$. The coordinate axes give a compact union $Z\subset X$ of rational curves, one for each pair of facets, with normal bundle $\bigoplus_{i\ne j}\cO(-e_i)$. The fields of $W$ generate an involutive subsheaf $T_{\F}\subset T_X$.

\begin{lemma}\label{lem:toric-sing}
Suppose that any two vectors of each basis are linearly independent over $\Q(\sqrt2)$. Then $T_{\F}$ is locally free of rank two and saturated, $\Sing\F=Z$, and $\F$ has non-degenerate singularities of expected dimension off the origins of the charts.
\end{lemma}
\begin{proof}
At a point $x$ of a chart the evaluation of the fields of $W$ is not injective exactly when $W$ meets the span of the vectors $u_i$ with $x_i=0$. If $au_i+bu_j\in W$ with $(a,b)\ne0$, the components of $u_i$ and $u_j$ for the embedding $\sqrt2\mapsto-\sqrt2$ are dependent, so $u_i$ and $u_j$ are dependent over $\Q(\sqrt2)$. Hence $W$ does not meet the span of two vectors of the basis. By dimension, it meets the span of three of them in a line, generated by a vector with three non-zero coordinates. So the rank drops exactly along the axes, and $T_{\F}$ is saturated since they have codimension three. At a point of the $x_j$-axis other than the origin some field of $W$ does not vanish. So $\F$ is locally the product of a disc and the foliation by curves of a diagonal vector field on $(\C^3,0)$, whose eigenvalues are those three coordinates.
\end{proof}

\begin{proposition}\label{prop:graph-formula}
Under the hypothesis of Lemma~\ref{lem:toric-sing}, suppose that $Z$ is connected. For each chart $p$ let $w^p\in W$ be a vector with non-zero coordinates $w^p_1,\ldots,w^p_4$. For each curve $C\subset Z$, which is the $x_j$-axis of a chart, let $A\in W$ be a non-zero vector with $A_j=0$, and put
\[
 g_C(x)=\frac{P(x_1,\ldots,x_4)}{\prod_{i\ne j}x_i},\qquad \delta_j=2,\qquad \delta_i=-e_i\quad(i\ne j).
\]
For every polynomial $P$ of weight four, evaluated on the Chern roots,
\begin{equation}\label{eq:graph-formula}
 \Res_P(\F,Z)=\sum_p\frac{P(w^p)}{\prod_iw^p_i}
 +\sum_C\Bigl(\sum_i\delta_i\,\partial_ig_C(A)-\sum_{p\in C}\frac1{w^p_j}\sum_iw^p_i\,\partial_ig_C(A)\Bigr),
\end{equation}
where the last sum is over the two ends of $C$, in the coordinates of their charts.
\end{proposition}
\begin{proof}
We first take the vectors $w^p$ and $A$ to have real coordinates, which is possible since $W$ is defined over $\mathbb R$. For such a vector $v$ let $\xi_v$ be the real infinitesimal generator of the rotations $x_i\mapsto\exp(2\pi\sqrt{-1}\,v_i s)x_i$. The local torus actions are compatible with the monomial transitions. We use invariant connections and invariant cut-offs throughout; invariant partitions of unity are obtained by averaging locally over the chart tori.

The bundle $T_{\F}$ has constant transitions on the generating spaces $W$ and hence has a flat connection. On the regular locus choose an invariant connection on $T_X$ fitted to this flat connection and a basic Bott connection on the quotient. By the argument of Lemma~\ref{lem:ce-localisation}, it satisfies $\nabla_{\xi_v}=\mathcal L_{\xi_v}$ for every local real direction $v$ in $W$: on the tangent bundle of the foliation the local generators commute, and on the quotient this is the Bott formula. Call a connection satisfying this identity \emph{adapted} to $v$. For an invariant connection adapted to $v$, the moment vanishes and $\iota_{\xi_v}K(\nabla)=0$. In particular, where $\xi_v\ne0$, its form $P(\nabla)$ of degree eight vanishes. An invariant affine interpolation between two connections adapted to the same non-vanishing local direction has the same property, also for the connection on the product with the interpolation interval. On a hypersurface tangent to that direction the resulting transgression of weight four vanishes, since the degree-eight form on the product has a non-zero vector in its kernel.

Take small invariant vertex polydiscs about the origins $p$ and, for each curve $C$, a thin normal disc bundle over the closed annulus $B=C^\circ$ between the vertex polydiscs, meeting them in end faces. The normal tubes can be taken disjoint away from the vertices. Their union is a compact neighbourhood of $Z$ with piecewise smooth boundary; the constructions below extend over collars of the faces. At a vertex take an invariant connection adapted to $w^p$ outside a small ball about $p$ (for instance, use the radial construction below with four normal directions and trivial base). Its integral over the vertex polydisc is $P(w^p)/\prod_iw_i^p$, by Bott's formula for an isolated zero. We construct the connection on a curve tube so that it is adapted to $A$ near its lateral boundary and to $w^p$ in the entire collar of each end face, including the points of the curve itself.

The monomial transitions identify a neighbourhood of $B$ with a neighbourhood of the zero section of $\bigoplus_{i\ne j}N_i|_B$, where $N_i$ are the line summands of $N_{C/X}$. Write $L_j=T_C$, $L_i=N_i$ for $i\ne j$ and $\pi$ for the bundle projection. Choose an invariant smooth splitting $T_X\simeq\pi^*(\bigoplus_i L_i)$ agreeing near each end with the coordinate frames; such a splitting of the tangent sequence is possible by invariant cut-offs. Choose Hermitian metrics and unitary connections on these lines, with metrics constant in the coordinate frames near the two ends. At the end $p$, in the frame $\partial_{x_i}$ along $C$, take the connection form
\[
 \alpha_i=-\sqrt{-1}\,\frac{w_i^p}{w_j^p}\,d\arg x_j .
\]
Here and below the indices at the other end are relabelled by the matching. These connections are flat in the collars; their pull-backs in the chosen splitting are adapted to $w^p$ there, since the infinitesimal action on the coordinate frame has weight $-2\pi\sqrt{-1}\,w_i^p$. Let $\rho_i=-d\alpha_i/(2\pi\sqrt{-1})$ denote their first Chern forms (with $\alpha_i$ the local connection form on $B$).

For each normal line, on the complement of its zero section let $\vartheta_i$ be its normalised connection angular form. In a unitary frame with fibre coordinate $z_i$ it is
\[
 \vartheta_i=\frac{\sqrt{-1}\,d\arg z_i+\pi^*\alpha_i}{2\pi\sqrt{-1}},
 \qquad d\vartheta_i=-\pi^*\rho_i .
\]
Thus $\vartheta_i(\xi_A)=A_i$ for $i\ne j$, and $\vartheta_i(\xi_{w^p})=0$ throughout the collar of the corresponding end. By Lemma~\ref{lem:toric-sing}, all three normal weights $A_i$ are non-zero. Off the zero section put
\[
 R=\sum_{i\ne j}\|z_i\|^2,\qquad
 p_i=\frac{\|z_i\|^2}{R},\qquad
 \theta=\sum_{i\ne j}\frac{p_i}{A_i}\vartheta_i .
\]
Each angular singularity is removed by its factor $p_i$. We have $\theta(\xi_A)=1$ and, in the end collars, $\theta(\xi_{w^p})=0$. Choose a non-decreasing radial cut-off $\chi=\chi(R)$ equal to zero near $R=0$ and to one near the lateral boundary. The connection on $\pi^*(\bigoplus_iL_i)$ with line connection forms
\[
 \pi^*\alpha_i-2\pi\sqrt{-1}\,A_i\chi\theta
\]
extends smoothly across the zero section. Its Chern forms are $\pi^*\rho_i+A_i\Omega$, where $\Omega=d(\chi\theta)$. The unmodified pull-back connection has moment $-2\pi\sqrt{-1}\,A_i$ on $L_i$ in the direction $\xi_A$; the modification cancels this moment where $\chi=1$. In the end collars it does not change covariant differentiation along $\xi_{w^p}$. Thus it has precisely the two adaptation properties required above.

We compute the fibre integrals, omitting pull-backs from the base in the notation. Set $D=\prod_{i\ne j}A_i$ and $y_i=\chi p_i$. With respect to the horizontal distribution of the three unitary normal connections,
\[
 \Omega=\Omega_{\rm v}-\sum_{i\ne j}\frac{y_i}{A_i}\rho_i,
 \qquad
 \Omega_{\rm v}=\sum_{i\ne j}\frac{dy_i\wedge\vartheta_i}{A_i}
\]
has the indicated vertical part of degree two and horizontal part of degree two. On each fibre the angular integrals are normalised to one and the radial variables $y_i$ range over the simplex $y_i\ge0$, $\sum_{i\ne j}y_i\le1$ (the regions where $\chi$ is constant contribute zero). Its volume is $1/3!$ and the mean of each $y_i$ is $1/4$. Consequently
\[
 \pi_*\Omega_{\rm v}^3=\frac1D,\qquad
 \pi_*(y_i\Omega_{\rm v}^3)=\frac{1}{4D}.
\]
Since the base has real dimension two, expansion gives
\[
 \pi_*\Omega^3=\frac1D,\qquad
 \pi_*\Omega^4=-\frac1D\sum_{i\ne j}\frac{\rho_i}{A_i}.
\]
Homogeneity of $P$ now yields
\begin{align*}
 \pi_*P(A\Omega+\rho)
 &=\frac1D\sum_i\partial_iP(A)\rho_i
   -\frac{P(A)}D\sum_{i\ne j}\frac{\rho_i}{A_i}\\
 &=\sum_i\partial_i g_C(A)\rho_i .
\end{align*}
The expression $\partial_i g_C(A)$ is unchanged by rescaling $A$, since $g_C$ is homogeneous of degree one. The non-zero normal weights at opposite ends agree up to the matching permutation and a common scalar, so the derivatives are identified by relabelling the line summands.

The degrees of the $L_i$ on $C$ are $\delta_i$. Extend their connections over the two deleted discs, keeping the prescribed forms in their collars. With the above Chern normalisation, Stokes' theorem on the disc about $p$ gives the integral $w_i^p/w_j^p$. Hence
\[
 \int_B\rho_i=\delta_i-\sum_{p\in C}\frac{w_i^p}{w_j^p}.
\]

It remains to identify the sum of the integrals on these pieces with the distinguished residue. The vertex and tube connections extend to the common collars, where both are adapted to the non-vanishing field $w^p$. Interpolating with invariant cut-offs therefore gives a smooth connection without changing the sum of the integrals: the top forms vanish in the interpolation regions. Near the exterior boundary this connection and the fitted connection on the regular locus are adapted to a common non-vanishing direction, $w^p$ or $A$. We may smooth the corners within the collars and interpolate to the fitted connection near the exterior boundary, again without changing the integral. With the flat connection on $T_{\F}$, Lemma~\ref{lem:cutoff} identifies the resulting supported Chern--Weil form of $T_X-T_{\F}$ with the distinguished Baum--Bott class. Summing the vertex integrals and the tube integrals computed above proves \eqref{eq:graph-formula}.

Finally, the expression in \eqref{eq:graph-formula} is rational in the coordinates of the admissible $w^p$ and independent of the scaling of $A$. The real admissible directions are Zariski dense in $W$, so the same identity holds for all the complex choices in the statement.
\end{proof}

\begin{proof}[Proof of Theorem~\ref{thm:expected-irrational}]
Table~\ref{tab:charts} gives $30$ bases of $\Z^4$, numbered from $0$ to $29$, where $\bar a$ stands for $-a$. The entry $m.k$ in the column $j$ of the second part means that the facet $j$ is matched with the facet $k$ of the basis $m$ by the identity, and $m.k\,[h_1,h_2]$ that it is matched by the map $(x,y)\mapsto(x+hy,y)$ with $h=h_1+h_2\sqrt2$. The following assertions are finite computations with integers. All the bases have determinant $\pm1$. Any two vectors of a basis are independent over $\Q(\sqrt2)$. The matching is symmetric and satisfies \eqref{eq:wall}, and the graph with the bases as vertices and the pairs of facets as edges is connected. Since there are $120$ facets, $Z$ has $60$ components. For an explicit evaluation of \eqref{eq:graph-formula}, let $M_p$ be the integral matrix whose columns are the four vectors of basis $p$ in the standard lattice coordinates. Put
\[
 a^p=\tfrac14 M_p^{-1}(2,\sqrt2,0,0)^t,\qquad
 b^p=\tfrac14 M_p^{-1}(0,0,2,\sqrt2)^t.
\]
These are the coordinates of the two standard vectors in the first embedding plane. Take $w^p=a^p+b^p$ (all its coordinates are non-zero for the listed bases), and at a facet $j$ take $A=b_j^p a^p-a_j^p b^p$. The integers $e_i$ are the coordinates, other than the $j$-th, of $g^{-1}u'_{j'}$ in basis $p$. Writing $D=\prod_{i\ne j}A_i$, the derivatives needed in \eqref{eq:graph-formula} are
\[
 \partial_jg_C(A)=\frac{\partial_jP(A)}{D},\qquad
 \partial_ig_C(A)=\frac{\partial_iP(A)-P(A)/A_i}{D}\quad(i\ne j).
\]
Substitution using the listed bases and their matching, with arithmetic in $\Q(\sqrt2)$, gives
\[
\begin{array}{c|ccccc}
P&c_1^4&c_1^2c_2&c_2^2&c_1c_3&c_4\\\hline
\Res_P(\F,Z)&3918+6\sqrt2&1542&600&300&30
\end{array}
\]
The value is independent of the chosen admissible directions by Proposition~\ref{prop:graph-formula}. The residue of $c_4$ is the number of points $p$, since for $P=c_4$ the first sum in \eqref{eq:graph-formula} is this number and the contribution of each curve is $\delta_j-2=0$.
\end{proof}

The bases were found as follows. Let $\Gamma\simeq\Z^2$ be a group of maps $(x,y)\mapsto(x+hy,y)$, and take a triangulation of the torus with three vertices and six triangles, whose universal covering is mapped equivariantly to $\Lambda$ on the vertices. The simplices spanned by $(1,0)$ and the triangles, and those spanned by $(\sqrt2,0)$ and the triangles, taken with the opposite sign, form a cycle of $12$ simplices. The vectors $(1,0)$ and $(\sqrt2,0)$, which are dependent over $\Q(\sqrt2)$, do not belong to a common simplex. For six of the simplices the sign in \eqref{eq:wall} is not the required one. Each of them is replaced by the other four maximal cones of the fan of $\PP^4$ which contains it, and this gives $6+24=30$ bases.

\begin{table}[ht]
{\tiny\setlength{\tabcolsep}{2.5pt}
\begin{tabular}{r|cccc|llll}
 & $u_1$ & $u_2$ & $u_3$ & $u_4$ & 1 & 2 & 3 & 4\\\hline
0 & $(1,0,0,0)$ & $(\bar 1,1,2,\bar 2)$ & $(0,0,\bar 1,1)$ & $(\bar 4,0,0,\bar 1)$ & $1.1$ & $21.3$ & $8.4$ & $26.2\,[2,1]$\\
1 & $(5,\bar 2,\bar 1,2)$ & $(\bar 1,1,2,\bar 2)$ & $(0,0,\bar 1,1)$ & $(\bar 4,0,0,\bar 1)$ & $0.1$ & $2.1$ & $3.1$ & $4.1$\\
2 & $(0,1,0,0)$ & $(5,\bar 2,\bar 1,2)$ & $(0,0,\bar 1,1)$ & $(\bar 4,0,0,\bar 1)$ & $1.2$ & $22.3$ & $3.2$ & $4.2$\\
3 & $(0,1,0,0)$ & $(\bar 1,1,2,\bar 2)$ & $(5,\bar 2,\bar 1,2)$ & $(\bar 4,0,0,\bar 1)$ & $1.3$ & $2.3$ & $12.4$ & $4.3$\\
4 & $(0,1,0,0)$ & $(\bar 1,1,2,\bar 2)$ & $(0,0,\bar 1,1)$ & $(5,\bar 2,\bar 1,2)$ & $1.4$ & $2.4$ & $3.4$ & $29.2\,[2,1]$\\
5 & $(3,\bar 1,\bar 1,2)$ & $(\bar 1,1,2,\bar 2)$ & $(\bar 4,0,0,\bar 1)$ & $(1,0,\bar 1,1)$ & $9.1$ & $6.1$ & $7.1$ & $8.1$\\
6 & $(1,0,0,0)$ & $(3,\bar 1,\bar 1,2)$ & $(\bar 4,0,0,\bar 1)$ & $(1,0,\bar 1,1)$ & $5.2$ & $16.4\,[-1,-1]$ & $7.2$ & $8.2$\\
7 & $(1,0,0,0)$ & $(\bar 1,1,2,\bar 2)$ & $(3,\bar 1,\bar 1,2)$ & $(1,0,\bar 1,1)$ & $5.3$ & $6.3$ & $23.2\,[1,0]$ & $8.3$\\
8 & $(1,0,0,0)$ & $(\bar 1,1,2,\bar 2)$ & $(\bar 4,0,0,\bar 1)$ & $(3,\bar 1,\bar 1,2)$ & $5.4$ & $6.4$ & $7.4$ & $0.3$\\
9 & $(4,\bar 2,\bar 1,2)$ & $(\bar 1,1,2,\bar 2)$ & $(\bar 4,0,0,\bar 1)$ & $(1,0,\bar 1,1)$ & $5.1$ & $10.1$ & $11.1$ & $12.1$\\
10 & $(0,1,0,0)$ & $(4,\bar 2,\bar 1,2)$ & $(\bar 4,0,0,\bar 1)$ & $(1,0,\bar 1,1)$ & $9.2$ & $20.4\,[-1,-1]$ & $11.2$ & $12.2$\\
11 & $(0,1,0,0)$ & $(\bar 1,1,2,\bar 2)$ & $(4,\bar 2,\bar 1,2)$ & $(1,0,\bar 1,1)$ & $9.3$ & $10.3$ & $24.2\,[1,0]$ & $12.3$\\
12 & $(0,1,0,0)$ & $(\bar 1,1,2,\bar 2)$ & $(\bar 4,0,0,\bar 1)$ & $(4,\bar 2,\bar 1,2)$ & $9.4$ & $10.4$ & $11.4$ & $3.3$\\
13 & $(2,0,\bar 1,2)$ & $(0,0,\bar 1,1)$ & $(\bar 2,1,0,\bar 1)$ & $(\bar 1,\bar 1,2,\bar 2)$ & $17.1$ & $14.1$ & $15.1$ & $16.1$\\
14 & $(1,0,0,0)$ & $(2,0,\bar 1,2)$ & $(\bar 2,1,0,\bar 1)$ & $(\bar 1,\bar 1,2,\bar 2)$ & $13.2$ & $27.3$ & $15.2$ & $16.2$\\
15 & $(1,0,0,0)$ & $(0,0,\bar 1,1)$ & $(2,0,\bar 1,2)$ & $(\bar 1,\bar 1,2,\bar 2)$ & $13.3$ & $14.3$ & $21.4$ & $16.3$\\
16 & $(1,0,0,0)$ & $(0,0,\bar 1,1)$ & $(\bar 2,1,0,\bar 1)$ & $(2,0,\bar 1,2)$ & $13.4$ & $14.4$ & $15.4$ & $6.2\,[1,1]$\\
17 & $(3,\bar 1,\bar 1,2)$ & $(0,0,\bar 1,1)$ & $(\bar 2,1,0,\bar 1)$ & $(\bar 1,\bar 1,2,\bar 2)$ & $13.1$ & $18.1$ & $19.1$ & $20.1$\\
18 & $(0,1,0,0)$ & $(3,\bar 1,\bar 1,2)$ & $(\bar 2,1,0,\bar 1)$ & $(\bar 1,\bar 1,2,\bar 2)$ & $17.2$ & $29.3$ & $19.2$ & $20.2$\\
19 & $(0,1,0,0)$ & $(0,0,\bar 1,1)$ & $(3,\bar 1,\bar 1,2)$ & $(\bar 1,\bar 1,2,\bar 2)$ & $17.3$ & $18.3$ & $22.4$ & $20.3$\\
20 & $(0,1,0,0)$ & $(0,0,\bar 1,1)$ & $(\bar 2,1,0,\bar 1)$ & $(3,\bar 1,\bar 1,2)$ & $17.4$ & $18.4$ & $19.4$ & $10.2\,[1,1]$\\
21 & $(1,0,0,0)$ & $(0,0,\bar 1,1)$ & $(\bar 1,\bar 1,2,\bar 2)$ & $(\bar 4,0,0,\bar 1)$ & $22.1$ & $23.4\,[-1,-1]$ & $0.2$ & $15.3$\\
22 & $(0,1,0,0)$ & $(0,0,\bar 1,1)$ & $(\bar 1,\bar 1,2,\bar 2)$ & $(\bar 4,0,0,\bar 1)$ & $21.1$ & $24.4\,[-1,-1]$ & $2.2$ & $19.3$\\
23 & $(1,0,0,0)$ & $(\bar 2,1,0,\bar 1)$ & $(1,\bar 1,2,\bar 2)$ & $(0,1,\bar 1,1)$ & $24.1$ & $7.3\,[-1,0]$ & $28.4$ & $21.2\,[1,1]$\\
24 & $(0,1,0,0)$ & $(\bar 2,1,0,\bar 1)$ & $(1,\bar 1,2,\bar 2)$ & $(0,1,\bar 1,1)$ & $23.1$ & $11.3\,[-1,0]$ & $29.4$ & $22.2\,[1,1]$\\
25 & $(2,\bar 1,\bar 1,2)$ & $(\bar 2,1,0,\bar 1)$ & $(0,1,\bar 1,1)$ & $(\bar 1,\bar 1,2,\bar 2)$ & $29.1$ & $26.1$ & $27.1$ & $28.1$\\
26 & $(1,0,0,0)$ & $(2,\bar 1,\bar 1,2)$ & $(0,1,\bar 1,1)$ & $(\bar 1,\bar 1,2,\bar 2)$ & $25.2$ & $0.4\,[-2,-1]$ & $27.2$ & $28.2$\\
27 & $(1,0,0,0)$ & $(\bar 2,1,0,\bar 1)$ & $(2,\bar 1,\bar 1,2)$ & $(\bar 1,\bar 1,2,\bar 2)$ & $25.3$ & $26.3$ & $14.2$ & $28.3$\\
28 & $(1,0,0,0)$ & $(\bar 2,1,0,\bar 1)$ & $(0,1,\bar 1,1)$ & $(2,\bar 1,\bar 1,2)$ & $25.4$ & $26.4$ & $27.4$ & $23.3$\\
29 & $(0,1,0,0)$ & $(\bar 2,1,0,\bar 1)$ & $(0,1,\bar 1,1)$ & $(\bar 1,\bar 1,2,\bar 2)$ & $25.1$ & $4.4\,[-2,-1]$ & $18.2$ & $24.3$
\end{tabular}}
\caption{The $30$ bases of Theorem~\ref{thm:expected-irrational} and the matching of their facets.}\label{tab:charts}
\end{table}

The manifold $X$ of Theorem~\ref{thm:expected-irrational} is not compact, and the following question remains open.

\begin{problem}\label{prob:expected}
Let $\F$ be a foliation of codimension $q\ge2$ on a smooth projective variety $X$ of dimension $n$, and let $Z$ be a connected component of $\Sing\F$ with $\operatorname{codim}_XZ\ge q+1$. Are all the residues $\Res_P(\F,Z)$ rational for rational $P$ of weight $q+1<d\le n$?
\end{problem}

For $q=2$ the residues of $c_1^2c_2$ and $c_2^2$ are integers in both examples, and we do not know whether they are always rational.

\section{Arithmetic of Baum--Bott residues}\label{sec:arithmetic}

This section is independent of Theorem~\ref{thm:codim-one-all}. Algebraic de Rham localisation is defined over the ground field for $d>q$; comparison with the fibre classes in a family over a curve requires $d>q+1$, because the vertical foliation on the total space has codimension $q+1$.

\begin{lemma}\label{lem:arithmetic-localisation}
Let $X_K$ be smooth and quasi-projective over a subfield $K\subset\C$ and let $T_{\F_K}\subset T_{X_K}$ be a saturated coherent algebraic subsheaf closed under the Lie bracket, of codimension $q$, with regular locus $U_K$. Let $P$ be rational and homogeneous of weight $d>q$. The class $(2\pi i)^d\alpha^{\mathrm{BB}}_{P,\Sing\F}$ belongs, under the de Rham comparison isomorphism, to the image of
\[
 H^{2d}_{\mathrm{dR},\Sing\F_K}(X_K/K)\longrightarrow
 H^{2d}(X(\C),U(\C);\C).
\]
The assertion is compatible with extension of fields and with restriction to open-and-closed parts of the singular support.
\end{lemma}

\begin{proof}
Choose over $K$ a finite algebraic vector bundle resolution $E^\bullet$ of $\cN_{\F_K}$, a finite affine cover $\mathfrak A$ of $X_K$ with algebraic connections on the $E^i$, and a finite affine cover $\mathfrak B$ of $U_K$ refining $\mathfrak A|_{U_K}$. On the members of $\mathfrak B$ the tangent sequence and the augmented resolution split, so there are direct-sum connections compatible with the resolution whose component on $N$ extends the Bott connection.

For each tuple of opens in either cover use the connection $d_{\Delta}+\sum_i t_i\nabla_i$ on the product of their intersection with the algebraic simplex $\sum_i t_i=1$, apply $P$ to the virtual total Chern form with convention $\det(1-K_\nabla)$, and integrate over the simplex. This is Green's barycentric construction \cite[Definition~5.1.2 and Lemma~5.1.9]{Hosgood}, \cite{HosgoodI}. It gives closed total \v{C}ech--de Rham cochains of degree $2d$, defined over $K$ since the moments of the standard simplex are rational. The cochain on $\mathfrak B$ vanishes. Indeed, compatibility with each differential of the augmented resolution is an affine condition, hence persists for the simplex connection, including its $d_{\Delta}$ term. The image subbundles are parallel and the induced connections on successive quotients agree with those on the corresponding images. Block triangularity of curvature cancels their Chern factors in consecutive degrees, leaving the connection on $N$, whose curvature belongs to the ideal generated by the $q$ conormal forms: it vanishes on pairs of leafwise vectors, and the mixed simplex terms are differences of extensions of the same partial connection. Let $a$ be the cochain on $\mathfrak A$ and $b$ the transgression on $\mathfrak B$ obtained by interpolating over an algebraic interval from the fitted connections to those restricted from $\mathfrak A$. Stokes' formula gives $Db=a|_{\mathfrak B}$ for the total differential $D$, so $(a,b)$ is a cocycle in the relative cone with differential $(a,b)\mapsto(Da,a|_{\mathfrak B}-Db)$. As all intersections are affine, this cone computes algebraic de Rham cohomology with support.

To compare $(a,b)$ with the Baum--Bott class, choose global smooth connections $\nabla^1$ over $X(\C)$ and a fitted system $\nabla^0$ over $U(\C)$ inducing a basic connection on $N$; the latter is obtained by a partition of unity, since the conditions are affine. Interpolate the two local systems with the restrictions of $\nabla^1$ and $\nabla^0$, using $s\in[0,1]$, and join the interpolations on the refined cover by a second affine parameter. The fitted homotopy has vanishing characteristic form, since its $ds$ terms also contain a conormal factor. Stokes' formula gives cochains $A,B$ with
\[
 a'-a=DA,\qquad b'-b=A|_{U(\C)}-DB,
\]
where $(a',b')$ is the cocycle at $s=1$. Only its part of simplex degree zero survives, and this is the relative Baum--Bott cocycle of Section~\ref{sec:secondary-localisation} with the unnormalised Chern convention, which accounts for the factor $(2\pi i)^d$.

Grothendieck's comparison theorem \cite[Theorem~$1\prime$]{Groth} on $X_\C$ and $U_\C$ induces comparison on the relative cones, without any smoothness assumption on the support. Independence of the choices follows from injectivity after extension to $\C$. The construction commutes with field extensions and isomorphisms, and excision gives compatibility with open-and-closed parts of the support.
\end{proof}

\begin{proposition}\label{prop:arithmetic-field}
Under the field-of-definition hypotheses of Theorem~\ref{thm:D-arithmetic}, the number $r_{P,Z,\gamma}$ belongs to $K$ already for $d>q$.
\end{proposition}
\begin{proof}
We may assume $X_K$ projective. Indeed, resolve a projective closure without changing $X_K$, and extend the tangent subsheaf by saturation; closure under the bracket holds generically, hence everywhere. By descent of properness from $\C$, $Z$ is closed in the compactification and disjoint from the boundary, and it remains open and closed in the singular support, since every component meeting it already meets it in $X_K$. Taking closures extends the cycle representing $\gamma$, and excision preserves the localisation along $Z$.

Let $a_{P,Z}$ be the absolute image of the supported class in Lemma~\ref{lem:arithmetic-localisation}. The de Rham cycle class $\gamma_{\mathrm{dR}}$ maps to $(2\pi i)^{n-d}\gamma$ under comparison. For an ample line bundle $H$ over $K$, geometric connectedness and smooth properness give $H^{2n}_{\mathrm{dR}}(X_K/K)=K\,c_1^{\mathrm{dR}}(H)^n$. Writing $a_{P,Z}\smile\gamma_{\mathrm{dR}}=b\,c_1^{\mathrm{dR}}(H)^n$ and cancelling $(2\pi i)^n$ on comparison, we obtain $r_{P,Z,\gamma}=b\deg_X(H^n)\in K$.
\end{proof}

\begin{lemma}\label{lem:arithmetic-family}
Let $p:\cX\to B$ be a smooth quasi-projective morphism of relative dimension $n$ over a smooth complex algebraic curve, with an integrable subsheaf $T_{\cG}\subset T_{\cX/B}$ of rank $n-q$. Assume that its relative normal quotient is flat over $B$ and that all fibre quotients are torsion-free. Suppose the singular support of the fibre foliations is cut out by the restriction of a closed support $\Sigma=\Sigma_1\sqcup\Sigma_2$ in $\cX$. For $d>q+1$ the distinguished relative class of the vertical foliation restricts on every fibre to the distinguished relative class of its induced foliation.

If $p$ is projective and $\Gamma$ is a rational algebraic cycle on $\cX$, flat in its components over $B$, of relative codimension $n-d$, the sum of the numerical residues of $P$ over the connected components of $\Sigma_1\cap X_b$, paired with $\operatorname{cl}(\Gamma_b)$, is locally constant on $B(\C)$.
\end{lemma}
\begin{proof}
Regard $\cG$ as a foliation on $\cX$ of codimension $q+1$. Its absolute normal sheaf $N_a$ fits into
\[
 0\longrightarrow N_r\longrightarrow N_a\longrightarrow p^*T_B\longrightarrow0,
 \qquad N_r=T_{\cX/B}/T_{\cG}.
\]
Since $p^*T_B$ is a line bundle, $N_a$ is flat over $B$ and has the same non-free locus as $N_r$, and this locus commutes with restriction to fibres \cite[Lemma~37.16.8]{Stacks}. Both sheaves are torsion-free. Indeed, let $t$ be a local parameter on the base and suppose $as=0$ in $(N_r)_x$, with $a\ne0$. By flatness we may divide $a$ by its maximal power of $t$. Torsion-freeness on the fibre gives $s\in t(N_r)_x$; iterating, $s=0$ by the Krull intersection theorem.

On a coordinate disc of $B(\C)$ the partial Bott connection preserves $N_r$ and induces the trivial leafwise connection on $p^*T_B$. By local holomorphic splittings and a partition of unity it extends to a basic connection on $N_a$ preserving the sequence, with flat quotient in the coordinate frame. Choose a vector bundle surjection $E^0\to N_a$ and put $E'^0=\ker(E^0\to p^*T_B)$. Resolving the common kernel of $E^0\to N_a$ and $E'^0\to N_r$ gives resolutions of $N_a$ and $N_r$ differing only in degree zero. Choose connections on them which preserve $E'^0$, induce the fixed flat connection on $p^*T_B$, and on the regular locus are fitted to the basic connection on $N_a$; these exist by simultaneous local splittings and a partition of unity.

By flatness over $B$ both resolutions remain exact on each fibre. The quotient connection stays flat along the interpolating interval, so by triangularity of the curvature the virtual Chern forms and their transgressions for the two resolutions agree on the fibre. The partial connection induced there on $N_r$ is the fibre Bott connection. The relative cocycles thus coincide, giving
\[
 i_b^*\alpha^{\mathrm{BB}}_{P,\Sigma}(\cG)
 =\alpha^{\mathrm{BB}}_{P,\Sigma_b}(\F_b)
 \qquad(d>q+1),
\]
where $i_b$ is the fibre inclusion and $\F_b$ the induced foliation. Excision gives the same equality on the marked summands. See also \cite{CSuwa}.

If $p$ is projective, let $a_1$ be the absolute image of the summand supported on $\Sigma_1$. Fibre integration of $a_1\smile\operatorname{cl}(\Gamma)$ gives a locally constant function on the base by smooth properness. Flatness of the cycle components identifies the refined Gysin pull-back of $\Gamma$ with $\Gamma_b$, including multiplicities, so this function is the stated sum.
\end{proof}

We use the following spreading-out lemma.

\begin{lemma}\label{lem:spreading}
Let $K\subset\C$ be finitely generated, $k=K\cap\overline\Q$, and let $(X_K,\F_K)$ be as in Lemma~\ref{lem:arithmetic-localisation}, with $\Sing\F_K=\Sigma_{1,K}\sqcup\Sigma_{2,K}$ a decomposition into closed subsets. There are a smooth geometrically integral affine $k$-variety $B$ with function field $K$, a smooth quasi-projective morphism $\cX\to B$, an integrable subsheaf $T_{\cG}\subset T_{\cX/B}$ and disjoint closed subsets $\Sigma_1,\Sigma_2\subset\cX$, with generic fibre the given data, which satisfy the hypotheses of the first part of Lemma~\ref{lem:arithmetic-family} after restriction to any smooth curve in $B_\C$. If $X_K$ is projective we may take $\cX\to B$ projective, and flat any given rational cycle on it. If moreover $\Sigma_{1,K}$ is geometrically connected, we may take the fibres of $\Sigma_1$ geometrically connected.

The inclusion $K\subset\C$ defines a point $b_0\in B(\C)$, with fibre the original complex data, which lies in every nonempty open subset of $B$ defined over $\overline\Q$. If $\dim B>0$, any such open subset contains a point $b_1$ defined over a number field, and $b_0$ and $b_1$ lie on a smooth connected curve contained in it.
\end{lemma}
\begin{proof}
The field $k$ is a number field and $K/k$ is regular, so $B$ exists, and we may shrink it. Spread out the data, together with the exact sequence defining the relative normal quotient $N_r$ and an embedding of the generic quotient in a vector bundle. By generic flatness of $N_r$ and of the cokernel of the embedding, both sequences remain exact under base change, so $N_r$ is flat and the fibre quotients are torsion-free. The bracket map $\bigwedge^2T_{\cG}\to N_r$ vanishes generically, hence after shrinking. Let $\Sigma_1,\Sigma_2$ be the reduced closures of the two parts of the generic singular support. Their intersection, and any discrepancy between their union and the non-free locus of $N_r$, have constructible images in $B$ missing the generic point, and we remove them; formation of the non-free locus commutes with base change \cite[Lemma~37.16.8]{Stacks}.

In the projective case we may suppose the cycle components and $\Sigma_1$ flat over $B$ and, by geometric reducedness of the generic fibre, the fibres of $\Sigma_1$ geometrically reduced \cite[Lemma~37.26.7]{Stacks}. The number of their geometric connected components is then locally constant \cite[Lemma~37.53.8]{Stacks}, hence equal to one if $\Sigma_{1,K}$ is geometrically connected.

The point $b_0$ is generic over $k$, and also over $\overline\Q$ since $K$ and $\overline\Q$ are linearly disjoint over $k$. A closed point of the open set gives $b_1$. If $\dim B>1$, the curve is obtained from Bertini's smoothness and irreducibility theorems, applied successively to sufficiently ample hypersurfaces through the two points.
\end{proof}

\begin{proof}[Proof of Theorem~\ref{thm:D-arithmetic}]
The tangent subsheaf is algebraic by GAGA in the projective case and by hypothesis otherwise; saturation and involutivity follow by faithful flatness of analytification. The data descend to a finitely generated field $K\subset\C$, which we take to be the specified field whenever a model is given. Otherwise we enlarge $K$ by a finite extension to define the selected geometric connected component and its complement. Put $k=K\cap\overline\Q$.

For $r_{P,Z,\gamma}$ we may assume $X_K$ projective, by the proof of Proposition~\ref{prop:arithmetic-field}. Apply Lemma~\ref{lem:spreading} with $\Sigma_{1,K}$ corresponding to $Z$. If $\dim B=0$, then $K=k$ and Proposition~\ref{prop:arithmetic-field} suffices. Otherwise restrict the family to a curve through $b_0$ and $b_1$, with $b_1$ defined over a number field $L$. The marked fibres are connected, so Lemma~\ref{lem:arithmetic-family} identifies $r_{P,Z,\gamma}$ with the corresponding residue at $b_1$. By Proposition~\ref{prop:arithmetic-field} the common value belongs to $K\cap L\subset k$.

For (iii) use the same compactification and spreading-out, omitting the cycle. If $\dim B=0$ there is nothing to prove. Otherwise choose over $\overline\Q$ a Whitney stratification of the projective morphism compatible with $\Sigma_1,\Sigma_2$, by the Teissier--Verdier construction \cite[proof of Proposition~1.3.2]{dCM}, and take $b_1$ and the curve in the open stratum of the base. The fibre at $b_1$, its foliation and the marked component descend to a number field by finite presentation. By Thom's first isotopy lemma the pairs $(X_b,X_b\setminus\Sigma_{1,b})$ form a locally trivial family over the curve, so their rational cohomology groups form local systems. For $d>q+1$, Lemma~\ref{lem:arithmetic-family} identifies the distinguished classes on the fibres with restrictions of a single class supported on $\Sigma_1$, and these form a flat section. Transport along one path from $b_0$ to $b_1$ thus identifies all the distinguished classes simultaneously by rational isomorphisms. For the original quasi-projective pair use excision along $Z$; Alexander duality gives the corresponding assertion for the homology residues. This argument preserves rationality without asserting algebraicity of the coordinates in a rational Betti basis.

It remains to consider $\lambda_Y$, for an irreducible component $Y$ of $\Sing\F$ of codimension $d$. Remove from $X$ the other components of the singular support and the singular locus of $Y$. In the resulting open variety $V$ the remaining support $W$ is smooth, closed, nonempty and connected. The Thom isomorphism $H^{2d}(V,V\setminus W;\C)\simeq H^0(W;\C)$ expresses the restricted class uniquely as $\lambda_Y\operatorname{Th}(W)$, which defines $\lambda_Y$ even for noncompact $Y$.

Suppose $X,\F,Y$ are defined over $K$, with $Y$ geometrically integral; then so is $V$. We show that $\lambda_Y\in K$, already for $d>q$. Shrink to an affine open about the generic point of $Y_K$ where $W_K\subset V_K$ is cut out by a regular sequence $f_1,\ldots,f_d$. On the cover of $V_K\setminus W_K$ by the opens $D(f_i)$, the form $d\log f_1\wedge\cdots\wedge d\log f_d$ is a closed \v{C}ech cochain of total degree $2d-1$. Its connecting class compares, up to the cone orientation sign, to $(2\pi i)^d\operatorname{Th}(W)$, since in the normal coordinates $f_i$ it is the product of the one-dimensional relative classes of $df_i/f_i$, each of period $2\pi i$ on the positive normal circle. By comparison the supported de Rham group in degree $2d$ is one-dimensional over $K$, and Lemma~\ref{lem:arithmetic-localisation} puts $(2\pi i)^d\lambda_Y\operatorname{Th}(W)$ in the same $K$-line. Hence $\lambda_Y\in K$.

Apply Lemma~\ref{lem:spreading} to $V_K$, with $\Sigma_{1,K}=W_K$ and $\Sigma_{2,K}=\varnothing$. After shrinking $B$, the closure $\mathcal W$ of $W_K$ is smooth over $B$ of relative codimension $d$, with geometrically integral fibres \cite[Lemma~37.27.5]{Stacks}. If $\dim B=0$, then $\lambda_Y\in K=k$. Otherwise take a curve through $b_0$ and $b_1$, with $b_1$ defined over a number field $L$. Over it $\mathcal W$ is connected, since the projection is open and surjective with connected fibres. For $d>q+1$ the vertical foliation has a distinguished class on the total space with support in $\mathcal W$, which by the Thom isomorphism is a scalar times $\operatorname{Th}(\mathcal W)$. The fibre inclusions are transverse to $\mathcal W$, and the first assertion of Lemma~\ref{lem:arithmetic-family} applies without properness. Thus the scalar is both $\lambda_Y$ and the coefficient at $b_1$, which belongs to $L$. This proves $\lambda_Y\in K\cap\overline\Q$ and completes the proof of (i) and (ii).
\end{proof}

If $\operatorname{codim}_XZ=d$, the coefficients in top homology are the $\lambda_Y$, as one sees by restriction to the smooth loci of the maximal components. The supported de Rham class and the trace of Proposition~\ref{prop:arithmetic-field} commute with field embeddings: numerical residues of conjugate models are conjugate. For data $X,\F,\gamma$ over $\Q$ their sum over a Galois orbit of geometric connected singular components is rational.

\begin{corollary}\label{cor:combined-reduction}
Let $\F$ be a codimension-$q$ foliation, $q\ge2$, with algebraic tangent subsheaf on a smooth quasi-projective variety, and let $Z$ be a compact connected component of $\Sing\F$. Rationality of the higher residues along $Z$ reduces to testing, on smooth projective varieties over number fields, the monomials in $c_1,\ldots,c_q$ minimal under divisibility among those of weights $q+2$ through $\min\{2q,n\}$. In codimension two the only tests are $c_1^4$, $c_1^2c_2$ and $c_2^2$ if $n\ge4$.
\end{corollary}
\begin{proof}
By Theorem~\ref{thm:D-arithmetic}\textup{(iii)} the same rational transport identifies all the higher localised classes. On the resulting projective fibre apply Theorem~\ref{thm:A-highweights}\textup{(i)}.
\end{proof}

\begin{corollary}\label{cor:arithmetic-borderline}
Under the preceding hypotheses suppose $\operatorname{codim}_X Z\ge2q$. Assume that $X$, $\F$ and all maximal-dimensional irreducible components of $Z$ admit a common model over a finitely generated field $K\subset\C$ with $K\cap\overline\Q=\Q$, and that these components are geometrically integral over $K$. Then all higher Baum--Bott residues along $Z$ are rational.
\end{corollary}
\begin{proof}
If the codimension exceeds $2q$, apply Theorem~\ref{thm:A-highweights}\textup{(ii)}. In codimension $2q$ every monomial in $c_1,\ldots,c_q$ of weight greater than $q$ has a minimal divisor of weight greater than $q$ and at most $2q$. By dimension, those of weight less than $2q$ have zero residue, and the only one of weight $2q$ is $c_q^2$. Since $2q>q+1$, Theorem~\ref{thm:D-arithmetic}\textup{(ii)} puts every coefficient of the residue of $c_q^2$ in $K\cap\overline\Q=\Q$. The result follows from \eqref{eq:module} and the Nash comparison.
\end{proof}

\medskip
\noindent\textbf{Acknowledgements.}
This collaboration began during the second author's visit to the University of Bari Aldo Moro in 2025. The authors thank Tatsuo Suwa for many inspiring conversations. MC thanks Marcos Jardim, Fernando Louren\c{c}o and Pedro Barbassa for useful discussions. MC gratefully acknowledges partial financial support from the University of Bari Aldo Moro and financial support from the S\~ao Paulo Research Foundation (FAPESP) through the Visiting Researcher Programme, grant 2026/19401-5, and thanks the Universidade Estadual de Campinas (UNICAMP) for its warm hospitality.
JS is grateful to the University of Bari Aldo Moro for its visiting professor programme and acknowledges partial support from UNAM-PAPIIT, grant IN101424.

\medskip
\noindent\textbf{AI Use Declaration.}
The authors used ChatGPT (OpenAI) and Claude (Anthropic) in finding   the counterexamples of Theorems~\ref{thm:counterexample} and~\ref{thm:expected-irrational}. They also used these tools to review drafts, identify potential gaps, suggest arguments and corrections, cross-check local computations and refine the exposition. The authors take full responsibility for the mathematical content, the validity of the proofs and the final version of the manuscript.

\end{document}